\documentclass[11pt]{amsart}
\usepackage{amsmath,amssymb,amsthm}
\usepackage{xcolor}
\definecolor{Salmon}{RGB}{255,152,130}
\usepackage{framed,microtype}
\usepackage[letterpaper,textwidth=6.08in,textheight=8.78in,centering,headsep=17pt]{geometry}
\usepackage[colorlinks=true,linktocpage=true]{hyperref}
\hypersetup{linkcolor=black,citecolor=black,urlcolor=black,
pdftitle={Global solutions of time-fractional Navier-Stokes equations in three, four and five dimensions},pdfauthor={Hassan Allouba}}
\pagecolor{white}\color{black}
\numberwithin{equation}{section}
\newtheorem{thm}{Theorem}[section]
\newtheorem{lem}{Lemma}[section]
\newtheorem{prop}{Proposition}[section]
\newtheorem{cor}{Corollary}[section]
\theoremstyle{definition}
\newtheorem{rem}{Remark}[section]
\newcommand{\R}{\mathbb R}
\newcommand{\Rd}{\mathbb R^d}
\newcommand{\Rp}{\mathbb R_+}
\newcommand{\Psol}{\Pi_{\mathrm{sol}}} \newcommand{\LeraySymbol}{\mathsf M_{\mathrm L}}
\newcommand{\Db}{{}^{\mathrm C}\partial_t^\beta}
\newcommand{\Dr}{D_{\mathrm{RL}}^{1-\beta}}
\newcommand{\dd}{\mathrm d}
\newcommand{\Div}{\operatorname{div}}
\newcommand{\X}{\mathcal X}
\newcommand{\Y}{\mathcal Y}
\newcommand{\E}{\mathcal E}
\newcommand{\B}{\mathcal B}
\newcommand{\Q}{\mathcal Q}
\newcommand{\LL}{\mathcal L}

\newcommand{\ip}[2]{\left\langle #1,#2\right\rangle}
\newcommand{\slg}{L^2_\sigma}
\newcommand{\bb}{\beta_d}
\newcommand{\sg}{S_\beta}
\newcommand{\one}{\mathbf1}
\newcommand{\ee}{\mathrm e}
\newcommand{\ft}{\widehat}
\newcommand{\ct}{\mathrm C}
\newcommand{\HH}{\dot H}
\newcommand{\loc}{\mathrm{loc}}
\newcommand{\deltah}{\mathfrak d_{\spvec}}
\newcommand{\press}{\mathfrak p}
\newcommand{\prob}{\mathbb P} % Reserved for probability measures.
\newcommand{\clock}{\mathfrak L}
\newcommand{\subord}{\mathfrak D}
\newcommand{\conv}{\mathcal N}
\newcommand{\Cw}{\mathrm C_{\mathrm w}}
\newcommand{\fftcut}{\mathcal J}
\newcommand{\Ann}{\mathcal P}
\newcommand{\tril}{\mathfrak b}
\newcommand{\mem}{\mathcal H^{\mathrm{vis}}}
\newcommand{\logker}{K_{\mathrm{log}}}
\newcommand{\prof}{\mathcal Z_6}
\newcommand{\smooth}{\mathcal R}
\newcommand{\V}{\mathcal V}
\newcommand{\W}{\mathcal W}
\newcommand{\fint}{\operatorname{av}}
\newcommand{\mult}{\mathfrak m}
\newcommand{\mass}{\mathfrak I}
\newcommand{\gprof}{\mathcal Z_{\nabla,3}}
\newcommand{\ucl}{u_{\mathrm{cl}}}
\newcommand{\urs}{\widetilde u}
\newcommand{\logtime}{L_*}
\newcommand{\strain}{\mathfrak s}
\newcommand{\prodpos}{\mathfrak a}
\newcommand{\smass}{\mathfrak S}
\newcommand{\tmcomm}{\mathcal C_{\eta}}
\newcommand{\symgrad}{\operatorname{Def}}
\newcommand{\cuterr}{\mathfrak e_N}
\newcommand{\Id}{\mathrm{Id}}
\newcommand{\ii}{\mathrm i}
\newcommand{\invS}{\mathcal A_\beta}
\newcommand{\osc}{\operatorname{osc}}
\newcommand{\spvec}{{\mathbf h}}
\newcommand{\nlsrc}{\mathfrak f_N}
\newcommand{\kin}{\mathfrak k}
\newcommand{\cutkernel}{K^{\mathrm{cut}}}
\newcommand{\transl}{\mathsf T_{\spvec}}
\newcommand{\mixQ}{\mathcal Q_t^{\mathrm{mix}}}
\newcommand{\Tpair}{\mathfrak P_{\beta,t}}
\newcommand{\Ltime}{\mathcal F_{\mathrm{time}}}

\begin{document}
\title[Time-fractional Navier--Stokes equations]{Global solutions of time-fractional Navier--Stokes equations in three, four and five dimensions}
\author{Hassan Allouba}
\address{Department of Mathematical Sciences, Kent State University, Kent, Ohio 44242}
\email{allouba@math.kent.edu}
\date{}
\begin{abstract}
We use our Brownian-time approach to study the incompressible time-fractional Navier--Stokes partial integro-differential equation (PIDE). At order $1/2$ the Brownian-time Brownian motion density occurs in the integrals for both the initial velocity and convection. For $0<\beta<1$ the corresponding inverse-stable-time kernel gives the smoothing estimates we use at the critical orders. We place the Riemann--Liouville fractional integral $I_t^{1-\beta}$ on convection, pressure and forcing. For arbitrary $L^2_\sigma$ initial velocities and locally time-integrable $L^2$ forces we prove global well-posedness for $0<\beta\le4/5$ in dimension three and $0<\beta\le2/3$ in dimension four. For $d\ge3$, $4/(d+2)<\beta\le1$ and $T>0$, no selection of weakly continuous unforced solutions satisfying the kinetic bound is uniformly continuous from any open ball in $L^2_\sigma$ into $L^\infty(0,T;L^2)$. In dimension five, for $0<\beta\le4/7$ and no forcing, we construct global mild energy solutions continuous into $L^2$ for arbitrary $L^2_\sigma$ data. We characterize continuation of the locally unique solution by the signed contribution of convection to the gradient energy identity. At $\beta=4/7$ we prove global uniqueness among energy solutions for small data. We characterize the exact two-derivative gain for the unforced equation in dimensions three and four and throughout the interval of continuation in dimension five.
\end{abstract}
\maketitle
\begingroup
\small
\setlength{\baselineskip}{9.3pt}
\tableofcontents
\endgroup

\section{Introduction and statement of results}\label{intro}
In \cite{A26a} and \cite{A26b} we study global solutions of the scalar time-fractional Burgers and Kuramoto--Sivashinsky--Burgers (KSB) equations, respectively. Our local KSB result \cite{A23} treats $L^{2p}$ initial functions in dimensions $d<6p$. Our Brownian-time Brownian motion (BTBM) work \cite{A13a}, its time-fractional extensions \cite{A13b} and our joint work with Xiao~\cite{AX17} are foundational here. With Zheng~\cite{AZ01} we obtained the half-derivative generator of Brownian-time processes. See also \cite{A02,A06} for the related fourth-order PDEs.

Put $\Rp=[0,\infty)$, fix $\nu>0$ and let $d\ge3$. For $0<\beta\le1$ we consider the following incompressible Navier--Stokes partial integro-differential equation (PIDE) on $(0,\infty)\times\Rd$.
\begin{equation}\label{pide}
\begin{split}
 \Db u&=\nu\Delta u-I_t^{1-\beta}
     \big[\Div(u\otimes u)+\nabla\press-f\big],\\
 \Div u&=0,\qquad u(0,\cdot)=u_0 .
\end{split}
\end{equation}
\enlargethispage{4\baselineskip}%
Throughout, unless otherwise specified, we assume that the initial velocity $u_0$ is an arbitrary element of
\[
 L^2_\sigma(\mathbb R^d)
 :=\left\{v\in L^2(\mathbb R^d;\mathbb R^d)
 :\operatorname{div}v=0\text{ in }\mathcal D'(\mathbb R^d)\right\}.
\]
In particular, we impose no smallness condition on $u_0$ in our main global existence theorems.

Here $u$ is the velocity, $\press$ is the pressure, $u_0$ is the solenoidal initial velocity, $f$ is a prescribed force and
$(u\otimes v)_{ij}=u_iv_j$, $(\Div F)_i=\sum_j\partial_j F_{ij}$ for a tensor $F$. Thus
$\Div(u\otimes u)=(u\cdot\nabla)u$ for a smooth solenoidal velocity.
We write $\Delta=\sum_j\partial_j^2$, $\partial_j=\partial/\partial x_j$.
For $\gamma>0$ the Riemann--Liouville integral and for $0<\beta<1$ the Caputo derivative are given by
\[
 I_t^\gamma g=\frac1{\Gamma(\gamma)}
       \int_0^t(t-s)^{\gamma-1}g(s)\,\dd s,\qquad
 \Db u=\partial_t I_t^{1-\beta}(u-u_0).
\]
We take $I_t^0=\Id$ to be the identity and use the ordinary derivative at $\beta=1$. The time identities are causal, with the initial value included as detailed in Section~\ref{kernels}.

The placement of $I_t^{1-\beta}$ in \eqref{pide} follows the time-fractional PIDE/SPIDE work of Allouba and Xiao~\cite{AX17} and our work on global solutions of time-fractional Burgers PIDEs~\cite{A26a}. Here SPIDE denotes a stochastic partial integro-differential equation. Let $\Psol$ be the Helmholtz--Leray projection with matrix Fourier multiplier $\LeraySymbol(\xi)=\Id-\xi\otimes\xi/|\xi|^2$ for $\xi\ne0$ and $\LeraySymbol(0)=0$. Applying $I_t^\beta$ and projecting, using $I_t^\beta I_t^{1-\beta}=I_t^1$, gives
\begin{equation}\label{integrated}
 u=u_0+\nu I_t^\beta\Delta u+
       \int_0^t\Psol\big[f-\Div(u\otimes u)\big](s)\,\dd s.
\end{equation}
In the ordinary time derivative of \eqref{integrated} the convection term has its familiar cancellation against the velocity at the same time. The viscosity acts through $\Dr=\partial_t I_t^\beta$. The initial and nonlinear terms in the mild equation have the same kernel. For $0<\beta<1$ omitting the fractional integral in \eqref{pide} changes both the forcing kernel and the scaling. We return to this point in Section~\ref{kernels}.

We write $L^r=L^r(\Rd)$ with norm $\|\cdot\|_r$, using Euclidean norms for vector and tensor values, and $L^r_\sigma$ for its divergence-free vector fields. All space-time norms list time first. We write $\ct$ and $\Cw$ for strong and weak continuity, respectively. The spatial pairing $\ip{\cdot}{\cdot}$ sums over all components, with $(\nabla u)_{ij}=\partial_j u_i$. Write $H^s$ for the $L^2$ Sobolev space, $\Lambda=(-\Delta)^{1/2}$ and $\|v\|_{\HH^s}=\|\Lambda^s v\|_2$. On a finite interval $[0,T]$ put
\begin{equation}\label{spaces}
\begin{split}
 q&=2/\beta,\qquad q'=q/(q-1),\qquad \bb=4/(d+2),\\
 \X_T&=\ct([0,T];\slg)\cap L^q(0,T;\HH^1),\\
 \Y_T&=L^{2q'}(0,T;L^4),\qquad
 \E_T=L^\infty(0,T;\slg)\cap L^q(0,T;\HH^1).
\end{split}
\end{equation}
Intersection spaces have the sum norm. See also the key in Section~\ref{key}. By a weak solution in a specified velocity class we mean a solenoidal path satisfying \eqref{integrated} in time distributions against every solenoidal Schwartz test in space. The initial value is part of this identity. For $u\in\E_T$ the tensor belongs to $L^\infty(0,T;L^1)$, and for $u\in\Y_T$ it belongs to $L^{q'}(0,T;L^2)$. In $\Y_T$ we identify paths equal almost everywhere. When a continuous version exists we always use it. An energy solution is a weak solution in $\E_T\cap\Cw([0,T];\slg)$ satisfying \eqref{weakenergy} at every time. We recover the pressure for finite-energy velocities in Section~\ref{kernels}.

Proposition~\ref{weak} gives a global energy solution for every $0<\beta\le1$ and $d\ge3$. Our first three theorems concern well-posedness, smoothing and stability. Theorem~\ref{fiveglobal} concerns global existence and continuation in dimension five.

\newpage
For $d=3,4$ we have $\E_T\subset\Y_T$ when $q\ge1+d/2$. This inclusion gives the time and space integrability of the tensor needed to prove the energy identity. Uniqueness in $\Y_T$ requires no additional energy hypothesis.
\par\smallskip\noindent\begin{minipage}{\linewidth}
\begin{framed}
\begin{thm}[Global well-posedness]\label{main}
Let $d=3$ and $0<\beta\le4/5$, or $d=4$ and $0<\beta\le2/3$. Suppose $u_0\in\slg$ and $f\in L^1_{\loc}(\Rp;L^2)$. Then \eqref{pide} has a global solution $u\in\X_T$ for every $T<\infty$. Every solenoidal solution of \eqref{integrated} in $\Y_T$ with these data has this same continuous version. In particular there is uniqueness in $\E_T$. The solution satisfies the energy identity \eqref{identity} and
\begin{equation}\label{bound}
 \|u\|_{\X_T}\le C_{\beta,\nu}
        (\|u_0\|_2+\|f\|_{L^1(0,T;L^2)}).
\end{equation}
For fixed $T$ the solution map from $\slg\times L^1(0,T;L^2)$ into $\X_T$ is real analytic and Lipschitz on bounded sets. At $\beta=\bb$ the Lipschitz constant on a fixed data ball can be taken independent of $T$.
\end{thm}
\end{framed}\end{minipage}\par\smallskip

We next describe the spatial regularity. For $0<\beta<1$ the linear multiplier gains precisely two derivatives at a fixed positive time. The converse assertion below shows that the nonlinear equation retains this feature.
\par\smallskip\noindent\begin{minipage}{\linewidth}
\begin{framed}
\begin{thm}[Spatial regularity]\label{regularity}
Let $u$ be the solution of Theorem~\ref{main} for the data $(u_0,f)$ and fix $0<T<\infty$.
\begin{enumerate}
\item[(i)] If $u_0\in H^m$ and $f\in L^1(0,T;H^m)$, $m$ a nonnegative integer, then $u\in\ct([0,T];H^m)$ and $\nabla u\in L^q(0,T;H^m)$. For data of every such order and a force smooth in time on $(0,T]$ with values in every $H^m$, the solution is smooth for $t>0$.
\item[(ii)] If $f\in L^\infty(0,T;L^2)$, then $u\in\ct((0,T];H^2)$ and
\[
 \sup_{0<t\le T}t^\beta\|\Delta u(t)\|_2<\infty,\qquad
 \lim_{t\downarrow0}t^\beta\|\Delta u(t)\|_2=0 .
\]
\item[(iii)] If $f=0$, then for each $0<t\le T$ and $0<\varepsilon\le1$,
\begin{equation}\label{exact}
 u(t)\in H^{2+\varepsilon}\quad\Longleftrightarrow\quad u_0\in H^\varepsilon .
\end{equation}
\end{enumerate}
\end{thm}
\end{framed}\end{minipage}\par\smallskip

To state the sense in which the exponents are sharp we only require, for the unforced equation, a weakly continuous $L^2$-valued solution of \eqref{integrated} satisfying
\begin{equation}\label{kinetic}
                  \|u(t)\|_2\le\|u_0\|_2,\qquad 0\le t\le T.
\end{equation}
A selection assigns one such solution to each datum under consideration.
\par\smallskip\noindent\begin{minipage}{\linewidth}
\begin{framed}
\begin{thm}[Sharpness for uniform continuous dependence]\label{sharp}
Let $d\ge3$, $\bb<\beta\le1$, $f=0$ and $T>0$. In every open ball of $\slg$ there are two sequences of smooth compactly supported solenoidal initial velocities $u_{0,n},v_{0,n}$ and times $t_n\downarrow0$ such that
\[
 \|u_{0,n}-v_{0,n}\|_2\longrightarrow0,\qquad
 \liminf_{n\to\infty}\|u_n(t_n)-v_n(t_n)\|_2>0
\]
for every choice of the corresponding weakly continuous solutions satisfying \eqref{kinetic}. In particular no such selection is uniformly continuous on that ball into $L^\infty(0,T;L^2)$.
\end{thm}
\end{framed}\end{minipage}\par\smallskip

Thus in dimensions three and four the exact upper endpoints for the existence of a selection satisfying \eqref{kinetic} and uniformly continuous on balls are $4/5$ and $2/3$. Theorem~\ref{sharp} implies neither nonuniqueness at a fixed datum nor blowup.

\newpage
In dimension five the energy class gives the spatial exponent $10/3$, whereas the tensor estimate in Theorem~\ref{main} uses $4$. We apply $I_t^{1-\beta}$ to the energy equation before ordinary time integration. This gives a bound on the gradient at each positive time and a bound on its changes over the preceding times.

For $d=5$, $f=0$ and $0<\beta\le4/7$, write $u$ for the local solution of Proposition~\ref{five} and $T_*$ for its maximal time in the class \eqref{fivenorm}. We call $U$ a global limit if one subsequence of the $U_N$ in \eqref{regfive} converges to $U$ in $\ct([0,T];\slg)$ for every $T<\infty$. In \eqref{regfive}, $a_N=\smooth_N U_N$ enters the tensor and $\smooth_N$ is a smooth spatial frequency cutoff at scale $N$.
\par\medskip\noindent\begin{minipage}{\linewidth}
\begin{framed}
\begin{thm}[Global existence and continuation in dimension five]\label{fiveglobal}
Let $d=5$, $0<\beta\le4/7$, $f=0$ and $u_0\in\slg$.
\begin{enumerate}
\item[(i)] The approximations $U_N$ are relatively compact in $\ct([0,T];\slg)$ on every finite interval. Each global subsequential limit $U$ is a mild energy solution in $\X_T$, agrees with $u$ before $T_*$ and satisfies
\[
 \sup_{0<t\le T} t^{\beta/2}\|\nabla U(t)\|_2\le C_{\beta,\nu,\|u_0\|_2,T},
 \qquad \lim_{t\downarrow0}t^{\beta/2}\|\nabla U(t)\|_2=0 .
\]
At $\beta=4/7$ the constant is independent of $T$. The path $U$ is locally H\"older continuous in $L^2$ at positive times with exponent $1-3\beta/4$ and satisfies \eqref{oscfive}. The squared norm $t\mapsto\|U(t)\|_2^2$ is locally H\"older continuous on $(0,\infty)$ with exponent $1-\beta/4$.
\item[(ii)] For $0<T<\infty$, $T<T_*$ if and only if
\begin{equation}\label{checkfive}
 \liminf_{N\to\infty}\|a_N\|_{L^{1/(1-\beta)}(0,T;L^5)}<\infty .
\end{equation}
For $T<T_*$ there is uniqueness among energy solutions. On the open set of data with $T<T_*$ the solution map into $\X_T$ is real analytic. For $0<t\le T$ and $0<\varepsilon\le1$ we have \eqref{exact}, and $u\in\ct((0,T];H^2)$.
\item[(iii)] If $T_*<\infty$, write $\logtime(t)=1+\log(T_* /(T_*-t))$. Then
\begin{equation}\label{ratefive}
 \limsup_{t\uparrow T_*}
 \frac{(T_*-t)^{4(1-\beta)/3}\|u(t)\|_6}
      {[\logtime(t)\log(\ee+\logtime(t))]^{1/6}}=\infty .
\end{equation}
\end{enumerate}
\end{thm}
\end{framed}\end{minipage}\par\medskip
In particular, on the interval of uniqueness in dimension five we have the same gain of exactly two derivatives as in dimensions three and four. This assertion concerns each fixed positive time. It holds even at $\beta=4/7$.

In \eqref{checkfive} we estimate the whole velocity in $L^5$. In Proposition~\ref{multtest} we keep the sign of its contribution to the energy of a solenoidal variation $w$. Write $\strain(v)$ for the supremum of the positive part of $\int (w\cdot\nabla)w\cdot v$ over smooth compactly supported solenoidal $w$ with $\|\nabla w\|_2=1$. We have $\strain(v)\le\mult(v)\le C\|v\|_5$, where $\mult$ is the multiplication norm in \eqref{multfive}. The inequality $T<T_*$ is equivalent to
\[
 \liminf_{N\to\infty}\frac{1}{\log N}
  \int_0^T\strain(a_N(s))^{1/(1-\beta)}\,\dd s<\varepsilon_0
\]
for a fixed $\varepsilon_0>0$. For $u$ itself we use only the five variations $w=\partial_j u$, $1\le j\le5$, and take the positive part after summing their contributions. See \eqref{actual} and Corollary~\ref{signedrate}.

At $\beta=4/7$ the power of $T_*-t$ in \eqref{ratefive} is $4/7$, and Proposition~\ref{five} gives global uniqueness for small data. For arbitrary data and $0<\beta\le4/7$ whether $T_*=\infty$ and whether all global limits agree remain open here.

\newpage
\subsection*{Relation to other work}
In \cite{A26a,A26b} a weight constant along the Burgers direction preserves the cancellation of the scalar quadratic flux. For a smooth incompressible velocity and a spatial test function $\omega$ the corresponding contribution to the localized kinetic energy equation is
\[
 \int_{\Rd}(\tfrac12|u|^2+\press)\,u\cdot\nabla\omega\,\dd x .
\]
There is no prescribed direction along which to take $\omega$ constant to eliminate this term for all velocities. We estimate both parts of the flux in the proof of Lemma~\ref{tightfive}.

The time-fractional Navier--Stokes equations studied by de Carvalho-Neto and Planas \cite{CP15} illustrate the Caputo formulation with ordinary convection on the right. Li and Yang \cite{LY18} use Riemann--Liouville viscosity in a planar stochastic problem. Fritz \cite{F27} studies a three-dimensional fluid with distributed relaxation viscosity. The Fourier coercivity of that viscosity and the resulting time integrability are particularly relevant here. Fritz states uniqueness for Fourier-regular weak solutions when the memory exponent in the notation of \cite{F27} is at most $1/2$. We use the improved time integrability on both the velocity and its variation, prove a linear estimate for general tensor forcing, and use the full preceding history in proving stability. We state the solution classes explicitly because the term \emph{energy solution} can refer to different time regularity requirements.

At $\beta=1$ the system is the usual Navier--Stokes equation. The smooth forced construction reported by OpenAI \cite{O26} starts from rest. The unforced construction announced by Alp\"oge and Buckmaster \cite{AB26} uses smooth initial data. The accompanying repository for the November~20, 2026 version of \cite{AB26} distinguishes the formalization from the certificate and its interval arithmetic verification. Our proofs are independent of both announcements. Theorems~\ref{main} and \ref{regularity} apply to the forced and unforced fractional equations under the respective hypotheses on the data. In Section~\ref{limit} we prove convergence at rate $O(1-\beta)$ on regular intervals of a smooth classical solution, keeping the same input $f$ inside the integral in \eqref{pide}.

\section{The time-fractional heat kernel and the energy identity}\label{kernels}
\subsection*{The projected and unprojected equations}
Time identities involving the initial value are causal distributional identities on $(-\infty,T)$. We extend time-dependent quantities by zero to negative times and a prescribed initial value as $\one_{t>0}u_0$. The Caputo formula differentiates the integral of the extension of $u-u_0$. We use a dot for the ordinary positive-time derivative of a path, extended by zero \emph{after} differentiation. The Caputo derivative agrees with
$I_t^{1-\beta}\dot u$ for absolutely continuous functions with trace $u_0$. We set $I_t^0$ equal to the identity. At $\beta=1$ we use $\partial_t[\one_{t>0}(u-u_0)]$, the ordinary derivative on positive times with the initial condition included.
We write $(I^\gamma g)(t)=I_t^\gamma g$ and use $*$ for convolution in time and $*_x$ for spatial convolution. For $\gamma,\lambda>0$ the beta integral gives $I^\gamma I^\lambda=I^{\gamma+\lambda}$. In particular, with the preceding extensions,
\[
 I^\beta\Db u=\partial_t I^1(u-u_0)=u-u_0,\qquad
 \partial_t I^{1-\beta}I^\beta g=g .
\]
These equalities follow first for locally integrable paths by Fubini's theorem and then for causal distributions by differentiation. Thus the convection integral in \eqref{integrated} has ordinary time measure even at $\beta=1/2$.

For a weak solution in $L^\infty(0,T;\slg)$ we recover \eqref{pide} with
\[
 \ft{\press}(t,\xi)=
 -\frac{\ii\xi\cdot\ft f(t,\xi)}{|\xi|^2}
 -\sum_{i,j=1}^d\frac{\xi_i\xi_j}{|\xi|^2}\,\ft{u_i u_j}(t,\xi),
 \qquad \xi\ne0 .
\]
Here the hat denotes the spatial Fourier transform. For $f\in L^1(0,T;L^2)$ the first term is locally integrable since $|\xi|^{-1}\in L^2_{\loc}$ in our dimensions. The second is bounded in frequency by $C\|u(t)\|_2^2$. This defines a locally time-integrable distributional pressure with
$\nabla\press=(\Id-\Psol)(f-\Div(u\otimes u))$.

Indeed on each frequency annulus we may apply $\LeraySymbol$ to an arbitrary smooth test supported there. The inverse transform of the resulting test is solenoidal and Schwartz. Thus the projected identity holds on the annulus. Its defect, after testing in time, belongs to $H^{-m_0}$ for any integer $m_0>d/2+2$. For the convection term use $|\ft{u_i u_j}|\le C\|u\|_2^2$ and the multiplier bound $C|\xi|$ for $\Psol\Div$. The spatial Fourier transform of the defect is therefore a weighted $L^2$ function. Being supported at zero, it vanishes. Subtracting $u_0$ and applying $\partial_t I_t^{1-\beta}$ now gives \eqref{pide}. The causal convolution identities also give the reverse implication for this pressure. Injectivity of $I_t^{1-\beta}$ on causal distributions follows by applying $\partial_t I_t^\beta$. Thus two pressures for the same velocity and force differ by an additive locally integrable function of time, provided their pairings with spatial Schwartz functions belong to $L^1_{\loc}([0,T))$. Indeed their difference has zero spatial gradient. Testing against a spatial function of integral one identifies the function of time.

The convention at zero is essential. For $0<\beta<1$,
$\partial_t I_t^{1-\beta}(\one_{t>0}t^{\beta-1}/\Gamma(\beta))$ is the delta function at zero. Testing only on the open positive time axis would miss this term.

\subsection*{The linear solution operator}
Our Fourier transform in $k$ variables is unitary,
\[
 \ft g(\xi)=(2\pi)^{-k/2}\int_{\R^k}\ee^{-\ii x\cdot\xi}g(x)\,\dd x .
\]
We use $k=d$ in space and $k=1$ in time, denoting the latter transform by $\Ltime$ with dual variable $\tau$. Let
$E_{\beta,\gamma}(z)=\sum_{j\ge0}z^j/\Gamma(\beta j+\gamma)$,
$E_\beta=E_{\beta,1}$, and define the time-fractional heat kernel $K_\beta^\nu$ and its operators $\sg(t)g=K_\beta^\nu(t,\cdot)*_x g$ by
\begin{equation}\label{resolvent}
 \ft{\sg(t)g}(\xi)=E_\beta(-\nu t^\beta|\xi|^2)\ft g(\xi).
\end{equation}
The Laplace transform of the multiplier, at $\sigma>0$, is
$\sigma^{\beta-1}/(\sigma^\beta+\nu|\xi|^2)$. For a tensor $F$ in place of $u\otimes u$, \eqref{integrated} has the following representation under the hypotheses of Lemma~\ref{linear}
\begin{equation}\label{mild}
 v(t)=\sg(t)v_0+\int_0^t\sg(t-s)\Psol f(s)\,\dd s
                -\int_0^t\sg(t-s)\Psol\Div F(s)\,\dd s .
\end{equation}
To see this locally in time, first restrict to bounded frequencies. The absolutely convergent Mittag--Leffler series gives
$\sg+\nu I_t^\beta\Lambda^2\sg=\Id$ as an operator identity at each $t\ge0$. Applying this identity to the initial datum and convolving it with $\Psol(f-\Div F)$ gives the integrated equation by associativity. Iteration proves uniqueness as in Lemma~\ref{linear}. For $0<\beta<1$ omission of $I_t^{1-\beta}$ from \eqref{pide} gives the forcing multiplier $t^{\beta-1}E_{\beta,\beta}(-\nu t^\beta|\xi|^2)$ at elapsed time $t$, whose Laplace transform is $(\sigma^\beta+\nu|\xi|^2)^{-1}$.

For $t>0$, $K_\beta^\nu(t,\cdot)$ is the density at time $t$ of a Brownian motion started at zero and run at an independent inverse stable time, with spatial generator $\nu\Delta$. Write $\prob$ for the probability measure and $\mathbb E$ for expectation. For $0<\beta<1$ let $\subord_s$ be a stable subordinator with $\mathbb E\ee^{-\sigma \subord_s}=\ee^{-s\sigma^\beta}$, and let $\clock_t=\inf\{s:\subord_s>t\}$. For $\beta=1$ use $\clock_t=t$. Then
\begin{equation}\label{sub}
 \sg(t)g=\mathbb E[\ee^{\nu \clock_t\Delta}g],\qquad
 \clock_t\ \stackrel{\rm law}{=}\ t^\beta \clock_1 .
\end{equation}
For $0<\beta<1$, $\subord_s$ has no atom at $t>0$ for $s>0$. Transforming $\prob(\clock_t>s)=\prob(\subord_s\le t)$ in $t$ gives $\ee^{-s\sigma^\beta}/\sigma$. Taking the negative $s$-derivative gives $\sigma^{\beta-1}\ee^{-s\sigma^\beta}\,\dd s$. Integration against $\ee^{-\nu s|\xi|^2}$ proves the representation, and scaling gives the law in \eqref{sub}. See also \cite{MS13}. At $\beta=1$ both identities hold directly with the deterministic clock. At $\beta=1/2$ the clock $\clock_t$ has the law of $\sqrt2\,|B_t|$ for a standard real Brownian motion $B$, as follows by transforming its density $(\pi t)^{-1/2}\exp(-s^2/(4t))$ in $t$. In particular, for almost every $x$,
\[
 K_{1/2}^\nu(t,x)=\int_0^\infty
 \frac{\exp(-|x|^2/(4\nu s))}{(4\pi\nu s)^{d/2}}\,
 \frac{\exp(-s^2/(4t))}{\sqrt{\pi t}}\,\dd s .
\]
This is the BTBM density with the indicated normalization of the two Brownian motions. See \cite{A13a,A13b,AZ01}. The equality of the clocks used here is in distribution at each fixed time. In the unforced problem, for example, the same $K_\beta^\nu$ acts on the initial velocity and on the projected flux in \eqref{mild}. In the latter integral the spatial derivative on the kernel is $\partial_{y_j}K_\beta^\nu(t-s,x-y)$ with a plus sign when the projection acts on the first index of the tensor. Indeed $\partial_{y_j}K_\beta^\nu(t-s,x-y)=-\partial_{x_j}K_\beta^\nu(t-s,x-y)$. One may first make this calculation for smooth tensors and then use Lemma~\ref{linear}.

Here and below constants denoted by $C$ may vary. For $0<\beta<1$,
\begin{equation}\label{ml}
 \frac{c_{\beta,0}}{1+x}\le E_\beta(-x)\le\frac{C_\beta}{1+x}
 \quad(x\ge0),\qquad
 \|\Lambda^b\sg(t)g\|_2\le C t^{-b/q}\|g\|_2\quad(0\le b\le2).
\end{equation}
For a short proof, the Laplace transform of $\subord_s$ gives
$\prob(\subord_s\ge1)\le(1-\ee^{-s})/(1-\ee^{-1})$. Conversely, the L\'evy measure
$\beta r^{-1-\beta}\dd r/\Gamma(1-\beta)$ gives a probability
$1-\exp(-s/\Gamma(1-\beta))$ of at least one jump larger than one by time $s$. Hence $\prob(\clock_1\le s)$ is comparable with $\min(s,1)$. Moreover $\prob(\clock_1\le s)\le C\min(s,1)$ with an absolute $C$, also for the deterministic clock. Integrating $\ee^{-xs}$ against this distribution gives the multiplier bounds in \eqref{ml} by parts. The upper estimate holds also for $\beta=1$.
More explicitly, put $F_\beta(s)=\prob(\clock_1\le s)$. For $x>0$ we have
\[
 E_\beta(-x)=\int_0^\infty \ee^{-y}F_\beta(y/x)\,\dd y,\qquad
 \int_0^\infty\ee^{-y}\min(y/x,1)\,\dd y=\frac{1-\ee^{-x}}x .
\]
The latter quotient is comparable with $(1+x)^{-1}$. At $x=0$ use $E_\beta(0)=1$. For the spatial estimate in \eqref{ml}, $x=\nu t^\beta|\xi|^2$ gives
$|\xi|^b E_\beta(-x)\le C(\nu t^\beta)^{-b/2}$ since $b\le2$.

The unforced scaling and its effect on the initial norm are
\begin{equation}\label{scaling}
 u_\lambda(t,x)=\lambda^{2/\beta-1}u(\lambda^{2/\beta}t,\lambda x),
 \qquad
 \|u_\lambda(0)\|_2=\lambda^{2/\beta-1-d/2}\|u_0\|_2 .
\end{equation}
This follows by substitution in \eqref{integrated}. In the equation without the integral on convection the amplitude exponent is $1$ for every $\beta$. Scaling locates $\bb$ in our problem. The estimates below determine what holds there.

\subsection*{Dissipation on a finite interval}
For a real Hilbert space $H$, $g\in L^2(0,t;H)$ and $\alpha=1-\beta$, put
\begin{equation}\label{quad}
 \Q_t(g)=\sin(\pi\beta/2)
 \int_{\R}|\tau|^{1-\beta}\|
     \Ltime[\one_{(0,t)}g](\tau)\|_H^2\,\dd\tau .
\end{equation}
The extension in \eqref{quad} is zero on both sides of $(0,t)$. The Fourier norm is in the complexification of $H$. We allow $+\infty$ and set $\Q_0=0$. For $\beta=1$ this is the squared $L^2(0,t;H)$ norm. For spatial gradients $H$ is the corresponding tensor $L^2$ space. In the next lemma we also need the pairing
\[
 \Tpair(g,z)=\int_0^t\ip{\Dr g(s)}{z(s)}_H\,\dd s
\]
for two absolutely continuous paths on $[0,t]$. The order of the arguments matters.

\begin{lem}\label{coer}
For an absolutely continuous $g$ on $[0,t]$ with values in $H$,
\begin{equation}\label{coercive}
 \int_0^t\ip{\Dr g(s)}{g(s)}_H\,\dd s
   =\Q_t(g)\ge c_\beta\|g\|_{L^q(0,t;H)}^2 .
\end{equation}
The inequality on the right holds whenever $\Q_t(g)$ is finite, with constant independent of $t$.
For two absolutely continuous paths $g,z$,
\begin{equation}\label{onepair}
 |\Tpair(g,z)|\le
 \frac{\Q_t(g)^{1/2}\Q_t(z)^{1/2}}{\sin(\pi\beta/2)} .
\end{equation}

\end{lem}
\begin{proof}
For $0<\alpha<1$ the derivative of convolution with
$\one_{s>0}s^{-\alpha}/\Gamma(1-\alpha)$ has Fourier multiplier
$(\ii\tau)^\alpha$, obtained first with exponential damping of the kernel. Its real part is $\cos(\pi\alpha/2)|\tau|^\alpha$. Write $G=\one_{(0,t)}g$, $Z=\one_{(0,t)}z$. In the complexification take the inner product linear in its first argument. The multiplier identity gives
\[
 \Tpair(g,z)=\operatorname{Re}\int_{\R}
  (\ii\tau)^\alpha\ip{\Ltime G(\tau)}{\Ltime Z(\tau)}_H\,\dd\tau ,
 \qquad
 (\ii\tau)^\alpha=|\tau|^\alpha
 \ee^{\ii\pi\alpha\,\operatorname{sgn}(\tau)/2}.
\]
To justify this at the endpoints, both $G$ and $Z$ are bounded and of bounded variation. Their Fourier transforms are $O((1+|\tau|)^{-1})$. In particular $|\tau|^\alpha(1+|\tau|)^{-2}$ is integrable, including the contribution of the two jumps. The causal derivative of order $\alpha$ of $G$ is locally integrable, being the convolution of the kernel with the finite measure $G'$. Mollifying both extensions on the line with smooth compactly supported approximate identities gives convergence in $\HH^{\alpha/2}$ and convergence of the fractional derivatives of order $\alpha$ in $L^1$ on compact sets. The mollifications are uniformly bounded with supports in a common compact set. Their almost everywhere convergence and the preceding $L^1$ convergence justify the pairing. Outside $(0,t)$ the multiplier's output is paired with zero. Inside, causality gives exactly $\Dr g$. For $z=g$ taking the real part gives \eqref{quad}. For general $z$ take the modulus of the full multiplier and use Cauchy--Schwarz with weight $|\tau|^\alpha$. This proves \eqref{onepair}.

Finally the homogeneous Sobolev inequality in one time variable has exponent $2/(1-\alpha)=q$. Its Hilbert-valued version follows by applying the scalar inequality to $\|G\|_H$ and using the reverse triangle inequality in the double integral for the fractional seminorm. For $\alpha=0$ both assertions follow from Plancherel.
\end{proof}

The next estimate gives a precise meaning to the last integral in \eqref{mild}, including the case in which the integral of the spatial $L^2$ norm of the integrand diverges at a fixed terminal time.
\begin{lem}\label{linear}
Let $v_0\in\slg$, $f\in L^1(0,T;L^2)$ and $F\in L^{q'}(0,T;L^2)$. The tensor integral in \eqref{mild} is a Bochner integral in $H^{-1}$. We use its continuous $L^2$ version. Formula \eqref{mild} defines $v\in\X_T$ and
\begin{equation}\label{linest}
 \|v\|_{\X_T}\le C_{\beta,\nu}
  \big(\|v_0\|_2+\|f\|_{L^1L^2}+\|F\|_{L^{q'}L^2}\big).
\end{equation}
For every $t\in[0,T]$,
\begin{equation}\label{linid}
 \tfrac12\|v(t)\|_2^2+\nu\Q_t(\nabla v)
 =\tfrac12\|v_0\|_2^2+\int_0^t
       \big(\ip{f}{v}+\ip{F}{\nabla v}\big)\,\dd s .
\end{equation}
All pairings on the right are spatial $L^2$ pairings. The formula gives the unique solenoidal solution of the linear integrated equation in $L^1(0,T;L^2+L^4)$, with equality understood almost everywhere.
\end{lem}
\begin{proof}
Cut off all data at $|\xi|\le N$ by the orthogonal projection $\fftcut_N$. On this subspace $\Delta$ is bounded and the series for $\sg$ has an integrable time derivative on every bounded interval, bounded by $C_{N,T}t^{\beta-1}$. Write $v_N$ for the truncated solution and $H_N^{\rm lin}=\fftcut_N\Psol(f-\Div F)$. Since $H_N^{\rm lin}\in L^1(0,T;L^2)$ and $\sg(0)=\Id$, differentiation of the convolution gives
\[
 \dot v_N(t)=\sg'(t)\fftcut_Nv_0+H_N^{\rm lin}(t)+(\sg'*H_N^{\rm lin})(t)
      \quad\hbox{in }L^1(0,T;L^2).
\]
Indeed insert $\sg(r)=\Id+\int_0^r\sg'(s)\,\dd s$ on this subspace and use Fubini's theorem. This proves absolute continuity. For the moment omit the subscript $N$. Pair the ordinary derivative of the integrated equation with $v$ and apply Lemma~\ref{coer}. This gives \eqref{linid} for truncated data. The absolute value of the work integral is at most
\[
 \|f\|_{L^1L^2}\sup_{s\le t}\|v(s)\|_2
   +\|F\|_{L^{q'}L^2}\|\nabla v\|_{L^q(0,t;L^2)} .
\]
Write $a_0=\|v_0\|_2$, $f_*=\|f\|_{L^1L^2}$, $F_*=\|F\|_{L^{q'}L^2}$, $M_v=\sup_{s\le T}\|v(s)\|_2$, $H_v=\|\nabla v\|_{L^qL^2}$ and $c=\nu c_\beta$ with $c_\beta$ as in \eqref{coercive}. Take the supremum for the kinetic term and use \eqref{coercive} at $T$ for the gradient. Adding gives
\[
 \tfrac12 M_v^2+cH_v^2
 \le a_0^2+2f_*M_v+2F_*H_v,\qquad
 \tfrac14 M_v^2+\tfrac c2H_v^2\le a_0^2+4f_*^2+2F_*^2/c .
\]
These bounds give \eqref{linest} independently of the cutoff and of $T$. Applying them to differences gives convergence in $\X_T$. By \eqref{linid} for differences the gradients are Cauchy also in $\Q_t^{1/2}$, uniformly for $0\le t\le T$, since both work terms for the difference tend to zero uniformly in $t$. Strong $L^2(0,t;L^2)$ convergence identifies the limit of the weighted Fourier transforms, first on bounded frequency intervals. This proves \eqref{linid} at every $t$. The tensor integral converges in $H^{-1}$ by ordinary Bochner integration since $\Psol\Div:L^2\to H^{-1}$ is bounded. In fact the uniform $H^{-1}$ error in this integral is at most $C T^{1/q}\|(\Id-\fftcut_N)F\|_{L^{q'}L^2}$. The initial term and the ordinary force integral converge uniformly in $L^2$ by contractivity. Subtracting them from the $\X_T$ limit identifies the tensor integral in $H^{-1}$ at every time with a continuous $L^2$ path.

For uniqueness, localize a homogeneous difference away from $\xi=0$ by a smooth compactly supported Fourier multiplier. On its support we can replace $\Delta$ by a multiplier with symbol $-|\xi|^2\chi(\xi)$ for a larger smooth cutoff $\chi$ equal to one on that support. Its kernel is integrable, so the multiplier is bounded on $L^2+L^4$. More precisely, the localized difference $b$ satisfies $b=\nu I^\beta\Delta b$, since its Fourier support is separated from zero and the solenoidal projection is smooth there. Iterating this identity $j$ times bounds the $L^1$ time norm of the localized difference in $L^2+L^4$ by its own $L^1$ time norm times $C^j T^{j\beta}/\Gamma(1+j\beta)$. The limit is zero. Use a countable covering by annuli to obtain spatial Fourier support at zero for almost every time. A distribution with spatial Fourier support at zero is a polynomial, and no nonzero polynomial belongs to $L^2+L^4$. Indeed every function in the sum space has superlevel sets of finite measure at every positive level, by Chebyshev applied to its two summands.
\end{proof}

\begin{rem}[The tensor integral at a fixed time]\label{rem:int}
For $\beta=\bb$ in each of dimensions three, four and five, a path in $\X_1\cap\Y_1$ can fail to give an absolutely convergent $L^2$ integral at $t=1$ in \eqref{mild}. In dimension five the path can also belong to $L^{21/10}(0,1;L^6)$.

Indeed let $\phi=(\partial_2\psi,-\partial_1\psi,0,\ldots,0)$, where $\psi\in C_c^\infty(\Rd)$ agrees with $x_1^2 x_2$ near $(1,1,0,\ldots,0)$. Write $B_\phi=\Psol\Div(\phi\otimes\phi)$. Before projection the first two components of the convection there are $2x_1^3,2x_1^2x_2$. The difference of their cross derivatives is $4x_1x_2$, so $B_\phi\ne0$. For $0\le s<1$ put
\[
 r=1-s,\qquad \lambda=r^{-1/q},\qquad
 v(s,x)=\frac{\lambda^{d/2}\phi(\lambda x)}{\sqrt{\log(\ee/r)}},
 \qquad v(1)=0 .
\]
Then $v\in\ct([0,1];\slg)$. The integrands for the gradient and the $L^4$ conditions, respectively, are
\[
 \|\nabla v(s)\|_2^q=\frac{\|\nabla\phi\|_2^q}{r[\log(\ee/r)]^{q/2}},
 \qquad
 \|v(s)\|_4^{2q'}=\frac{\|\phi\|_4^{2q'}}{r[\log(\ee/r)]^{q'}} .
\]
Both are integrable since $q=1+d/2>2$ and $q'>1$. In dimension five the corresponding expression for $\|v(s)\|_6^{21/10}$ has logarithmic exponent $21/20>1$. On the other hand, $r^\beta\lambda^2=1$ and $\lambda^{1+d/2}=r^{-1}$. By \eqref{resolvent} and homogeneity of $\LeraySymbol$,
\[
 \|\sg(1-s)\Psol\Div(v\otimes v)(s)\|_2
 =\frac{\|\sg(1)B_\phi\|_2}{r\log(\ee/r)} .
\]
The numerator is positive by \eqref{ml} and the right side has infinite integral. This example concerns a trial path. For the solutions in Theorem~\ref{fiveglobal}(i) we prove absolute convergence separately.
\end{rem}

\section{Global existence and dependence on the data}\label{global}
We first construct a global solution before imposing either of the two restrictions used in the uniqueness argument. This also provides the solutions to which Theorem~\ref{sharp} applies.

We shall use the density of compactly supported smooth solenoidal fields in $\slg$ and in $H^1\cap\slg$ in their respective norms. First approximate in Fourier space by smooth functions supported on annuli and apply $\LeraySymbol$ there, preserving conjugate symmetry for real fields. For each resulting Schwartz field $v$, the skew-symmetric Schwartz tensor $\mathsf D$ given by
\[
 \ft{\mathsf D_{ij}}(\xi)=-\ii\frac{\xi_j\ft v_i(\xi)-\xi_i\ft v_j(\xi)}{|\xi|^2}
\]
satisfies $\Div\mathsf D=v$. Its Fourier transform is set equal to zero near the origin. If $\chi$ is a smooth compactly supported function equal to one near zero, then $\Div(\chi(\cdot/R)\mathsf D)$ is solenoidal by skew symmetry and converges to $v$ in $H^1$ as $R\to\infty$.
\begin{prop}\label{weak}
For every $d\ge3$, $0<\beta\le1$, $u_0\in\slg$ and
$f\in L^1_{\loc}(\Rp;L^2)$, there is a weakly continuous global solution in $\E_T$ for every finite $T$, with
\begin{equation}\label{weakenergy}
 \tfrac12\|u(t)\|_2^2+\nu\Q_t(\nabla u)
 \le \tfrac12\|u_0\|_2^2+\int_0^t\ip{f(s)}{u(s)}\,\dd s .
\end{equation}
It is strongly continuous at zero.
\end{prop}
\begin{proof}
Insert $\fftcut_N$ on the data and on $\Psol\Div(u_N\otimes u_N)$ in \eqref{integrated}. The unknown takes values in the band limited subspace $\fftcut_N\slg$. The quadratic map there is locally Lipschitz in $L^2$ since
$\|\fftcut_N\Psol\Div(w\otimes v)\|_2\le C_d N^{1+d/2}\|w\|_2\|v\|_2$.
Write $G_{N,a}$ for the linear data terms in \eqref{mild} plus the truncated nonlinear integral over $(0,a)$, where the solution is known up to $a$. For $a=0$ this integral is zero. Fix a finite upper time $T>a$. By strong continuity and dominated convergence $G_{N,a}$ is continuous on $[a,T]$. Let $R=2(1+\sup_{[a,T]}\|G_{N,a}\|_2)$ and $L_N^{\rm cut}=C_d N^{1+d/2}$. On the closed ball of radius $R$ in $\ct([a,a+h];\fftcut_N\slg)$ the mild map has norm and Lipschitz constant bounded, respectively, by
\[
 \sup_{[a,T]}\|G_{N,a}\|_2+L_N^{\rm cut}hR^2,\qquad 2L_N^{\rm cut}hR .
\]
Take $a+h\le T$ and $2L_N^{\rm cut}hR\le1/2$. The ball is invariant and the map is a contraction. If a solution stays bounded up to a finite terminal time $a$, the integral over $(0,a)$ still defines $G_{N,a}$ continuously at $a$ and gives the left limit there. The same argument extends the solution.

The finite frequency equation is absolutely continuous as in Lemma~\ref{linear}. Since $\fftcut_N$ is self-adjoint and $\fftcut_Nu_N=u_N$, the convection term vanishes upon testing. The identity follows by integration by parts, or by inserting cutoffs tending to one, as $u_N\in L^2\cap L^\infty$. Thus \eqref{weakenergy} holds with equality for $u_N$ and projected data. On any $[0,t]$ in the interval of existence, $M^{(N)}(t)=\sup_{s\le t}\|u_N(s)\|_2$ satisfies
\[
 M^{(N)}(t)^2\le\|u_0\|_2^2+2M^{(N)}(t)\|f\|_{L^1(0,t;L^2)}.
\]
This precludes a finite end to the interval of existence. The equality and Lemma~\ref{coer} now give
\begin{equation}\label{approx}
 \sup_N\big(\|u_N\|_{\E_T}+\sup_{t\le T}\Q_t(\nabla u_N)^{1/2}\big)
 \le C_{\beta,\nu}(\|u_0\|_2+\|f\|_{L^1(0,T;L^2)}).
\end{equation}
The proof uses no monotonicity in $t$ of $\Q_t$.

Choose an integer $m_0>d/2+2$. The convection terms are bounded in
$L^\infty(0,T;H^{-m_0})$ by $C\sup_s\|u_N(s)\|_2^2$, using the Fourier multiplier of $\Psol\Div$ and the $L^1$ bound on the tensor. Also
$\|\Delta u_N\|_{H^{-m_0}}\le\|u_N\|_2$. The integral of order $\beta$ of a bounded function has modulus at most $C_\beta h^\beta$ times its bound, since for $0\le s<t=s+h$ the new part and the absolute change of the old weights have total integral
\[
 \frac{h^\beta}{\Gamma(1+\beta)}
 +\frac{s^\beta-t^\beta+h^\beta}{\Gamma(1+\beta)}
 \le\frac{2h^\beta}{\Gamma(1+\beta)} .
\] Thus \eqref{integrated} gives a uniform modulus in $H^{-m_0}$ bounded by
\[
 C_T(h^\beta+h)+\sup_{|J|\le h}\int_J\|f(s)\|_2\,\dd s
\]
for intervals $J\subset[0,T]$. Multiply by a compactly supported smooth spatial cutoff $\zeta$. At each time the bounded $L^2$ family with this fixed compact support is relatively compact in $H^{-m_0}(\Rd)$ by local Rellich compactness and duality. The modulus and Arzel\`a--Ascoli give a subsequence converging in $\ct([0,T];H^{-m_0})$ after multiplication by $\zeta$. For $b=u_N-u_{N^\prime}$ along this subsequence, interpolation gives
\[
 \|\zeta b\|_{L^2L^2}
 \le \|\zeta b\|_{L^2 H^{-m_0}}^{1/(m_0+1)}
       \|\zeta b\|_{L^2 H^1}^{m_0/(m_0+1)} .
\]
The last factor stays bounded since $q\ge2$. This gives strong local space-time $L^2$ convergence.

Choose one diagonal subsequence over expanding balls and integer terminal times. Against each compactly supported smooth test the pairings converge uniformly in time on every $[0,T]$ by the localized convergence in $H^{-m_0}$. For a general $L^2$ test the error of replacing it by such a test is bounded by \eqref{approx} times the $L^2$ approximation error, uniformly in time and in the index. At each $t$ the limiting functional therefore represents an $L^2$ vector $u(t)$, with weak convergence to it along this same subsequence. The limit is weakly continuous. The tensors converge in local space-time $L^1$. For a Schwartz solenoidal test $\phi$, $\nabla \fftcut_N\phi\to\nabla\phi$ uniformly, and the tail of $\nabla\phi$ is uniformly small. The global tensor $L^1$ bound thus suffices for passage to the limit. The linear history term passes by dominated convergence against $\Delta\phi$. This proves \eqref{integrated}. The gradients are bounded in $L^q L^2$ and converge in distributions. Hence they converge weakly in $L^q L^2$ on each finite interval. Restriction to $(0,t)$ followed by zero extension gives weak convergence in $L^2(\R;L^2)$ for every $t$, on the same subsequence. Lower semicontinuity of \eqref{quad} follows by truncating the Fourier weight and then increasing the truncation. The work integral converges by weak convergence at each time and domination. We obtain \eqref{weakenergy} and the $\E_T$ bound. At zero weak convergence and \eqref{weakenergy} give strong convergence.
\end{proof}

\subsection*{The two endpoint estimates}
Henceforth in this section assume $d=3,4$ and $\beta\le\bb$. Write
\[
 \theta=1-\frac{1+d/2}{q}=1-\frac{\beta(d+2)}4 .
\]
On each interval $J$ denote by $\Y(J)$ the normed space in \eqref{spaces} with time restricted to $J$. The Gagliardo--Nirenberg inequality gives
\begin{equation}\label{critical}
 \|w\|_{\Y(J)}
 \le C_d |J|^{\theta/2}
 \|w\|_{L^\infty(J;L^2)}^{1-d/4}
 \|\nabla w\|_{L^q(J;L^2)}^{d/4}.
\end{equation}
Indeed $\|w\|_4\le C_d\|w\|_2^{1-d/4}\|\nabla w\|_2^{d/4}$ and $1/(2q')-d/(4q)=\theta/2$. The factor with exponent zero is omitted in dimension four. At the two endpoints \eqref{critical} reads
\[
\begin{array}{c|c|c}
 d& q & \Y_T\\ \hline
 3&5/2& L^{10/3}(0,T;L^4)\\
 4&3& L^3(0,T;L^4).
\end{array}
\]
The spatial exponent $4$ in dimension four is the endpoint of the homogeneous Sobolev embedding of $\HH^1$. In dimension five that embedding gives $10/3$, which explains the separate spatial restriction in this proof.

\begin{proof}[Proof of Theorem~\ref{main}]
For the solution of Proposition~\ref{weak}, \eqref{critical} gives $u\otimes u\in L^{q'}(0,T;L^2)$. For every candidate in $\Y_T$ we have $\|u\otimes u\|_{L^{q'}L^2}=\|u\|_{\Y_T}^2$ and $u\in L^1(0,T;L^2+L^4)$. Fix this tensor and apply Lemma~\ref{linear} to obtain a path in $\X_T$. Its difference from the candidate satisfies the homogeneous linear equation in $L^1(0,T;L^2+L^4)$. By the uniqueness part of the lemma the difference vanishes almost everywhere. Thus the identification precedes the use of the energy equality for the candidate. If the original path is weakly continuous into $L^2$, all its scalar pairings with $L^2$ tests agree everywhere with those of the continuous version, by continuity and almost everywhere equality. For almost every time,
$\ip{u\otimes u}{\nabla u}=0$ by solenoidal smooth approximation in $H^1$ and the embedding in $L^4$. Hence \eqref{linid} gives
\begin{equation}\label{identity}
 \tfrac12\|u(t)\|_2^2+\nu\Q_t(\nabla u)
 =\tfrac12\|u_0\|_2^2+\int_0^t\ip{f(s)}{u(s)}\,\dd s .
\end{equation}
For $M_f=\|f\|_{L^1L^2}+\sqrt{\|f\|_{L^1L^2}^2+\|u_0\|_2^2}$, \eqref{identity} yields
$\sup_t\|u(t)\|_2\le M_f$ and $\|\nabla u\|_{L^qL^2}\le M_f/\sqrt{2\nu c_\beta}$ by Lemma~\ref{coer}. This proves \eqref{bound}. The pressure construction of Section~\ref{kernels} consequently applies to every such solution.

Write $\LL(v_0,f)$ for the first two terms in \eqref{mild}, and $\B(v,w)$ for the last term, including its minus sign, with $F=v\otimes w$. We use the interpretation of Lemma~\ref{linear} for the tensor integral, as illustrated by Remark~\ref{rem:int}. For any interval $J\subset(0,T)$ write $\B_J$ for the same operator with tensor $\one_J v\otimes w$. Lemma~\ref{linear} gives
\begin{equation}\label{bilinear}
 \|\B_J(v,w)\|_{\X_T}\le C_{\B}\|v\|_{\Y(J)}\|w\|_{\Y(J)} .
\end{equation}
The bound \eqref{bilinear} itself follows in every dimension from $\|\one_Jv\otimes w\|_{L^{q'}L^2}\le\|v\|_{\Y(J)}\|w\|_{\Y(J)}$. The restriction on $d$ in this argument is needed for \eqref{critical}. Thus \eqref{bilinear} controls the response on all of $[0,T]$, including times after $J$.

For $u,v\in\Y_T$ consider
\begin{equation}\label{inverse}
 w=g+\B(u,w)+\B(w,v),\qquad g\in\X_T .
\end{equation}
Put $C_*=C_d C_{\B} T^{\theta/2}$ with the constants of \eqref{critical} and \eqref{bilinear}. Partition $(0,T)$ into consecutive intervals $J_j$ so that
$C_*(\|u\|_{\Y(J_j)}+\|v\|_{\Y(J_j)})\le1/2$. The number of intervals can be bounded by
\[
 1+(4C_*)^{2q'}(\|u\|_{\Y_T}^{2q'}+\|v\|_{\Y_T}^{2q'})
\]
by dividing the integral of $\|u\|_4^{2q'}+\|v\|_4^{2q'}$ into pieces of mass at most $(4C_*)^{-2q'}$. On $J_j$ the contribution from all earlier intervals is known. For a trial function on $J_j$ take its zero extension in the two terms involving $\B_{J_j}$. Restrict the resulting sum to $J_j$. This gives a contraction in $\Y(J_j)$ by \eqref{critical} and \eqref{bilinear}. More explicitly, if $\mathcal G_j$ is $g$ plus the contributions of the first $j-1$ intervals, then
\[
 \|w\|_{\Y(J_j)}\le2C_d T^{\theta/2}\|\mathcal G_j\|_{\X_T},
 \qquad \|\mathcal G_{j+1}\|_{\X_T}\le 2\|\mathcal G_j\|_{\X_T},
\]
with the second estimate following again from \eqref{bilinear}. Indeed $\mathcal G_1=g$ and $\mathcal G_{j+1}=\mathcal G_j+\B_{J_j}(u,w)+\B_{J_j}(w,v)$ on the whole interval. Causality leaves the solution on earlier intervals unchanged. After $m$ intervals $\mathcal G_{m+1}$ agrees with $w$ and
$\|w\|_{\X_T}\le2^m\|g\|_{\X_T}$. This proves bounded invertibility in \eqref{inverse}. Every history integral begins at zero.

Use $u\otimes u-v\otimes v=u\otimes(u-v)+(u-v)\otimes v$ and apply \eqref{inverse} to the difference of solutions with $g$ the linear response to the difference of data. This proves uniqueness and the asserted Lipschitz estimate by \eqref{bound} and \eqref{critical}. At either endpoint $\theta=0$, so all the bounds are independent of $T$ on a fixed data ball. Finally the map
\[
 (w,v_0,f)\longmapsto w-\LL(v_0,f)-\B(w,w)
\]
is a continuous polynomial on $\X_T\times\slg\times L^1(0,T;L^2)$ into $\X_T$. Here $\X_T$ is complete since convergence of both components of its norm identifies the limiting gradient by testing in distributions. The derivative of the polynomial in $w$ is invertible at each solution by \eqref{inverse} with $u=v=w$. The analytic implicit function theorem proves real analyticity.
\end{proof}

\section{Spatial smoothing and the initial velocity}\label{smoothing}
The main issue for rough data is the part of the nonlinear integral close to the initial time. We will use a space-time estimate with the measure $\dd t/t$. It gives integrability at zero even when $\theta=0$.

\begin{proof}[Proof of Theorem~\ref{regularity}(i)]
For $\spvec\in\Rd$ let $\transl w(x)=w(x+\spvec)$. The translated solution is the solution with translated data by uniqueness. If the data have $m$ derivatives as stated, then $\spvec\mapsto(\transl u_0,\transl f)$ is $m$ times continuously differentiable into the data space. By Theorem~\ref{main}, $\spvec\mapsto\transl u$ has the same property into $\X_T$. For $m\ge1$ let $\mathbf e_j$ be the $j$th coordinate vector. The difference quotient with increment $\lambda\mathbf e_j$ is the average of the translates of $(\partial_j u_0,\partial_j f)$ along that segment. Strong continuity of translations in $L^2$ and dominated convergence in $L^1(0,T;L^2)$ apply to each derivative through order $m$. Taking the derivatives of the solution at zero in distributions identifies them with its spatial derivatives. Their membership in $\X_T$ gives both assertions.

For smooth data of every order put $g=\Psol(f-\Div(u\otimes u))$. It belongs to $L^1(0,T;H^m)$ and is continuous for positive times in every $H^m$. Iterating \eqref{integrated} gives, for each integer $k\ge1$,
\[
 u=\sum_{j=0}^{k-1}(\nu\Delta)^j
 \left(\frac{t^{j\beta}}{\Gamma(1+j\beta)}u_0+ I_t^{1+j\beta} g\right)
        +(\nu\Delta)^k I_t^{k\beta}u .
\]
Suppose $u$ is $\ell$ times continuously differentiable for positive times into every $H^m$. Then so is $g$, by the algebra property of $H^\sigma$ for $\sigma>d/2$ and the product rule, taking sufficiently many spatial derivatives. Fix $0<s_0<b<T$ and work on $[b,T]$. The part of each integral of $g$ up to $s_0$ is smooth there. Write $I_{s_0+}^\lambda$ for the integral with lower limit $s_0$ and $I_{s_0+}^0=\Id$. Taylor's formula with integral remainder and the composition law give
\[
 (I_{s_0+}^{1+j\beta}g)(t)=
 \sum_{n=0}^{\ell-1}\frac{(t-s_0)^{1+j\beta+n}g^{(n)}(s_0)}
                         {\Gamma(2+j\beta+n)}
       +(I_{s_0+}^{1+j\beta+\ell}g^{(\ell)})(t).
\]
The sum is empty for $\ell=0$. The derivative of order $\ell+1$ of the last term is $I_{s_0+}^{j\beta}g^{(\ell)}$, including $g^{(\ell)}$ when $j=0$. Choose $k\beta>\ell+1$. The same number of derivatives on the remainder of the iteration leaves $(\nu\Delta)^k I_t^{k\beta-\ell-1}u$, continuous into every $H^m$. Induction from $\ell=0$ and spatial Sobolev embedding prove smoothness.
\end{proof}

\subsection*{An estimate in logarithmic time}
Set
\[
 a=\frac{d+2}{4},\qquad \rho=\frac aq,\qquad
 G_u(t)=t^{1/q}\|\nabla u(t)\|_2,\qquad
 Z_u(t)=t^\rho\|\Lambda^a u(t)\|_2.
\]
Write $\|b\|_{r,*;J}=(\int_J|b(t)|^r\,\dd t/t)^{1/r}$ for $1\le r<\infty$, also for unbounded intervals, and omit $J$ for $(0,T)$. In particular $\|G_u\|_{q,*}=\|\nabla u\|_{L^qL^2}$. We retain $\theta=1-(1+d/2)/q$ and use $2\rho=1-\theta\le1$ and $1<a<d/2$.

\begin{lem}\label{log}
Suppose $u,v$ are the solutions of Theorem~\ref{main} for data $(u_0,f)$ and $(v_0,g)$ with $f,g\in L^\infty(0,T;L^2)$. On bounded sets of these data and for $r=2,12$,
\begin{equation}\label{Zest}
  \|Z_{u-v}\|_{r,*}\le C_T
  \big(\|u_0-v_0\|_2+\|f-g\|_{L^\infty L^2}\big).
\end{equation}
The same estimate with $v=0$, $g=0$ applies to $u$.
\end{lem}
\begin{proof}
We first take $u_0,v_0\in\bigcap_{m\ge0}H^m$ and $f,g\in\bigcap_{m\ge0}L^1(0,T;H^m)$ with the same $L^\infty L^2$ hypothesis. For $0<b,c<d/2$ with $b+c>d/2$ we take the homogeneous Sobolev representatives in $L^{2d/(d-2b)}$ and $L^{2d/(d-2c)}$, respectively. Then
\begin{equation}\label{product}
 \|\Lambda^{b+c-d/2}(vw)\|_2
 \le C\|\Lambda^b v\|_2\|\Lambda^c w\|_2 .
\end{equation}
Indeed Cauchy--Schwarz in the Fourier convolution uses the integral
$\int_{\Rd}|\eta|^{-2b}|\xi-\eta|^{-2c}\,\dd\eta=C|\xi|^{d-2b-2c}$ for $\xi\ne0$. Integrability near $0$ and $\xi$ follows from $2b,2c<d$, and at infinity from $2b+2c>d$. The squared multiplier cancels the power of $|\xi|$. Integration of the remaining convolution of squares proves \eqref{product} for Schwartz functions. Approximation and the homogeneous Sobolev embeddings of the two factors identify the limiting product. We use the estimate componentwise, first with $b=1,c=a$ and then with $b=c=a$.

Let $w=u-v$. In the two terms of
$u\otimes u-v\otimes v=u\otimes w+w\otimes v$ use the $\HH^a$ norm of $w$ and the $\HH^1$ norm of the other factor. The product has order $1+a-d/2$, which is $3/4$ for $d=3$ and $1/2$ for $d=4$. After the divergence, the missing order for the $\HH^a$ estimate is $a+1-(1+a-d/2)=d/2$. By \eqref{product} and \eqref{ml} the nonlinear part of $\|\Lambda^a w(t)\|_2$ is bounded by
\[
 C\int_0^t(t-s)^{-d/(2q)}
  \big(\|\nabla u(s)\|_2+\|\nabla v(s)\|_2\big)
                 \|\Lambda^a w(s)\|_2\,\dd s .
\]
The order of the required multiplier is $d/2\le2$. Multiplying by $t^\rho$ and making the change $s=t\ee^{-y}$ gives
\begin{equation}\label{logineq}
 Z_w(t)\le Z_{\LL(u_0-v_0,f-g)}(t)+
 Ct^\theta\int_0^\infty \logker(y)
 \big[(G_u+G_v)Z_w\big](t\ee^{-y})\,\dd y ,
\end{equation}
where
\[
 \logker(y)=\ee^{-(1-(1+a)/q)y}(1-\ee^{-y})^{-d/(2q)}
       \quad (y>0).
\]
Since $q\ge2a>1+a$, the tail decays exponentially. At zero $d/(2q)\le1-1/q$. Thus $\logker(y)\le C y^{-1+1/q}$. In the variable $\log t$ the one-dimensional Hardy--Littlewood--Sobolev inequality maps $L^{\ell_{\rm log}}$ to $L^r$ for $1/\ell_{\rm log}=1/q+1/r$. Indeed $1/q<1/\ell_{\rm log}\le2/5+1/2=9/10$ for $r=2,12$. For $x=\log t$ the source restricted to times in $J\subset(0,T)$ is
$\one_J(\ee^x)(G_u+G_v)(\ee^x)Z_w(\ee^x)$.
Its $L^{\ell_{\rm log}}(\R)$ norm is at most $\|G_u+G_v\|_{q,*;J}\|Z_w\|_{r,*;J}$ by H\"older. Extending by zero, the contribution of source times in any interval $J$ to the norm on the full interval is at most
\begin{equation}\label{mixed}
 CT^\theta\|G_u+G_v\|_{q,*;J}\,\|Z_w\|_{r,*;J}.
\end{equation}

For the linear part of \eqref{logineq}, Plancherel and \eqref{ml} give
\[
 \int_0^\infty t^{2\rho}\|\Lambda^a\sg(t)h\|_2^2\,\frac{\dd t}t
 \le \frac{\nu^{-a}}{\beta}\, C_\beta\|h\|_2^2
           \int_0^\infty \frac{x^{a-1}}{(1+x)^2}\,\dd x .
\]
This is finite for $0<a<2$. The corresponding supremum bound follows from \eqref{ml}, so interpolation gives the estimate for $r=12$. The external force contributes at most $Ct\|f-g\|_{L^\infty L^2}$ pointwise to the weighted linear term.

Divide $(0,T)$ into finitely many consecutive intervals on which the coefficient in \eqref{mixed} is at most $1/2$. This is possible even for the first interval since the $q$-th power is integrable with respect to $\dd t/t$. The number required is bounded in terms of \eqref{bound}, $T^\theta$ and the fixed parameters. Write $D_j=\|Z_w\|_{r,*;J_j}$ and $D_{\rm lin}=\|Z_{\LL(u_0-v_0,f-g)}\|_{r,*}$. These norms are finite by part (i) for the spatially smooth data now under consideration. By causality and \eqref{mixed},
\[
 D_j\le D_{\rm lin}+\tfrac12\sum_{i=1}^j D_i,\qquad
 D_j\le 2D_{\rm lin}+\sum_{i<j}D_i\le 2^j D_{\rm lin}.
\]
This proves \eqref{Zest} for such data.

For general data apply $\fftcut_N$ to the initial values and forces, and solve the full nonlinear equations with these data. The forces converge in $L^1L^2$ by dominated convergence and stay bounded in $L^\infty L^2$. We do not require convergence in the latter norm. In particular $\|\fftcut_N(f-g)\|_{L^\infty L^2}\le\|f-g\|_{L^\infty L^2}$. Theorem~\ref{main} gives convergence in $\X_T$. Denote the corresponding solutions by $u^{[N]},v^{[N]}$. For each $r$ extract a weak limit of $t^\rho\Lambda^a(u^{[N]}-v^{[N]})$ in $L^r((0,T),\dd t/t;L^2)$. Testing on a compact positive-time interval against functions smooth in time and Schwartz in space, move $\Lambda^a$ onto the test. The $\X_T$ convergence identifies the weak limit with $t^\rho\Lambda^a w$. Lower semicontinuity gives \eqref{Zest}, using only the uniform $L^\infty L^2$ bound for the truncated force difference.
\end{proof}

\begin{proof}[Proof of Theorem~\ref{regularity}(ii)]
Write $\conv(u,v)=\Psol\Div(u\otimes v)$. By \eqref{product}, $2a-d/2=1$ gives
\begin{equation}\label{source}
\begin{split}
 \|\conv(u,v)(s)\|_2&\le C s^{-2\rho}Z_u(s)Z_v(s),\\
 \int_0^t\|\conv(u,v)(s)\|_2\,\dd s
 &\le C t^\theta\|Z_u\|_{2,*;(0,t)}\|Z_v\|_{2,*;(0,t)} .
\end{split}
\end{equation}
Use \eqref{ml} to estimate $t^\beta\|\Delta\B(u,v)(t)\|_2$. For $s<t/2$ the bound is a constant times the last expression in \eqref{source}. On $(t/2,t)$ the bound is
\begin{align*}
 C t^\theta\int_{t/2}^t(1-s/t)^{-\beta} Z_u(s)Z_v(s)\,\frac{\dd s}s
 &\le C t^\theta\|Z_u\|_{12,*;(t/2,t)}\|Z_v\|_{12,*;(t/2,t)} .
\end{align*}
Here $\beta\le4/5<5/6$, so the rescaled kernel is in $L^{6/5}$ on $(1/2,1)$. Both bounds tend to zero as $t\downarrow0$. The initial term tends to zero after weighting by dominated convergence in Fourier variables. The weighted force term is bounded by $Ct\|f\|_{L^\infty L^2}$.

For continuity at positive times, the early part of the source is in $L^1L^2$ and the part away from zero is locally in $L^6L^2$. The integral over a terminal interval of length $h$ is bounded in $H^2$ by $C(h^{5/6-\beta}+h^{5/6})$ times the local $L^6L^2$ norm. Away from the terminal singularity use strong continuity of the multiplier. This yields the claimed continuous version. Applying the same bounds to the two terms in the difference, using Lemma~\ref{log}, gives
\begin{equation}\label{LipH}
 \sup_{0<t\le T}t^\beta\|\Delta(u-v)(t)\|_2
 \le C_T(\|u_0-v_0\|_2+\|f-g\|_{L^\infty L^2})
\end{equation}
on bounded sets of the indicated data.
\end{proof}

\subsection*{Why the two derivatives are exact}
For the converse we separate the short initial part of the history from the rest. This allows the initial part to be arbitrarily small in a difference estimate even at $\theta=0$.
\begin{proof}[Proof of Theorem~\ref{regularity}(iii)]
Let $\deltah=\transl-\Id$ and fix $t>0$. First take $0<\varepsilon<1$. We use the characterization
\[
 \int_{\Rd}\frac{\|\deltah b\|_2^2}{|\spvec|^{d+2\varepsilon}}\,\dd \spvec
       =C_{d,\varepsilon}\|\Lambda^\varepsilon b\|_2^2
 \qquad(0<\varepsilon<1),
\]
which follows by Plancherel. For $u_0\in H^\varepsilon$ the forward implication follows by applying \eqref{LipH} to $\transl u$ and $u$ at each $s>0$ and integrating in $\spvec$ with $b=\Delta u(s)$. In fact
\[
 \sup_{0<s\le T}s^\beta\|\Lambda^{2+\varepsilon}u(s)\|_2
      \le C_T\|\Lambda^\varepsilon u_0\|_2 .
\]
The constant is uniform in $\spvec$ since translation preserves the data norm. The low frequencies are controlled by \eqref{bound}.

Conversely suppose $u(t)\in H^{2+\varepsilon}$. Set $\invS(t)=\sg(t)^{-1}$ on $H^2$. By the lower bound in \eqref{ml}, $\invS(t):H^{2+\varepsilon}\to H^\varepsilon$ is bounded, and for $0<s<t$
\[
 \|\invS(t)\sg(t-s)\|_{H^b\to H^b}\le C_\beta(t/(t-s))^\beta,\qquad b\ge0 .
\]
Fix $0<\eta_0<t/2$. By \eqref{source} the source is integrable in $L^2$ at zero. On a terminal interval it is in $L^6$ in time with values in $L^2$. The two estimates in part (ii) thus give absolute convergence of the integral in $H^2$ for this fixed $t$. We may apply the bounded map $\invS(t):H^2\to L^2$ inside it. Splitting at $\eta_0$ gives
\begin{align*}
 u_0&=b_{\eta_0}+\int_0^{\eta_0} \invS(t)\sg(t-s)\conv(u,u)(s)\,\dd s,\\
 b_{\eta_0}&=\invS(t)u(t)+\int_{\eta_0}^t \invS(t)\sg(t-s)\conv(u,u)(s)\,\dd s .
\end{align*}
We have $b_{\eta_0}\in H^\varepsilon$. Indeed $H^2\cdot H^2\subset H^{1+\varepsilon}$ for $d=3,4$ and $0<\varepsilon<1$. This follows also from \eqref{product} with $b=c=(1+\varepsilon+d/2)/2$ for the high frequencies in dimension four since $b=c=(3+\varepsilon)/2<2$. For the low frequencies use $L^4\cdot L^4\subset L^2$. In dimension three $H^2$ is an algebra. Thus $\conv(u,u)$ is bounded in $H^\varepsilon$ on $[\eta_0,t]$ by part (ii). The factor $(t-s)^{-\beta}$ is integrable at $t$.

Translations commute with the multipliers and
$\deltah\conv(u,u)=\conv(\transl u,\deltah u)+\conv(\deltah u,u)$. By \eqref{source} and \eqref{Zest} the $L^2$ norm of the translated difference of the early integral is bounded by
\[
 C_t\eta_0^\theta\|Z_u\|_{2,*;(0,\eta_0)}
       \|Z_{\deltah u}\|_{2,*;(0,t)}
 \le C'_t\eta_0^\theta\|Z_u\|_{2,*;(0,\eta_0)}\|\deltah u_0\|_2 .
\]
The constants are independent of $\eta_0,\spvec$ since $t/(t-s)\le2$ on the early interval and all translates have the same initial norm. Absolute continuity of the integral defining $\|Z_u\|_{2,*}^2$ makes the coefficient tend to zero, even if $\theta=0$. Choose $\eta_0$ so the coefficient is less than $1/2$. Then
$\|\deltah u_0\|_2\le2\|\deltah b_{\eta_0}\|_2$. The difference characterization gives $u_0\in H^\varepsilon$.

For $\varepsilon=1$ use the coordinate difference quotients $r^{-1}\deltah$ with $\spvec=r\mathbf e_j$, $r\ne0$, where $\mathbf e_j$ is the $j$th coordinate vector, in place of the integral in $\spvec$. Their uniform $L^2$ boundedness for an $L^2$ function is equivalent to membership in $H^1$, by Plancherel and Fatou's lemma. Thus \eqref{LipH} gives the forward implication. Conversely, if $u(t)\in H^3$, the result at $\varepsilon=1/2$ first gives $u_0\in H^{1/2}$, hence a uniform $H^{5/2}$ bound on $[\eta_0,t]$. This space is an algebra for $d=3,4$, so $b_{\eta_0}\in H^1$. The same early absorption followed by the difference quotient criterion gives $u_0\in H^1$.
\end{proof}

For an explicit example, let $\mathbf e_1$ be the first coordinate vector and take
\[
 \ft u_0(\xi)=\one_{\{|\xi|>\ee\}}|\xi|^{-d/2}(\log|\xi|)^{-1}
       \left(\Id-\frac{\xi\otimes\xi}{|\xi|^2}\right)\mathbf e_1 .
\]
This is the Fourier transform of a real solenoidal velocity. The spherical integral of the squared projected vector is positive. The radial integral for the squared $L^2$ norm is a constant times $\int_{\ee}^\infty \dd r/(r\log^2 r)$ and diverges upon insertion of any positive power of $r$. For $f=0$ the solution belongs to $H^2$ at every positive time and to no $H^{2+\varepsilon}$ with $\varepsilon>0$, by \eqref{exact} and nesting of Sobolev spaces.

\section{Failure of uniform continuous dependence above the endpoints}\label{negative}
For the classical equation in dimension three, Goel \cite[Theorem~1.1(ii)]{G26} obtains discontinuity of selections at each sufficiently small fixed positive time. For zero noise and deterministic solutions his dense-set assertion uses the energy inequality from zero, including viscous dissipation. In Theorem~\ref{sharp} we require only \eqref{kinetic} for energy control and obtain a strictly positive lower limit for the $L^2$ separation along $t_n\downarrow0$. In particular, Theorems~\ref{main} and~\ref{sharp} together establish the sharp transition from global well-posedness with Lipschitz continuous dependence on bounded sets to failure of uniform continuous dependence on every open ball in dimensions three and four, a question outside the scope of Goel's work.

We prove Theorem~\ref{sharp} by comparing each of two weak solutions with its own smooth approximate Euler flow. A small change in the angular velocity of a background rotation moves the center of a second vortex through a fixed distance. The two-dimensional fields are extended in the other spatial variables so that they have finite energy. We keep track of the resulting pressure error. For comparison, Chen and Xie \cite{CX26} use vortex ring expansion for norm inflation in the classical three-dimensional problem for $2<p<3$. The bound \eqref{kinetic} itself excludes $L^2$ norm inflation from zero.

\subsection*{A comparison using only the kinetic bound}
Write $\mu>0$ for the viscosity in this subsection. Let the solenoidal field $\urs$ solve \eqref{integrated} with $f=0$ and viscosity $\mu$, be weakly continuous and satisfy \eqref{kinetic}. Let $V$ be smooth and solenoidal on $[0,S]\times\Rd$, and let
\[
 R_V=\partial_s V+(V\cdot\nabla)V+\nabla P
\]
for a smooth pressure $P$. Assume that one compact subset of $\Rd$ contains the spatial supports of $V$ and $P$ for $0\le s\le S$. Set $M_{\rm comp}=\|\urs(0)\|_2$ and
\[
 \mem_S(V)=\frac{S^\beta}{\Gamma(1+\beta)}
 \left(\sup_{s\le S}\|\Delta V(s)\|_2+
                     \int_0^S\|\Delta\partial_sV(s)\|_2\,\dd s\right).
\]
The following estimate applies without an a priori time derivative of $\urs$.
\begin{lem}\label{relative}
With the preceding notation,
\begin{equation}\label{rel}
\begin{split}
 \sup_{s\le S}\|\urs(s)-V(s)\|_2^2
 &\le \exp\left(2\int_0^S\|\nabla V(s)\|_\infty\,\dd s\right)\\
 &\quad{}\times\left[\|\urs(0)-V(0)\|_2^2+2\mu M_{\rm comp} \mem_S(V)\right.\\
 &\hspace{42pt}\left.{}+2(M_{\rm comp}+\sup_{s\le S}\|V(s)\|_2)\|R_V\|_{L^1L^2}\right].
\end{split}
\end{equation}
\end{lem}
\begin{proof}
Weak continuity and separability of $L^2$ give strong measurability of $\urs$. The fractional integral modulus estimate in Proposition~\ref{weak} shows that $s\mapsto(I^\beta\urs)(s)$ is strongly continuous in $L^2$. In the unforced integrated equation $\urs-\mu\Delta I^\beta \urs$ is absolutely continuous into $H^{-m_0}$, $m_0>d/2+2$, with derivative $-\Psol\Div(\urs\otimes \urs)$. This follows from the frequency estimate at the start of Section~\ref{kernels}. Weak continuity identifies its values at every time. Pair it with $V$, use the product rule and integrate from zero. The viscous contribution to the change of $\ip{\urs(t)}{V(t)}$ is
\[
 \mu\ip{(I^\beta\urs)(t)}{\Delta V(t)}
       -\mu\int_0^t\ip{(I^\beta\urs)(s)}{\Delta\partial_sV(s)}\,\dd s .
\]
Its absolute value is at most $\mu M_{\rm comp} \mem_S(V)$. The other two terms in the change of the cross pairing are the integrals of $\ip{\urs}{\partial_sV}$ and $\ip{\urs\otimes \urs}{\nabla V}$. Use \eqref{kinetic} for $\urs$ and the ordinary energy equality for the comparison field. With $w=\urs-V$, the convection terms combine to $-\ip{(w\cdot\nabla)V}{w}$ in the relative energy, since $\ip{(w\cdot\nabla)V}{V}=0$. More explicitly,
\begin{align*}
 \tfrac12\|w(t)\|_2^2
 &\le \tfrac12\|w(0)\|_2^2+\mu M_{\rm comp}\mem_S(V)\\
 &\quad-\int_0^t\big(\ip{(w\cdot\nabla)V}{w}
                              +\ip{R_V}{w}\big)\,\dd s .
\end{align*}
Here the pressure pairing vanishes because $\Div w=0$. In the residual term bound $\|w\|_2$ by $M_{\rm comp}+\sup_s\|V(s)\|_2$ and apply Gronwall's inequality to obtain \eqref{rel}.
\end{proof}

\subsection*{Two rotating planar flows}
For $y\in\R^2$ let $\mathsf J y=(-y_2,y_1)$ and let $O_\phi$ denote rotation through $\phi$. Choose smooth compactly supported radial profiles $\chi,\psi$ with $\chi=1$ on $[0,3]$, $\psi$ nonzero and supported in $[0,1/4)$. Take both smooth functions of the squared radius near zero. Define
\[
 A(y)=\chi(|y|)\mathsf J y,\quad W(y)=\psi(|y|)\mathsf J y,\quad
 c_b(s)=O_{bs}(1,0),\quad v_b(s,y)=b A(y)+W(y-c_b(s)).
\]
The fields $A,W$ and $v_b(s,\cdot)$ are solenoidal. For $\zeta=y-c_b(s)$ the pressure is
\[
 \press_b(s,y)=-b^2\int_{|y|}^\infty\chi(r)^2 r\,\dd r
              -\int_{|\zeta|}^\infty\big(2b\psi(r)+\psi(r)^2\big)r\,\dd r .
\]
In the support of the moving vortex $A(y)=\mathsf J y$. The derivative of the center cancels the part $b\mathsf J c_b$ of the transport. The two remaining cross terms are each $-b\psi(|\zeta|)\zeta$. Thus
\[
 \partial_s v_b+(v_b\cdot\nabla)v_b
  =-b^2\chi(|y|)^2 y-(2b\psi(|\zeta|)+\psi(|\zeta|)^2)\zeta=-\nabla \press_b .
\]
Outside this support only the first term remains. Hence these are smooth compactly supported Euler flows. For $b=0$ and $b=\pi/n$ their initial difference has norm $(\pi/n)\|A\|_2$. At $s=n$ the moving vortices are centered at opposite points of the unit circle and have disjoint supports.

\subsection*{Extension to higher dimensions and change of scale}
Write $x=(y,z)\in\R^2\times\R^k$, $k=d-2$. Fix $0\le h\le1$ smooth and compactly supported on $\R^k$, equal to one on the unit ball. For $L\ge1$ and a fixed $\kappa>0$ put
\[
 \lambda_L=\kappa L^{-k/2},\quad m_L(z)=\lambda_L h(z/L),\qquad
 S=n/\lambda_L .
\]
For $b=0,\pi/n$ set
\[
 V_b(s,x)=(m_L(z)v_b(m_L(z)s,y),0),\qquad
 P_b(s,x)=m_L(z)^2\press_b(m_L(z)s,y),\qquad 0\le s\le S .
\]
The extra velocity components are zero. These fields are divergence-free, and the only Euler error is $(0,\nabla_z P_b)$. In fact $\nabla_zP_b=(2m_L\press_b+m_L^2s\,\partial_s\press_b)\nabla m_L$, where $\partial_s$ here denotes the derivative in the first argument of the planar pressure. The planar components of $\partial_{z_j}V_b$ are
\[
 \partial_{z_j}m_L\,\big[v_b(m_Ls,y)+m_Ls\,(\partial_s v_b)(m_Ls,y)\big],
\]
where $\partial_s v_b$ in this display denotes the derivative in the time argument. Thus $\|\nabla V_b\|_\infty\le C\lambda_L(1+(1+n)/L)$. Integration over $S=n/\lambda_L$ and the change of variables $z=Lz^\prime$ give
\begin{equation}\label{lift}
\begin{split}
 \sup_{s\le S}\|V_b(s)\|_2&\le C\kappa,\qquad
 \int_0^S\|\nabla V_b(s)\|_\infty\,\dd s\le Cn(1+n/L),\\
 \|R_{V_b}\|_{L^1(0,S;L^2)}&\le C\kappa n(1+n)/L .
\end{split}
\end{equation}
Indeed $s|\nabla m_L|\le Cn/L$, while $\nabla_zP_b$ is bounded by $C\lambda_L^2(1+n)/L$ on a set of volume at most $CL^k$. All the unscaled profiles and their first derivatives are uniformly bounded for $0\le b\le\pi$. At the two times of interest
\begin{equation}\label{separation}
\begin{split}
 \|V_0(0)-V_{\pi/n}(0)\|_2&\le C\kappa/n,\\
 \|V_0(S)-V_{\pi/n}(S)\|_2
 &\ge \kappa |B_1^k|^{1/2}
       \big(\sqrt2\,\|W\|_2-(\pi/n)\|A\|_2\big).
\end{split}
\end{equation}
Here $B_1^k$ is the unit ball in $\R^k$ and the norms on the right are planar. The lower bound restricts to $|z|\le L$.

\begin{proof}[Proof of Theorem~\ref{sharp}]
Choose a smooth compactly supported solenoidal $b_*$ strictly inside the given ball, using their density in $\slg$. Take $\kappa$ small enough that adding an $L^2$ perturbation of size $C\kappa$ as in \eqref{lift} stays in the ball. Let
\[
 \omega_N=N^{1+d/2},\quad
 u(t,x)=N^{d/2}\urs(\omega_Nt,Nx),\qquad
 b_N(x)=N^{-d/2} b_*(x/N).
\]
The spatial dilation of $\urs$ is an $L^2$ isometry. After division by $N^{d/2}$ the ordinary convection integral has factor $N^{1+d/2}/\omega_N=1$, while the fractional viscosity integral has factor $N^2\omega_N^{-\beta}$. Thus \eqref{integrated} shows that a physical solution $u$ with viscosity $\nu$ gives a solution $\urs$ with
\begin{equation}\label{effective}
 \mu_N=\nu N^2\omega_N^{-\beta}=\nu N^{2-\beta(1+d/2)}\longrightarrow0 .
\end{equation}
This is the precise use of $\beta>\bb$. The kinetic bound is unchanged.

Apply Lemma~\ref{relative} in the rescaled variables to any such $\urs$ starting from $V_b(0)+b_N$, with comparison field $V_b+b_N$ and pressure $P_b$. For fixed $n,L$,
$\|b_N\|_\infty+\|\nabla b_N\|_\infty\to0$ and $\|b_N\|_2=\|b_*\|_2$. The additional residual is bounded in $L^1L^2$ by
\[
 \|b_N\|_\infty\int_0^S\|\nabla V_b\|_2\,\dd s
  +S\|\nabla b_N\|_\infty
              (\sup_s\|V_b(s)\|_2+\|b_*\|_2),
\]
which tends to zero. Also $\mem_S(V_b+b_N)$ stays bounded for these fixed $n,L$ since $\|\Delta b_N\|_2=N^{-2}\|\Delta b_*\|_2$.

First fix $n$. Choose $L$ so large that the contribution of the error in \eqref{lift} to the squared bound \eqref{rel} is less than $1/(4n^2)$ for both fields, allowing an extra factor of two for the exponential. This is possible since for fixed $n$ the exponential is bounded independently of $L$. Then choose $N$ sufficiently large that \eqref{rel} bounds each distance by $1/n$, using \eqref{effective}. The two comparison errors can be made small with the same $N$ since there are only two choices of $b$ and the estimates use the kinetic bound alone. Increase $N$ so that $t_n=S/\omega_N$ satisfies $t_n<\min(T,1/n)$ and, for $n>1$, $t_n<t_{n-1}/2$. In the original variables the two initial velocities are $b_*+N^{d/2}V_b(0,N\cdot)$ for $b=0,\pi/n$. The choice of $N$ depends on the data and comparison fields alone. In particular $S<\omega_N T$ and the estimate holds simultaneously for all allowed solutions. The initial distance is at most $C\kappa/n$ by \eqref{separation}. At $t_n$ the background $b_N$ cancels in the comparison, giving
\[
 \|u_n(t_n)-v_n(t_n)\|_2
 \ge \kappa |B_1^k|^{1/2}
       \big(\sqrt2\|W\|_2-(\pi/n)\|A\|_2\big)-2/n .
\]
The limit inferior is strictly positive. The difference norm is lower semicontinuous in time by weak continuity, so the separation also bounds its essential supremum from below.
\end{proof}

\section{Small initial velocities and local uniqueness in dimension five}\label{smallsec}
The scaling \eqref{scaling} also suggests a positive result in scaling invariant spaces. Here we work with the mild equation and $f=0$. A mild solution satisfies \eqref{mild} with $F=u\otimes u$. In the fixed point constructions of this section the integrals are Bochner integrals in the spaces specified by the estimates. We give the argument in a range for which all spatial exponents in the proof are strictly between one and infinity.

\begin{prop}\label{small}
Let $d\ge3$, $1/2<\beta\le1$ and $p=d/(2/\beta-1)\ge2$. Choose $d<r<\infty$ sufficiently close to $d$ that
\[
 \gamma_r=\frac{\beta}{2}(1+d/r)>\tfrac12,\qquad \delta_r=1-\gamma_r .
\]
For all sufficiently small $\|u_0\|_p$, $u_0\in L^p_\sigma$, there is a global mild solution in $\ct([0,\infty);L^p_\sigma)$ with
\begin{equation}\label{Kato}
 \sup_{t\ge0}\|u(t)\|_p+\sup_{t>0}t^{\delta_r}\|u(t)\|_r
 \le C\|u_0\|_p,\qquad \lim_{t\downarrow0}t^{\delta_r}\|u(t)\|_r=0 .
\end{equation}
It is unique among mild solutions continuous into $L^p$ and, for positive times, into $L^r$, with the indicated limit. On the small ball the dependence is Lipschitz in the displayed norms. For arbitrary data in $L^p_\sigma$ there is a local solution in this class.
\end{prop}
\begin{proof}
For $1<l\le j<\infty$ and $m=0,1$, put $b=m+d(1/l-1/j)$. The heat kernel estimate, \eqref{sub} and the $L^l$ boundedness of $\Psol$ give
\begin{equation}\label{heat}
 \|\nabla^m\sg(t)\Psol g\|_j\le C t^{-\beta b/2}\|g\|_l\qquad (b<2).
\end{equation}
Indeed the heat estimate at time $\clock_t$ contributes $\clock_t^{-b/2}$. For $0<b<2$, by \eqref{ml} and its proof,
\[
 \mathbb E\clock_1^{-b/2}
 \le 1+\frac b2\int_0^1 s^{-1-b/2}\prob(\clock_1\le s)\,\dd s
 \le 1+\frac{Cb}{2-b}.
\]
For $b=0$ the moment is one. This also proves strong continuity of the operators in \eqref{heat} on each input for positive lags, by coupling the clocks in law as $t^\beta\clock_1$ and using dominated convergence on compact positive-time intervals. For $\beta=1$ there is no moment restriction. For the initial term $d(1/p-1/r)=2\delta_r/\beta<2$ since $2\delta_r<1<2\beta$. Thus
$\sup_t t^{\delta_r}\|\sg(t)u_0\|_r\le C\|u_0\|_p$. The limit at zero follows by approximating in $L^p$ by data also in $L^r$. Strong continuity in $L^p$ follows from \eqref{sub}.

On $(0,T]$, allowing $T=\infty$, write $M_j(w)=\sup_{0<t\le T} t^{\delta_j}\|w(t)\|_j$ with $\delta_j=d(1/p-1/j)/q$ for $j=p,r$. Thus $\delta_p=0$ and $\delta_r=1-\gamma_r$. For $T=\infty$ take the supremum over $0<t<\infty$. Apply \eqref{heat} with $m=1$, $1/l=1/r+1/j$ for $j=p,r$. In both cases $l>1$ and $b=1+d/r<2$. It follows that
\begin{equation}\label{katob}
 M_j(\B(v,w))\le C M_r(v) M_j(w),\qquad j=p,r ,
\end{equation}
since
\[
 t^{\delta_j}\int_0^t(t-s)^{-\gamma_r}s^{-\delta_r-\delta_j}\,\dd s
 =\int_0^1(1-y)^{-\gamma_r}y^{-\delta_r-\delta_j}\,\dd y<\infty .
\]
The same inequality holds when the assignments of $r,j$ to the two factors are exchanged. Integrals are continuous for $t>0$ by splitting near $0,t$ and applying dominated convergence on the intervening compact interval.

Use the Banach space of solenoidal paths continuous into $L^r$ on positive times with finite $M_r$ and weighted limit zero at the origin. Completeness follows upon multiplying by $t^{\delta_r}$ and taking the uniform norm. In \eqref{katob} one may restrict both sides to every shorter initial interval, so the bilinear map preserves the zero limit. Let $R=2M_r(\sg(\cdot)u_0)$ and choose $C$ valid for both $j=p,r$. If $2CR\le1/2$, then on the ball of radius $R$ the map $v\mapsto\sg(\cdot)u_0+\B(v,v)$ has norm at most $R/2+CR^2\le3R/4$ and Lipschitz constant at most $2CR$. The condition holds on the half-line for small data and on a short interval for arbitrary data. For the iterates $v_n$ starting at the free solution, \eqref{katob} also gives
\begin{align*}
 M_p(v_{n+1})&\le \|u_0\|_p+CR M_p(v_n),\\
 M_p(v_{n+1}-v_n)&\le 2CR M_p(v_n-v_{n-1})\qquad(n\ge1).
\end{align*}
In the difference of the two tensors we use the $p$ norm on the difference in each product. Both limits agree in distributions. The nonlinear part tends to zero in $L^p$ at the origin by \eqref{katob} on shorter initial intervals. For two solutions on the small ball and $j=p,r$, we have
\[
 M_j(u-v)\le C\|u_0-v_0\|_p+
 C\big(M_r(u)+M_r(v)\big)M_j(u-v).
\]
Absorbing the last term proves the Lipschitz estimate, including \eqref{Kato} on taking $v=0$. Two solutions in the stated class agree near zero. On later compact intervals their $L^r$ norms are bounded. With the common past canceled, the $L^r$ difference estimate gains a factor $C h^{1-\gamma_r}$ on an interval of length $h$. Finitely many such intervals prove uniqueness.
\end{proof}

In dimension five the hypotheses hold at $\beta=4/7$ with $p=2$. We give more detail here because the energy bound alone does not embed into $\Y_T$ in that dimension. The proof uses the integrability of the free solution on the whole logarithmic time axis.
We use the class in which the solution is continuous into $L^6$ at positive times, with the limit and integrability in \eqref{fivenorm}. Its continuation keeps all the earlier times in \eqref{mild}.
\begin{prop}[The fifth dimension]\label{five}
Let $d=5$, $0<\beta\le4/7$, $u_0\in\slg$ and $f=0$. There is a local mild solution $u\in\X_T$ with
\begin{equation}\label{fivenorm}
 u\in L^{3q/5}(0,T;L^6)\cap\ct((0,T];L^6),\qquad
      t^{5/(3q)}\|u(t)\|_6\longrightarrow0\quad(t\downarrow0).
\end{equation}
It satisfies \eqref{identity} and agrees on its interval of existence with every weakly continuous solution in $\E_T$ satisfying \eqref{weakenergy} with the same datum. At $\beta=4/7$ all these assertions hold globally for sufficiently small $\|u_0\|_2$. On a sufficiently small ball at that endpoint the map into $\X_T$ is Lipschitz uniformly in $T$.
\end{prop}
\begin{proof}
We use $p=2$, $r=6$ and the weighted norms $M_j$ of the preceding proof with
\[
 \delta_6=\frac5{3q},\qquad \delta_2=0,\qquad
 \gamma_6=\frac{11}{6q},\qquad \theta=1-\frac7{2q}.
\]
Thus $\gamma_6+\delta_6=1-\theta$ and $2\delta_6\le20/21<1$. With these exponents the proof of \eqref{katob} gives
\[
 M_j(\B(v,w))\le C T^\theta M_6(v)M_j(w),\quad j=2,6.
\]
The initial estimate uses $5(1/2-1/6)=5/3<2$. Here $M_6(\sg(\cdot)u_0)\to0$ as $T\downarrow0$ by density in $L^2$. The unweighted $M_2$ need only stay bounded. With $R=2M_6(\sg(\cdot)u_0)$ and $2CT^\theta R\le1/2$ the preceding ball and difference estimates give the local solution, and at $\theta=0$ give the global solution for small data. At $\theta=0$ we take the factor to be one, also on the half-line. In this proof take the interval short enough, or the endpoint data small enough, for all the absorptions below.

For a path $v$ write $\prof(v)(t)=t^{\delta_6}\|v(t)\|_6$. Sobolev embedding and the spectral integral in the proof of Lemma~\ref{log} with $a=5/3$ yield
\[
 \|\prof(\sg(\cdot)u_0)\|_{2,*}\le C\|u_0\|_2 .
\]
For the nonlinear term the substitution $s=t\ee^{-y}$ gives
\[
 \prof(\B(v,w))(t)\le Ct^\theta\int_0^\infty
 \ee^{-(1-2\delta_6)y}(1-\ee^{-y})^{-\gamma_6}
 [\prof(v)\prof(w)](t\ee^{-y})\,\dd y .
\]
The kernel is integrable since $1-2\delta_6\ge1/21$ and $\gamma_6\le11/21$. Young's inequality in logarithmic time bounds the $L^2(\dd t/t)$ norm by $CT^\theta M_6(v)\|\prof(w)\|_{2,*}$. The successive approximations therefore have uniformly bounded weighted $L^2$ norms, and Fatou's lemma gives the same bound for $u$. In particular $\|\prof(u)\|_{2,*}\le C\|u_0\|_2$ uniformly in $T$ at the small-data endpoint. Since $1/\delta_6=3q/5\ge21/10>2$,
\[
 \int_0^T\|u(s)\|_6^{1/\delta_6}\,\dd s
 =\int_0^T\prof(u)(s)^{1/\delta_6}\frac{\dd s}{s}
 \le M_6(u)^{1/\delta_6-2}\|\prof(u)\|_{2,*}^2 .
\]
Thus we have $\prof(u)\in L^{1/\delta_6}(\dd t/t)$, precisely \eqref{fivenorm}. This additional estimate is important at equality. The weighted supremum by itself would give only a weak time bound.

Since $\|u\|_4\le\|u\|_2^{1/4}\|u\|_6^{3/4}$ and $3q'/2\le 3q/5$ for $q\ge7/2$, we have $u\in\Y_T$. Indeed the time exponent required of the $L^6$ norm is $(3/4)2q^\prime=3q^\prime/2$. Lemma~\ref{linear} now gives $u\in\X_T$. The cancellation in \eqref{linid} holds by spatial mollification in $H^1\cap L^4$. Indeed the mollifications are solenoidal and the boundary term on inserting a spatial cutoff at radius $R$ is bounded by $C R^{-1}\|u\|_3^3$ uniformly in the mollification. Pass to the limit in $L^4,L^4,L^2$ in the three factors. This gives \eqref{identity}.

Let $v$ be an energy solution with possibly different initial velocity $v_0$, and let $w=v-u$. We claim
\begin{equation}\label{fivecomp}
 \tfrac12\|w(t)\|_2^2+\nu\Q_t(\nabla w)
 \le \tfrac12\|w(0)\|_2^2+
       \int_0^t\!\int_{\R^5}(w\cdot\nabla)w\cdot u\,\dd x\,\dd s .
\end{equation}
Here is the justification of the mixed identity needed for \eqref{fivecomp}. Use a real even smooth cutoff $\varphi$ supported on a ball and equal to one near zero. Apply to both equations the self-adjoint spatial multiplier $\Ann_N$ with symbol
\[
 \varphi_N(\xi)=\varphi(\xi/N)-\varphi(N\xi),\qquad N\ge2.
\]
Write $u^{(N)}=\Ann_Nu$, $v^{(N)}=\Ann_Nv$. For each $N$ the symbol vanishes near zero, so the projected equations follow directly from the solenoidal tests. The operator $\Ann_N\Psol\Div$ maps $L^1$ boundedly into $L^2$ by compact Fourier support. Both tensors are bounded in $L^1$ in space. The bounded frequency resolvent argument of Lemma~\ref{linear} gives absolutely continuous $L^2$ paths with the indicated initial values. Differentiate $\ip{u^{(N)}}{v^{(N)}}$ and integrate from zero to $t$.
The cutoff paths so obtained agree at every time with the weakly continuous versions by testing against fixed $L^2$ functions. In particular both the initial and the terminal cross pairings converge when the cutoff is removed.

Define $\mixQ(g,h)=\Q_t(g+h)-\Q_t(g)-\Q_t(h)$. This is twice the associated symmetric bilinear form. By polarization of \eqref{coercive} the two viscous terms on the left add to $\nu\mixQ(\nabla u^{(N)},\nabla v^{(N)})$. This sum converges to $\nu\mixQ(\nabla u,\nabla v)$ by \eqref{quad} and dominated convergence since both individual energies are finite. We never take separate limits of the two fractional derivative pairings.

The multipliers $\Ann_N^2$ tend strongly to the identity on $L^j$, $1<j<\infty$. Indeed let $K_\varphi$ be the convolution kernel for the symbol $\varphi$. The kernels $N^d K_\varphi(N\cdot)$ form an approximate identity. The kernels $N^{-d}K_\varphi(\cdot/N)$ have $L^j$ norms $N^{-d(1-1/j)}\|K_\varphi\|_j$. Thus their convolutions tend to zero first on $L^1\cap L^j$ and then on $L^j$ by the uniform $L^1$ bound on the kernels. This proves strong convergence for $\Ann_N$ and hence for $\Ann_N^2$. The tensor $u\otimes u$ pairs with $\nabla\Ann_N^2v$ by $L^{q'}L^2$ and $L^q L^2$ duality. In the other term we use
\[
 \ip{v\otimes v}{\nabla\Ann_N^2u}
     =-\ip{(v\cdot\nabla)v}{\Ann_N^2u}.
\]
For almost every time $v\in H^1\cap L^3$, so $\Div(v\otimes v)=(v\cdot\nabla)v\in L^{6/5}$ by approximation in $H^1$. The identity extends from compactly supported smooth tests to $\Ann_N^2u$ by cutting off in space. Indeed the latter field has bounded first derivatives and belongs to $L^6$, and $v\otimes v\in L^1$. The right side converges after time integration by strong convergence in $L^{3q/5}L^6$ and the inequality
\begin{equation}\label{fiveprod}
 \left|\int_{\R^5}(z\cdot\nabla)z\cdot \zeta\,\dd x\right|
 \le \|\zeta\|_6\|z\|_3\|\nabla z\|_2
 \le C\|\zeta\|_6\|z\|_2^{1/6}\|\nabla z\|_2^{11/6}.
\end{equation}
Indeed $\|z\|_3\le\|z\|_2^{1/6}\|z\|_{10/3}^{5/6}$ and $\HH^1\subset L^{10/3}$. The reciprocal time exponents add to $5/(3q)+11/(6q)=1-\theta$. Write $\tril(a,b,c)=\int_{\R^5}(a\cdot\nabla)b\cdot c\,\dd x$. We have proved
\[
 \ip{u(t)}{v(t)}+\nu\mixQ(\nabla u,\nabla v)
 =\ip{u_0}{v_0}+\int_0^t\big(\tril(u,v,u)-\tril(v,v,u)\big)\,\dd s .
\]
Subtract this identity from the sum of \eqref{identity} for $u$ and \eqref{weakenergy} for $v$. Since $\tril(v,v,u)-\tril(u,v,u)=\tril(w,w,u)+\tril(w,u,u)$, only the first term on the right remains. Indeed $\tril(w,u,u)=0$ since $w\in L^3$ is divergence-free and $|u|^2\in W^{1,3/2}$ almost everywhere in time. The latter follows from $u\in L^3\cap L^6$ and $\nabla u\in L^2$ at those times. This proves \eqref{fivecomp}.

Let $\mathfrak E_w(t)=\sup_{s\le t}\|w(s)\|_2^2+\|\nabla w\|_{L^q(0,t;L^2)}^2$. On $J\subset(0,t)$ the integral in \eqref{fivecomp} is bounded in absolute value by
$C|J|^\theta\|u\|_{L^{3q/5}(J;L^6)}\mathfrak E_w(\sup J)$ by \eqref{fiveprod}. Indeed the powers of the two factors in $\mathfrak E_w$ are $1/12$ and $11/12$. Put $c_*=\min(1/2,\nu c_\beta)$. Partition at $0=t_0<\cdots<t_m=T$ so that on each piece $J$ we have $C|J|^\theta\|u\|_{L^{3q/5}(J;L^6)}\le c_*/4$. This also bounds the coefficient on any initial portion of the piece. Taking the supremum in \eqref{fivecomp} up to $t_k$, using it again at $t_k$ for the gradient and applying Lemma~\ref{coer}, we obtain after absorption
\[
 \mathfrak E_w(t_k)\le C\|w(0)\|_2^2+C\sum_{1\le j<k}\mathfrak E_w(t_j).
\]
Induction proves the comparison with dissipation from zero to $t_k$. When the data agree, $\mathfrak E_w(t_k)=0$ for every $k$. The proof never translates the initial time in $\Q_t$. At $\theta=0$ the $L^{3q/5}L^6$ norm on the whole half-line is bounded by $C\|u_0\|_2$ by the estimates above. This bounds the number of intervals independently of $T$ and proves the Lipschitz assertion.

At each $a\in(0,T]$ the history through $a$ is right continuous into $L^2\cap L^6$. Indeed the $L^6$ norm is bounded near that time and its square is integrable at zero. Use \eqref{heat} with lag powers $1/q$ and $\gamma_6$ for the $L^2$ and $L^6$ outputs, respectively. On $[a,a+h]$ the new integral has bilinear norm at most $C(h^{1-1/q}+h^{1-\gamma_6})$ in continuous $L^2\cap L^6$ paths there. This follows from $L^4\cdot L^4\subset L^2$ and $L^6\cdot L^6\subset L^3$. The extension obtained by contraction belongs to $\Y_{a+h}$ by interpolation and hence to $\X_{a+h}$ by Lemma~\ref{linear}. Uniqueness on overlaps gives the maximal time $T_*$.
\end{proof}

\section{Global solutions and continuation in the fifth dimension}\label{fifthsec}
\begingroup
\setlength{\abovedisplayskip}{7pt plus 2pt minus 3pt}
\setlength{\belowdisplayskip}{7pt plus 2pt minus 3pt}

We prove Theorem~\ref{fiveglobal}. Throughout this section $d=5$, $0<\beta\le4/7$, $f=0$ and $u_0\in\slg$. We retain $q=2/\beta$, $\alpha=1-\beta$ and $\theta=1-7/(2q)$. The two time exponents used in the continuation argument are
\[
 r_6=3q/5,\qquad r_5=1/\alpha,\qquad
 \V(J)=L^{r_6}(J;L^6),\quad \W(J)=L^{r_5}(J;L^5).
\]
Write $\V_T,\W_T$ when $J=(0,T)$. In particular $r_6>2$ and $r_5>1$ also at $\beta=4/7$. We use $U$ for a global limit and $u$ for the local solution of Proposition~\ref{five} on its maximal interval $[0,T_*)$. This local solution is continuous into $L^6$ for positive times by the construction in that proposition. Continuation always uses the whole previous history.

\subsection*{The approximation and a second consequence of the cancellation}
For $N=1,2,\ldots$ let $\smooth_N$ have symbol $\vartheta(\xi/N)$ for a fixed real even $\vartheta\in C_c^\infty(\R^5)$, taking values in $[0,1]$, equal to one on the unit ball and zero off the ball of radius two. These operators are self-adjoint on $L^2$, uniformly bounded on every $L^p$, $1\le p\le\infty$, and converge strongly to the identity for $p<\infty$ by the approximate identity theorem. Put
\begin{equation}\label{regfive}
 a_N=\smooth_N U_N,\qquad
 U_N=\sg(\cdot)\smooth_N u_0+\smooth_N\B(a_N,a_N).
\end{equation}
Here $\B$ includes the minus sign in \eqref{mild}. The proof of Proposition~\ref{weak} gives a global absolutely continuous approximation, since the spatial frequencies are bounded by $2N$ and
$\ip{\smooth_N\conv(a_N,a_N)}{U_N}=\ip{\conv(a_N,a_N)}{a_N}=0$. In this section absolute continuity on the half-line means absolute continuity on compact intervals. Write
\[
 M=\|u_0\|_2,\quad \kin_N(t)=\|U_N(t)\|_2^2,\quad
 g_N(t)=\nabla U_N(t),\quad A_N(t)=\|g_N(t)\|_2.
\]
The energy identity and Lemma~\ref{coer} yield
\begin{equation}\label{basicfive}
 \sup_t\|U_N(t)\|_2\le M,\qquad
 \|A_N\|_{L^q(0,\infty)}+\sup_{t>0}\Q_t(g_N)^{1/2}
 \le C_{\beta,\nu}M .
\end{equation}

There is further information in the energy equation before its ordinary time integration. For a strongly measurable Hilbert space path $g$ define the nonnegative, possibly infinite, quantity
\[
 \mathfrak R_\alpha[g](s)=\frac1{\Gamma(1-\alpha)}
 \left\{\frac{\|g(s)\|^2}{s^\alpha}+
 \alpha\int_0^s\frac{\|g(s)-g(y)\|^2}{(s-y)^{1+\alpha}}\,\dd y\right\}.
\]
For fixed $N$, $\dot U_N$ is bounded in $L^2$ on compact subintervals of $(0,\infty)$ and $\|\dot U_N(t)\|_2=O_{N,T}(1+t^{\beta-1})$ near zero, by differentiation of \eqref{regfive}. Indeed the source there is continuous into the bounded frequency subspace and the differentiated kernel is $O_{N,T}(t^{\beta-1})$ in operator norm, as in Lemma~\ref{linear}. In particular $\|g_N(s)-g_N(y)\|_2\le C_{N,T}(s^\beta-y^\beta)$ for $0<y<s$. Substitution of $y=sr$ shows that the integral in $\mathfrak R_\alpha$ is $O_{N,T}(s^{2\beta-\alpha})$, since $(1-r^\beta)^2(1-r)^{-1-\alpha}$ is integrable. The boundary term is $O_{N,T}(s^{-\alpha})$. Both are locally integrable up to zero and continuous at positive times. For $G=g_N,A_N^2$ we have at positive times
\begin{align*}
 \Gamma(1-\alpha)\Dr G(s)
 &=s^{-\alpha}G(0)+\int_0^s(s-y)^{-\alpha}\dot G(y)\,\dd y\\
 &=s^{-\alpha}G(s)+\alpha\int_0^s
               \frac{G(s)-G(y)}{(s-y)^{1+\alpha}}\,\dd y .
\end{align*}
Integrate by parts in the first line after subtracting $G(s)$ from $G(y)$. Local Lipschitz continuity makes the upper boundary term vanish. The second line gives
\[
 2\ip{\Dr g_N}{g_N}=\Dr A_N^2+\mathfrak R_\alpha[g_N].
\]
Indeed use $2\ip{a-b}{a}=\|a\|^2-\|b\|^2+\|a-b\|^2$ in the integral of differences and retain the boundary term at zero. Pairing the ordinary time derivative of the integrated equation with $2U_N$ gives
\[
 \dot{\kin}_N+\nu\Dr A_N^2+\nu\mathfrak R_\alpha[g_N]=0 .
\]
For the viscosity we have
\[
 (I^\alpha\Dr A_N^2)(t)
 =\frac{A_N(0)^2}{\Gamma(\alpha)\Gamma(1-\alpha)}
     \int_0^t\frac{s^{-\alpha}}{(t-s)^{1-\alpha}}\,\dd s
       +\int_0^t\frac{\dd}{\dd s}\big(A_N(s)^2\big)\,\dd s
 =A_N(t)^2 .
\]
The first integral is $\Gamma(\alpha)\Gamma(1-\alpha)$, so the boundary contribution is exactly $A_N(0)^2$. For the kinetic term $(I^\alpha\dot{\kin}_N)(t)=\Db\kin_N(t)$. All terms after integration are continuous for positive times by the bounds just proved and integrability of the kernels at the upper end. Consequently, for every $t>0$,
\begin{equation}\label{capen}
 \nu A_N(t)^2+\nu (I^\alpha\mathfrak R_\alpha[g_N])(t)
       =-\Db \kin_N(t).
\end{equation}
Here the Caputo derivative uses $\kin_N(0)$, while $\Dr$ on $A_N^2$ is the Riemann--Liouville derivative. The first term on the left of \eqref{capen} is instantaneous. The second measures changes of the gradient over the preceding times.

\subsection*{An estimate of the Caputo derivative of the kinetic energy}
The next argument uses the difference of velocities in $\HH^{-1}$. An individual velocity with $L^2$ initial data need not belong to this homogeneous space. For $s=1,3/2$ we use $\HH^{-s}=(\HH^s)^\prime$ with $\|v\|_{\HH^{-s}}=\big\||\xi|^{-s}\ft v\big\|_2$. All estimates below in $\HH^{-1}$ on the free solution concern its increments.

\begin{lem}\label{recordlemma}
For each $T<\infty$,
\begin{equation}\label{recordbound}
 \sup_{N\ge1}\ \sup_{0<t\le T} t^{1/q}
   \left(A_N(t)+\big((I^\alpha\mathfrak R_\alpha[g_N])(t)\big)^{1/2}\right)
 \le C_{\beta,\nu,M,T}.
\end{equation}
For $\beta=4/7$ the constant is independent of $T$.
\end{lem}
\begin{proof}
Put $m_\beta(x)=E_\beta(-x)$. By \eqref{sub} and \eqref{ml},
$x|m_\beta'(x)|\le C m_\beta(x/2)\le C_\beta/(1+x)$, using $y\ee^{-y}\le C\ee^{-y/2}$. For $x\le1$ the derivative is also bounded by the defining series. Thus
\begin{equation}\label{negmult}
\begin{split}
 \|\sg(t)\|_{\HH^{-3/2}\to\HH^{-1}}
   +t\|\partial_t\sg(t)\|_{\HH^{-3/2}\to\HH^{-1}}
 &\le C t^{-\beta/4},\\
 \|\partial_t\sg(t)\|_{L^2\to\HH^{-1}}
 &\le C t^{1/q-1}.
\end{split}
\end{equation}
For the first line use $x^{1/4}(|m_\beta(x)|+x|m_\beta'(x)|)\le C$ with $x=\nu t^\beta|\xi|^2$. For the second use $x^{1/2}|m_\beta'(x)|\le C$, which also controls the low frequencies. For the nonlinear source $\nlsrc=\smooth_N\conv(a_N,a_N)$, duality with $\HH^{1/2}\subset L^{5/2}$ gives
\[
 \|\nlsrc(s)\|_{\HH^{-3/2}}\le C\|a_N(s)\|_{10/3}^2\le C A_N(s)^2 .
\]

For $0<h<t/2$ write $\mathfrak t_{t,h}U_N=U_N(t)-U_N(t-h)$. In \eqref{regfive} extend the kernel by zero to negative times. We claim
\begin{equation}\label{lag}
 \int_0^{t/2}\frac{\|\mathfrak t_{t,h}U_N\|_{\HH^{-1}}}{h^{1+\beta}}\,\dd h
 \le CM t^{-1/q}
     +C\int_0^t(t-s)^{-5\beta/4} A_N(s)^2\,\dd s .
\end{equation}
For the free part integrate the estimate $CM h t^{1/q-1}$ against $h^{-1-\beta}\dd h$. In the convolution fix $z=t-s>0$. For $h<z/2$, the norm of the operator difference in the first line of \eqref{negmult} is bounded by $Ch z^{-1-\beta/4}$. For $z/2<h<z$ use $C(z^{-\beta/4}+(z-h)^{-\beta/4})$, and for $h>z$ use $Cz^{-\beta/4}$. For example, the part with the singularity at $h=z$ is bounded by
\[
 C z^{-1-\beta}\int_{z/2}^z(z-h)^{-\beta/4}\,\dd h
 \le C z^{-5\beta/4}.
\]
The first range contributes at most $Cz^{-1-\beta/4}\int_0^{z/2}h^{-\beta}\,\dd h$ and the remaining nonsingular large lags at most $Cz^{-\beta/4}\int_{z/2}^\infty h^{-1-\beta}\,\dd h$. Both give the same power. Tonelli's theorem gives \eqref{lag}.

Let $\mathfrak M_N(t)=\sup_{0<s\le t}s^{1/q}A_N(s)$. The difference formula
\[
 \Gamma(1-\beta)\Db \kin_N(t)=
 \frac{\kin_N(t)-\kin_N(0)}{t^\beta}
 +\beta\int_0^t\frac{\kin_N(t)-\kin_N(t-h)}{h^{1+\beta}}\,\dd h
\]
follows by integration by parts. For $h<t/2$ pair the velocity difference with the sum, obtaining
\[
 |\kin_N(t)-\kin_N(t-h)|\le C t^{-1/q}\mathfrak M_N(t)\|\mathfrak t_{t,h}U_N\|_{\HH^{-1}}.
\]
For larger $h$ use \eqref{basicfive}. It follows that
\begin{equation}\label{pointfive}
 t^\beta |\Db \kin_N(t)|
 \le C\left[M^2+\mathfrak M_N(t)\left(M+
 t^{1/q}\int_0^t(t-s)^{-5\beta/4} A_N(s)^2\,\dd s\right)\right].
\end{equation}

For $s<t/2$, H\"older's inequality gives
\[
 t^{1/q}\int_0^{t/2}(t-s)^{-5\beta/4}A_N(s)^2\,\dd s
 \le C t^{1/q-5\beta/4+1-2/q}\|A_N\|_{L^q(0,t)}^2
 = C t^\theta\|A_N\|_{L^q(0,t)}^2 .
\] On the remaining part we use
\begin{equation}\label{splitfive}
 \int_0^t(t-s)^{-1+1/q}|b(s)|^2\,\dd s
       \le C_q\|b\|_{L^q(0,t)}\|b\|_{L^\infty(0,t)} .
\end{equation}
Here $b\in L^\infty(0,t)$ is scalar. If $b\ne0$, put $h_b=(\|b\|_{L^q(0,t)}/\|b\|_{L^\infty(0,t)})^q\le t$. The part with lag less than $h_b$ is bounded by $q h_b^{1/q}\|b\|_{L^\infty(0,t)}^2$. The rest is bounded by
\[
 \|b\|_{L^q(0,t)}^2
 \left(\int_{h_b}^\infty r^{-(q-1)/(q-2)}\,\dd r\right)^{(q-2)/q}
 = C_q h_b^{-1/q}\|b\|_{L^q(0,t)}^2 .
\]
The choice of $h_b$ gives \eqref{splitfive}, including at $\beta=4/7$.

Partition $[0,T]$ at $0=t_0<\cdots<t_m=T$ so that
$T^\theta\|A_N\|_{L^q(t_{j-1},t_j)}\le\varepsilon$. By \eqref{basicfive} we may take $m\le1+(C_{\beta,\nu}MT^\theta/\varepsilon)^q$. Put $\mathfrak W_j=\mathfrak M_N(t_j)$, $\mathfrak W_0=0$. For $t\in(t_{j-1},t_j]$ use $(t-s)^{-5\beta/4}\le T^\theta(t-s)^{-1+1/q}$ and apply \eqref{splitfive} separately on the parts of $(t/2,t)$ before and after $t_{j-1}$. More precisely take $b$ to be $A_N$ on the relevant part and zero elsewhere. The two supremum bounds are $(2/t)^{1/q}\mathfrak W_{j-1}$ and $(2/t)^{1/q}\mathfrak W_j$, respectively. This uses $1-1/q-5\beta/4=\theta$. The two contributions, including $t^{1/q}$, have sum at most
\[
 C T^\theta M \mathfrak W_{j-1}+C\varepsilon \mathfrak W_j.
\]
If $\mathfrak W_j>\mathfrak W_{j-1}$, the maximum occurs in $(t_{j-1},t_j]$ since $s^{1/q}A_N(s)$ is continuous and vanishes at zero for each fixed $N$. Take $t$ to be such a maximizing time. By \eqref{capen} and \eqref{pointfive},
\[
 \nu \mathfrak W_j^2\le C\big[M^2+\mathfrak W_j(M+T^\theta M^2+
                 T^\theta M \mathfrak W_{j-1}+\varepsilon \mathfrak W_j)\big].
\]
Choose $C\varepsilon<\nu/2$. Absorb and use Young's inequality on the terms linear in $\mathfrak W_j$. Thus
\[
 \mathfrak W_j\le C_{\beta,\nu}\big(M+T^\theta M^2\big)
        +(1+C_{\beta,\nu}T^\theta M)\mathfrak W_{j-1},
\]
also when $\mathfrak W_j=\mathfrak W_{j-1}$. The partition can depend on $N$ since both its length in pieces and the coefficients in this recursion are bounded independently of $N$. Induction bounds $\mathfrak W_m$. Returning to \eqref{pointfive} and \eqref{capen} proves the full estimate. All time horizon factors in this argument occur through $T^\theta$.
\end{proof}

\subsection*{Compactness in the uniform kinetic norm}
We give the details on $\R^5$ since local convergence alone would leave open the possibility of loss of mass at spatial infinity.

\begin{lem}\label{tightfive}
The paths $U_N$ are relatively compact in $\ct([0,T];\slg)$ for each finite $T$. On every $[b,T]$, $0<b<T$, they are uniformly H\"older continuous in $L^2$ with exponent $1-3\beta/4$. Moreover
\[
 |\kin_N(t)-\kin_N(s)|\le C_{b,T}|t-s|^{1-\beta/4},\qquad b\le s,t\le T .
\]
\end{lem}
\begin{proof}
Let $b\le s<t\le T$ and $h=t-s\le1$. We estimate the increment in \eqref{regfive} in two norms. For $\iota=0,1$ set $\sigma_\iota=(3-2\iota)\beta/4$, taking $\HH^0=L^2$. As in \eqref{negmult},
\[
 \|\sg(r)\|_{\HH^{-3/2}\to\HH^{-\iota}}
 +r\|\partial_r\sg(r)\|_{\HH^{-3/2}\to\HH^{-\iota}}
 \le C r^{-\sigma_\iota},\qquad r>0 .
\]
Indeed the required power of $|\xi|$ is $3/2-\iota$ and
$x^{(3-2\iota)/4}(|m_\beta(x)|+x|m_\beta'(x)|)$ is bounded. For the increment of the free term use \eqref{negmult} for $\iota=1$ and $\|\partial_r\sg(r)\|_{2\to2}\le C/r$ for $\iota=0$. The increment is bounded by $C_bMh$.

By \eqref{basicfive} and \eqref{recordbound}, $\|\nlsrc\|_{\HH^{-3/2}}\le C A_N^2$ is uniformly integrable on $(0,T)$ since $q/2>1$. It is uniformly bounded on $[b/2,T]$. Source times up to $b/2$ thus contribute at most $C_{b,T}h$. For source times $y\in[b/2,s]$ use $r=s-y$. The norm of the kernel difference is bounded by $Cr^{-\sigma_\iota}$ for $0<r<h$ and by $Ch r^{-1-\sigma_\iota}$ for $r\ge h$. Including the integral from $s$ to $t$ gives
\[
 \|U_N(t)-U_N(s)\|_{\HH^{-\iota}}\le C_{b,T}
 \left(h+\int_0^h r^{-\sigma_\iota}\,\dd r+
                 h\int_h^\infty r^{-1-\sigma_\iota}\,\dd r\right)
 \le C_{b,T}h^{1-\sigma_\iota}.
\]
Only the difference is taken in $\HH^{-1}$. Pairing it with $U_N(t)+U_N(s)$ in $\HH^1$ gives the assertion for $\kin_N$ by \eqref{recordbound}. Larger increments follow from the kinetic bound for the two asserted estimates.

At zero the integrated equation gives $U_N(t)-U_N(0)\to0$ uniformly in $H^{-m_0}$ as $t\downarrow0$, $m_0>5/2+2$. For any $N_j\to\infty$ and $t_j\downarrow0$, $U_{N_j}(t_j)\rightharpoonup u_0$ in $L^2$ by density. The kinetic bound gives strong convergence, and $U_{N_j}(0)\to u_0$ as well. The remaining finite sets of indices cause no difficulty.

For spatial tightness take $\chi_R(x)=\chi_{\rm out}(x/R)$, $0\le\chi_{\rm out}\le1$, with $\chi_{\rm out}$ smooth, zero on the unit ball and one off the ball of radius two. Test the differentiated equation against $\chi_R^2 U_N$ and integrate to $t\le T$. The principal viscosity term is $\nu\Q_t(\chi_R\nabla U_N)\ge0$. For the other term use \eqref{onepair} with $g=\nabla U_N$ and $z=U_N\otimes\nabla(\chi_R^2)$. Multiplication by the spatial vector $\nabla(\chi_R^2)$ commutes with the Fourier transform in time. Hence
\[
\Q_t(z)^{1/2}\le C R^{-1}\Q_t(U_N)^{1/2},\qquad
 |\Tpair(g,z)|\le C_{\beta,\nu}M R^{-1}\Q_t(U_N)^{1/2}.
\]
We claim that $\Q_t(U_N)$ is uniformly bounded on $[0,T]$. For spatial frequencies $|\xi|>1$ insert $1\le|\xi|^2$ in the squared Fourier norm and use \eqref{basicfive}. For $|\xi|\le1$ use bounded variation in time, counting both endpoint jumps as in Lemma~\ref{coer}. Indeed $\|\fftcut_1\nlsrc(t)\|_2\le CM^2$ by the $L^1$ tensor bound, and $\|\fftcut_1\partial_t\sg(t)\|_{2\to2}\le Ct^{\beta-1}$. Differentiating the low frequency part of \eqref{regfive} thus gives $\|\fftcut_1\dot U_N(t)\|_2\le C_T(Mt^{\beta-1}+M^2)$, integrable uniformly in $N$. Consequently $\|\Ltime[\one_{(0,t)}\fftcut_1 U_N](\tau)\|_2\le C_T/(1+|\tau|)$ uniformly in $t\le T$. The integral in \eqref{quad} converges since $\alpha<1$. This proves the claimed bound for $\Q_t(U_N)$ and bounds the remaining viscosity term by $C_T/R$.

Write $\conv(a_N,a_N)=\Div(a_N\otimes a_N)+\nabla\press_N$, where $\press_N=\sum_{i,j} \mathsf R_i\mathsf R_j(a_{N,i}a_{N,j})$ before the outer cutoff. Here $\mathsf R_j$ has symbol $-\ii\xi_j/|\xi|$. The Riesz transform bound gives $\|\press_N\|_{3/2}\le C\|a_N\|_3^2$. Move $\smooth_N$ to the test. The test becomes $\chi_R^2 a_N+[\smooth_N,\chi_R^2]U_N$, with $[A,B]=AB-BA$. Integration by parts and incompressibility give
\[
 \ip{\conv(a_N,a_N)}{\chi_R^2 a_N}
 =-\int_{\R^5}\big(\tfrac12|a_N|^2+\press_N\big)
             a_N\cdot\nabla(\chi_R^2)\,\dd x .
\]
We may first cut off at a second radius tending to infinity, since the displayed flux is integrable even before multiplication by the derivative of the cutoff. This contribution is bounded by $C R^{-1}\|a_N\|_3^3$. For the other term use
\[
 \|\nabla[\smooth_N,\chi_R^2]U_N\|_3\le C R^{-1}\|U_N\|_3 .
\]
In fact if $\cutkernel_N(x)=N^5 \cutkernel_1(Nx)$ is the convolution kernel, differentiating the commutator gives a kernel bounded by $C R^{-1}|x||\nabla\cutkernel_N(x)|$ and a term bounded by $C R^{-1}|\smooth_N U_N|$. The $L^1$ norm of $x\mapsto |x||\nabla\cutkernel_N(x)|$ is independent of $N$ by $y=Nx$. For the other term use the uniform $L^3$ operator bound on $\smooth_N$. Integrating by parts once on both the pressure and the tensor therefore bounds the commutator pairing by $C R^{-1}\|a_N\|_3^2\|U_N\|_3$. Since $\|U_N\|_3^3\le C\|U_N\|_2^{1/2}A_N^{5/2}$ and $q\ge7/2$, both contributions are integrable uniformly. It follows that
\[
 \sup_{t\le T}\|\chi_R U_N(t)\|_2^2
       \le\|\chi_R\smooth_Nu_0\|_2^2+C_T/R .
\]
The initial terms tend to zero uniformly in $N$ as $R\to\infty$ by strong convergence of the initial data. Local Rellich compactness at positive times, tightness, and the time estimates give the assertion by Arzel\`a--Ascoli.
\end{proof}

\begin{proof}[Proof of Theorem~\ref{fiveglobal}(i)]
Take a diagonal subsequence from Lemma~\ref{tightfive}. Both $U_N$ and $a_N$ converge to $U$ in $\ct([0,T];L^2)$, since $\smooth_N$ converges uniformly on compact subsets of $L^2$. The tensors converge in $\ct([0,T];L^1)$. The argument in Proposition~\ref{weak} gives \eqref{integrated}, \eqref{weakenergy} and $U\in\X_T$. At every positive time the gradients converge weakly in $L^2$ by \eqref{recordbound} and distributional identification. Indeed at each such time every weak cluster point is the gradient of the same $U(t)$. The same subsequence therefore works at every positive time. The map $t\mapsto\nabla U(t)$ is strongly measurable on $(0,T]$, since it is the pointwise $L^2$ limit of the continuous maps $t\mapsto\nabla\fftcut_k U(t)$ as $k\to\infty$. Put $\kin(t)=\|U(t)\|_2^2$. We claim that along this subsequence
\[
 \Db\kin_N\longrightarrow\Db\kin\quad\hbox{uniformly on }[b,T],\qquad 0<b<T .
\]
Indeed $\kin_N\to\kin$ uniformly on $[0,T]$. In the difference formula following \eqref{lag} the part $0<h<\delta<b/2$ is bounded by $C_{b,T}\delta^{1-5\beta/4}$ by Lemma~\ref{tightfive} on $[b/2,T]$. The exponent is at least $2/7$. For $h\ge\delta$ and for the initial term use uniform convergence. The limit is the Caputo derivative since $\partial_t I_t^{1-\beta}(\kin_N-\kin_N(0))$ converges to it in distributions. In particular it has a continuous version at positive times.

By \eqref{capen}, weak lower semicontinuity and Fatou's lemma, for each $0<t\le T$,
\[
 \nu\left(\|\nabla U(t)\|_2^2+(I^\alpha\mathfrak R_\alpha[\nabla U])(t)\right)
 \le -\Db\kin(t).
\]
Indeed the differences of gradients converge weakly for every pair $0<y<s$. First apply Fatou to the squared differences with weight $(s-y)^{-1-\alpha}$ in $y$, including the nonnegative boundary term by lower semicontinuity. Apply it again in $s$ with weight $(t-s)^{-\beta}/\Gamma(\alpha)$. By \eqref{capen} and \eqref{recordbound} the right side is at most $C_{\beta,\nu,M,T}t^{-\beta}$. Thus
\begin{equation}\label{oscfive}
 t^\beta\big(\|\nabla U(t)\|_2^2+
           (I^\alpha\mathfrak R_\alpha[\nabla U])(t)\big)\le C_{\beta,\nu,M,T}.
\end{equation}
The bounds are independent of $T$ for $\beta=4/7$. We use only the inequality after passage to the limit.

The mild equation holds with an absolutely convergent tensor integral in $L^2$ at each positive time. Indeed \eqref{heat} from $L^{5/3}$ to $L^2$ with one derivative bounds the integrand by
$C_T(t-s)^{-3/(2q)}s^{-2/q}$. Apply the estimate to the approximations. For each $0<s<t$ the tensors converge strongly in $L^l$ for $1<l<5/3$ by interpolation with their bounded $L^{5/3}$ norms. Take $l=3/2$ in \eqref{heat}, for which $1+5(1/l-1/2)=11/6<2$. For fixed lag use also strong $L^2$ convergence of the outer multiplier $\smooth_N$ to the identity. The preceding $L^{5/3}$ estimate supplies the integrable majorant, since $3/(2q)\le3/7$ and $2/q\le4/7$. The two input exponents serve different purposes. The smaller one gives convergence for each fixed lag, and the larger gives the bound uniform in $N$ for the time integral.

Proposition~\ref{five} identifies every limit with $u$ throughout its interval of existence. In particular all the limits agree there. Near zero, $s^{1/r_6}\|u(s)\|_6\to0$ and
$\|u(s)\|_4^2\le M^{1/2}\|u(s)\|_6^{3/2}$. By \eqref{ml} with $b=2$, $\|\nabla\sg(r)\Psol\Div F\|_2\le Cr^{-\beta}\|F\|_2$. The gradient norm of the nonlinear integral, multiplied by $t^{1/q}$, is therefore bounded by
\[
 C M^{1/2}\left(\sup_{0<s\le t}s^{1/r_6}\|u(s)\|_6\right)^{3/2}
 t^{1/q}\int_0^t(t-s)^{-\beta}s^{-5/(2q)}\,\dd s=o(1)t^\theta .
\]
Indeed $1/q+1-\beta-5/(2q)=\theta$, and both singularities are integrable. For the free term use \eqref{ml} and dominated convergence. This proves the asserted vanishing limit.
\end{proof}

\subsection*{A necessary and sufficient condition involving only the approximations}
We include the endpoint spatial estimate used below. For $p_*=30/11$,
\begin{equation}\label{fulltwo}
 \|\sg(t)\Psol\Div F\|_6\le Ct^{-\beta}\|F\|_{p_*}.
\end{equation}
Indeed $1/p_*-1/6=1/5$. The multiplier of $t^\beta\Lambda^2\sg(t)$ is uniformly bounded on $L^{p_*}$. To see this, $x^j|m_\beta^{(j)}(x)|\le C_j m_\beta(x/2)$ for $j\ge0$ by subordination. Thus $x m_\beta(x)$ and its derivatives multiplied by the corresponding powers of $x$ are bounded by \eqref{ml}. In particular for $x=\nu t^\beta|\xi|^2$ and every multi-index $\kappa$ with $|\kappa|\le3$ the chain rule gives
\[
 \sup_{t>0,\,\xi\ne0}|\xi|^{|\kappa|}
  \left|\partial_\xi^\kappa\big[t^\beta|\xi|^2m_\beta(\nu t^\beta|\xi|^2)\big]\right|
 \le C_{\beta,\nu,\kappa}.
\]
Each term is bounded by a constant times $x^{1+j}|m_\beta^{(j)}(x)|$ with $0\le j\le|\kappa|$. Three derivatives suffice for the Mihlin theorem in dimension five. The remaining spatial operator is a product of Riesz transforms and $\Lambda^{-1}$, so the spatial Hardy--Littlewood--Sobolev inequality proves \eqref{fulltwo}. This uses the full two derivatives without taking a negative first moment of the clock.

For $J\subset(0,T)$ restriction of the source times gives
\begin{equation}\label{Zfive}
 \|\B_J(v,w)\|_{\V_T}
 \le C T^\theta\|v\|_{\V(J)}\|w\|_{\V(J)},
\end{equation}
\begin{equation}\label{mixfive}
 \|\B_J(v,w)\|_{\V_T}
 \le C\|v\|_{\W(J)}\|w\|_{\V(J)}.
\end{equation}
The first bound uses \eqref{heat} from $L^3$ to $L^6$ and
$t^{-11/(6q)}\le T^\theta t^{-1+1/r_6}$ for $0<t\le T$. Apply the one-dimensional Hardy--Littlewood--Sobolev inequality with input exponent $r_6/2>1$. For the second bound apply \eqref{fulltwo} and the same time inequality of order $\alpha$ with reciprocal input exponent
$1/r_5+1/r_6=1-\beta/6<1$. Thus the input exponent is strictly between $1$ and $1/\alpha$, and subtraction of $\alpha$ from its reciprocal leaves $1/r_6$. Extend the source by zero outside $J$ and dominate the one-sided integral by the full fractional integral on $\R$. Either assignment of the two factors is allowed. The estimates include the response after $J$.

For later use, if $v,w\in\Y_T\cap\V_T$, the $L^6$ integral defining $\B(v,w)(t)$ in \eqref{Zfive} exists for almost every $t$ and represents the continuous $L^2$ path of Lemma~\ref{linear} at those times. In fact the convolution of $\|v(\cdot)\|_6\|w(\cdot)\|_6$ with the causal kernel $s^{-\gamma_6}$ belongs to $L^{r_6}(0,T)$. At every time where that convolution is finite one can test the $L^6$ integral against a Schwartz field. The scalar integral agrees with that obtained from the $H^{-1}$ integral of Lemma~\ref{linear}, since $v\otimes w\in L^{q'}L^2$ and at each positive lag the spatial operators agree on $L^2\cap L^3$ by smooth approximation in both norms. This proves agreement as distributions. It applies also to a restriction of the source times. Remark~\ref{rem:int} explains the importance of this distinction even for $v=w$.

\begin{lem}\label{continuefive}
If $T_*<\infty$, then $\|u\|_{\W(0,T_*)}=\|u\|_{\V(0,T_*)}=\infty$.
\end{lem}
\begin{proof}
First suppose the $\W$ norm is finite. For $s<T_*$ use \eqref{mixfive} on $(s,t)$, $s<t<T_*$. The free term has bounded $\V(0,T_*)$ norm by the weighted spectral estimate in Proposition~\ref{five}. The contribution of $(0,s)$ is bounded by \eqref{Zfive}. Choose $s$ close enough to $T_*$ to make the coefficient $C\|u\|_{\W(s,T_*)}$ smaller than $1/2$. Absorption and $t\uparrow T_*$ give the finite $\V$ norm.

Suppose now that this latter norm is finite. Take a smooth time function $\eta$ equal to zero up to $b>0$ and one from some $c\in(b,T_*)$ onward. Then $w=\eta u$ satisfies
\[
 w=G+\B(u,w),\qquad
 G(t)=\eta(t)\sg(t)u_0-
 \int_0^t(\eta(t)-\eta(s))\sg(t-s)\conv(u,u)(s)\,\dd s .
\]
The function $G$ belongs to $L^\infty(0,T_*;L^6)$ since the extra factor $t-s$ removes the singularity and $\|u\|_6^2$ is integrable. Fix a finite $m>2r_6$. For $l=r_6,m$, the operator $w\mapsto\B(u,w)$ on $L^l(b,T_*;L^6)$ with zero extension of $w$ before $b$ has norm at most
$C_l T_*^\theta\|u\|_{\V(b,T_*)}$ by time fractional integration. Indeed if $1/p_l=1/r_6+1/l$ then $1<p_l<r_6$. The spatial product belongs to $L^3$, and convolution with the lag power $-1+1/r_6$ maps $L^{p_l}$ into $L^l$ in time. Choose $b$ so both norms are less than $1/2$. The solutions in the two spaces coincide by inclusion and uniqueness. Thus $u\in L^m(c,T_*;L^6)$. As $11/(6q)+2/m<1$, direct integration in the mild equation now gives a bounded continuous $L^6$ path up to $T_*$ away from zero. For $t$ close to $T_*$, the part with $c<s<t$, $t-s<\delta$ is at most
\[
 C\left(\int_0^\delta r^{-\gamma_6 m/(m-2)}\,\dd r\right)^{1-2/m}
 \|u\|_{L^m(c,T_*;L^6)}^2
 \le C_m\delta^{1-\gamma_6-2/m}\|u\|_{L^m(c,T_*;L^6)}^2 .
\]
For lags at least $\delta$ use strong continuity of the kernel and $\|u\|_6^2\in L^1(0,T_*)$. These arguments also apply to the old integral for $t\ge T_*$, with the source extended by zero beyond $T_*$.

For $t\ge T_*$ take the free term plus the contribution of $(0,T_*)$ as the prescribed path. It is continuous into $L^2\cap L^6$ at and beyond $T_*$. For $L^2$ use $\|u\|_4^2\le M^{1/2}\|u\|_6^{3/2}$ and the lag power $1/q$ near $T_*$. The $L^6$ assertion follows from the preceding argument. On $\ct([T_*,T_*+h];L^2\cap L^6)$ let $R=2(1+A)$, where $A$ bounds the norm of the prescribed path on $[T_*,T_*+1]$. As at the end of Proposition~\ref{five}, $2CR(h^{1-1/q}+h^{1-\gamma_6})\le1/2$ suffices for invariance and contraction on the ball of radius $R$. The resulting path belongs to $\Y_{T_*+h}$ by interpolation, hence to $\X_{T_*+h}$ by Lemma~\ref{linear}. It retains \eqref{fivenorm}. This contradicts maximality.
\end{proof}

\begin{proof}[Proof of Theorem~\ref{fiveglobal}(ii), except for spatial regularity]
On every $[0,S]$ with $S<T_*$ we first prove $a_N\to u$ in $\V_S$. Set $\varrho_N=u-a_N$. By \eqref{regfive},
\[
 \varrho_N=(\Id-\smooth_N^2)u+
 \smooth_N^2\big(\B(\varrho_N,u)+\B(u,\varrho_N)-\B(\varrho_N,\varrho_N)\big).
\]
The first term tends to zero in $\V_S$. Partition into finitely many intervals making the coefficient of the two mixed terms on each interval at most $1/2$, by \eqref{Zfive} and the uniform $L^6$ operator bound. If convergence holds on the preceding intervals, the whole contribution from their difference terms tends to zero by \eqref{Zfive}. On each initial portion of the current interval the difference norm $x$ thus satisfies
$x\le\varepsilon_N+x/2+C_S x^2$ with $0<\varepsilon_N\downarrow0$ after adding $1/N$ and taking a decreasing majorant. Here $x$ is continuous in the upper limit because $r_6<\infty$, and starts at zero on this piece. At a first value $4\varepsilon_N$ we would have $1\le16C_S\varepsilon_N$, impossible for large $N$. This proves convergence by induction. The argument uses only the known solution on $[0,S]$.

By $\|z\|_5\le\|z\|_2^{1/10}\|z\|_6^{9/10}$ and $(9/10)r_5\le r_6$, we have
\[
 \|\varrho_N\|_{\W_S}\le
 S^{1/r_5-9/(10r_6)}(2M)^{1/10}\|\varrho_N\|_{\V_S}^{9/10}\longrightarrow0 .
\]
In particular the time factor is one at the critical order. This proves the necessity of \eqref{checkfive} for $T<T_*$. Conversely, if \eqref{checkfive} holds and $T_*\le T$, a subsequence converges weakly in $\W_T$ by reflexivity. On each $[0,S]$ as above its weak limit is $u$. Thus $u\in\W(0,T_*)$, contradicting Lemma~\ref{continuefive}.

For dependence on the initial velocity put $\mathcal U_T=\X_T\cap\V_T$ with the sum norm. Write $\mathcal U(J)=\X(J)\cap\V(J)$, with $\X(J)=\ct(\overline J;\slg)\cap L^q(J;\HH^1)$, again with the sum norm. Since $1/(2q')-3/(4r_6)=\theta/2$,
\[
 \|w\|_{\Y(J)}\le |J|^{\theta/2}
 \|w\|_{L^\infty(J;L^2)}^{1/4}\|w\|_{\V(J)}^{3/4}.
\]
By \eqref{bilinear} and \eqref{Zfive} the map
$(v,h)\mapsto v-\sg(\cdot)h-\B(v,v)$ from $\mathcal U_T\times\slg$ into $\mathcal U_T$ is analytic. Indeed the preceding interpolation gives $\mathcal U_T\subset\Y_T$. The two bounds define the same bilinear map by the distributional identification following \eqref{mixfive}. For the free term use Lemma~\ref{linear} and the spectral estimate in Proposition~\ref{five}. To invert its derivative in $v$ at $u$, partition $(0,T)$ so that
\[
 2C T^{\theta/2}\|u\|_{\Y(J)}+2C T^\theta\|u\|_{\V(J)}<1/2
\]
on every piece, with $C$ dominating both bilinear constants. The response to the linearized source on $J$ has norm on the whole interval bounded by this coefficient times the $\mathcal U(J)$ norm of the variation. For an inhomogeneous term $G_1\in\mathcal U_T$ construct the variation $w$ successively in $\mathcal U(J_j)$ as in \eqref{inverse}. The response from $J_j$ vanishes at its left endpoint by Lemma~\ref{linear}, so the continuous parts match. On all of $[0,T]$ put
\[
 G_{j+1}=G_j+\B_{J_j}(u,w)+\B_{J_j}(w,u).
\]
Thus $\|w\|_{\mathcal U(J_j)}\le2\|G_j\|_{\mathcal U_T}$ and $\|G_{j+1}\|_{\mathcal U_T}\le2\|G_j\|_{\mathcal U_T}$. At the last stage the resulting path equals the variation on the entire interval. This proves bounded invertibility.

The implicit function theorem gives an analytic solution in $\mathcal U_T$ for nearby data. On any common interval $[0,S]$, $S\le T$, the equation in $\V_S$ is needed only almost everywhere. Two solutions of this integral identity in $\V_S$ with the same datum agree almost everywhere by \eqref{Zfive} and a partition using the sum of their $\V_S$ norms. For paths in $\mathcal U_S$ the continuous $L^2$ versions therefore agree at every time. Hence the analytic solution agrees with the local solution throughout the common interval. Lemma~\ref{continuefive} excludes a maximal time at or before $T$ since the $\V_T$ norm is finite. This proves openness of the set of data admitting continuation through $T$ and real analyticity there, in particular local Lipschitz dependence.
\end{proof}

\subsection*{Temporal oscillation of the gradient and a necessary growth rate}
The nonnegative integral in \eqref{oscfive} improves the growth condition obtained from the uniform gradient bound alone. In the next proof the mean of the velocity on each interval separates a slowly varying part of the history from its changes on that interval.

\begin{proof}[Proof of Theorem~\ref{fiveglobal}(iii)]
Suppose $T_*<\infty$. Write $h_i=T_*2^{-i-2}$, $I_i=(T_*-2h_i,T_*-h_i)$, $i\ge0$, and $\gamma_* =4\alpha/3$. Let
\[
 b_6(t)=\|u(t)\|_6,\qquad b_5(t)=\|u(t)\|_5,\qquad
 \Psi_i=h_i^{\gamma_*}\sup_{I_i} b_6,\qquad
 \Phi_i=h_i^\alpha\left(\fint_{I_i} b_5^8\right)^{1/8}.
\]
Here $\fint_J$ denotes the time integral divided by $|J|$. Write $\bar u_i=\fint_{I_i}u$ and, for $i\ge1$, put $J_i=I_{i-1}\cup I_i$ and
\[
 \osc_i^2=\fint_{J_i}\left\|\nabla u-\fint_{J_i}\nabla u\right\|_2^2 .
\]
We claim $\sum_{i\ge1}\osc_i^2<\infty$. Indeed \eqref{oscfive} at $T_*$ for a global limit $U$ applies, since $U=u$ before $T_*$. For $y<s$ in $J_i$,
\[
 (T_*-s)^{-\beta}(s-y)^{-1-\alpha}\ge c h_i^{-2}.
\]
The sets $J_i\times J_i$ have bounded overlap up to null sets. In fact $|J_i|=3h_i$, and expansion of the square gives
\[
 \osc_i^2=|J_i|^{-2}\int_{J_i}\!\int_{J_i\cap(0,s)}
                  \|\nabla u(s)-\nabla u(y)\|_2^2\,\dd y\,\dd s .
\]
By symmetry we used the half of the square with $y<s$. The preceding weight bound gives
\[
 \sum_{i\ge1}\osc_i^2\le C_\beta(I^\alpha\mathfrak R_\alpha[\nabla U])(T_*)<\infty .
\] No terminal energy equality is needed.

For $z\in\HH^1\cap L^6$ we have
\begin{equation}\label{interp56}
 \|z\|_5\le C\|\nabla z\|_2^{1/4}\|z\|_6^{3/4}.
\end{equation}
Use this on $u-\bar u_i$ and $\bar u_i-\bar u_{i-1}$. The mean squared deviation from $\nabla\bar u_i$ on $I_i$ is at most $3\osc_i^2$ by minimization over constant vectors in the Hilbert space $L^2$. Comparing both means with the mean over $J_i$ gives $\|\nabla(\bar u_i-\bar u_{i-1})\|_2\le C\osc_i$. Bound the $L^6$ norms by the corresponding suprema on the two intervals. Raising \eqref{interp56} to power eight leaves power two on the gradient and power six on the $L^6$ norm. We obtain
\[
 h_i^\alpha\left[\left(\fint_{I_i}\|u-\bar u_i\|_5^8\right)^{1/8}
       +\|\bar u_i-\bar u_{i-1}\|_5\right]
 \le C \osc_i^{1/4}(\Psi_i+\Psi_{i-1})^{3/4}.
\]
The exponents use $3\gamma_*/4=\alpha$. Write $\bar u_i=\bar u_0+\sum_{l=1}^i(\bar u_l-\bar u_{l-1})$. After weighting, each earlier difference acquires $2^{-(i-l)\alpha}$. Consequently, writing $D_i=\osc_i^{1/4}(\Psi_i+\Psi_{i-1})^{3/4}$, we have
\[
 \Phi_i\le C2^{-i\alpha}\Phi_0+C\sum_{l=1}^i2^{-(i-l)\alpha}D_l .
\]
The term with $l=i$ includes the fluctuation around the mean on $I_i$. The geometric sequence is summable. Young's inequality for convolution of an $\ell^1$ sequence with an $\ell^8$ sequence, with $D_l$ set equal to zero outside $1\le l\le j$, gives
\begin{equation}\label{oscseries}
 \sum_{i=0}^j \Phi_i^8\le C_0+C\sum_{i=1}^j \osc_i^2(\Psi_i+\Psi_{i-1})^6 ,
\end{equation}
where $C_0$ depends on the first interval.

We next prove a lower bound proportional to $j$ on the left. The contribution to $b_6(t)$ from the free term and times before $T_*/2$ is bounded for $T_*/2\le t<T_*$. Use \eqref{fulltwo} and local boundedness in $L^6$ near $T_*/2$, and \eqref{heat} with the integrable $b_6^2$ away from it. Thus
\[
 b_6(t)\le C+C\int_{T_*/2}^t(t-s)^{-\beta} b_5(s) b_6(s)\,\dd s.
\]
On a subinterval of $I_i$ of length $\ell_I$, the contribution of its past portion at any time in or after that subinterval is bounded by
\[
 C \Phi_i(\ell_I/h_i)^{\alpha-1/8}\sup_{\text{subinterval}} b_6 ,
\]
by H\"older, since $8\beta/7<1$. Indeed the $L^{8/7}$ norm of the kernel over any such past portion is bounded by $C\ell_I^{\alpha-1/8}$ and $\|b_5\|_{L^8(I_i)}=h_i^{1/8-\alpha}\Phi_i$. Define $\rho_{\rm dy}=2^{-\gamma_*}$ and
\[
 H_j=h_j^{\gamma_*}+\sum_{i=0}^j \rho_{\rm dy}^{\,j-i} \Phi_i \Psi_i .
\]
For $t\in I_j$, $j\ge1$, all preceding contributions to $h_j^{\gamma_*} b_6(t)$ are bounded by $C H_{j-1}$. Subdivide $I_j$ into $m_j$ equal intervals, choosing $m_j\le C(1+\Phi_j^{z_*})$, $z_*=1/(\alpha-1/8)<8$, so that $C \Phi_j m_j^{-1/z_*}\le1/2$. If $x_n$ is the normalized supremum on piece $n$, absorption gives $x_n\le C H_{j-1}+C\sum_{l<n}x_l$. Consequently
\[
 \Psi_j\le C\exp(C \Phi_j^{z_*})H_{j-1},\qquad
 H_j=\rho_{\rm dy}H_{j-1}+\Phi_j \Psi_j .
\]
Taking logarithms and using $\log(1+C x\exp(C x^{z_*}))\le C'(x+x^{z_*})$ gives
\begin{equation}\label{oscgrow}
 \log H_j\le \log H_0-j\gamma_*\log 2+
              C\sum_{i=1}^j(\Phi_i+\Phi_i^{z_*}).
\end{equation}

There is a positive lower bound for $H_j$. Indeed on $[T_*-h_j,T_*)$ the history up to $T_*-h_j$ is bounded by $C H_j$ after multiplication by $h_j^{\gamma_*}$. For the remaining portion use \eqref{interp56}, \eqref{oscfive} and the bound on the gradient away from zero. The continuous function
$Y_j(t)=h_j^{\gamma_*}\sup_{T_*-h_j\le s\le t} b_6(s)$ satisfies
\[
 Y_j(t)\le C H_j+C Y_j(t)^{7/4},
 \qquad Y_j(T_*-h_j)\le C H_j .
\]
Indeed on this last part $b_5 b_6\le C b_6^{7/4}$, and the integral of the time kernel is at most $h_j^\alpha/\alpha$. Thus the power of $h_j$ after normalization is $\gamma_*+\alpha-7\gamma_*/4=0$. For sufficiently small $H_j$ the function could never cross $2C H_j$. Boundedness of $b_6$ on that terminal interval contradicts Lemma~\ref{continuefive}. This proves the lower bound.

Now \eqref{oscgrow} and H\"older's inequality, with $z_*<8$, imply
$\sum_{i=0}^j \Phi_i^8\ge c j$ for all large $j$. Indeed for $d_j=j^{-1}\sum_{i=1}^j\Phi_i^8$ they give $\gamma_*\log 2\le O(j^{-1})+C(d_j^{1/8}+d_j^{z_*/8})$, so $d_j$ is bounded away from zero. We retain a summability conclusion from this bound. Set $\mathfrak B_j=1+\max_{0\le i\le j}\Psi_i^6$ and $\Sigma_j=\sum_{i=1}^j \osc_i^2(\Psi_i+\Psi_{i-1})^6$. By \eqref{oscseries}, $\Sigma_j\ge c'j$ eventually. Also
\[
 \sum_{i\ge1}\frac{\Sigma_i-\Sigma_{i-1}}{\mathfrak B_i}\le 64\sum_{i\ge1}\osc_i^2<\infty,\qquad \Sigma_0=0 .
\]
The partial sum up to $j$ on the left is $\Sigma_j/\mathfrak B_j+\sum_{i<j}\Sigma_i(1/\mathfrak B_i-1/\mathfrak B_{i+1})$. If $\Sigma_i\ge c'i$ for $i\ge i_0$, monotonicity of $\mathfrak B_i$ bounds this expression from below by
\[
 c'\left[\frac{j}{\mathfrak B_j}+\sum_{i=i_0}^{j-1}i\left(\frac1{\mathfrak B_i}-\frac1{\mathfrak B_{i+1}}\right)\right]
 =c'\left[\frac{i_0}{\mathfrak B_{i_0}}+\sum_{i=i_0+1}^{j}\frac1{\mathfrak B_i}\right].
\]
Thus
\begin{equation}\label{oscmax}
 \sum_{j\ge1}\frac{1}{1+\max_{0\le i\le j}\Psi_i^6}<\infty .
\end{equation}
On $I_i$, $\logtime(t)$ is comparable with $1+i$ and $h_i\le T_*-t\le2h_i$. A finite limsup in \eqref{ratefive} would give $\mathfrak B_j\le C(1+j)\log(\ee+j)$, contradicting \eqref{oscmax}.
\end{proof}

\subsection*{The two spatial derivatives in dimension five}
We return to the regularity assertion of Theorem~\ref{fiveglobal}(ii). In dimension five the estimate leading to \eqref{logineq} would use a multiplier of order $5/2$. We separate the velocity in $L^6$ from its gradient in $L^3$. This requires exactly two derivatives on the kernel in the estimate of the gradient.

\begin{prop}\label{smoothingfive}
For $0<S<T_*$ the solution $u$ of Proposition~\ref{five} is in $\ct((0,S];H^2)$,
\[
 \sup_{0<t\le S} t^\beta\|\Delta u(t)\|_2<\infty,\qquad
 t^\beta\|\Delta u(t)\|_2\longrightarrow0\quad(t\downarrow0).
\]
At each $0<t\le S$, \eqref{exact} holds for $0<\varepsilon\le1$. Moreover, for some $b_0\in(0,T_*)$,
\begin{equation}\label{earlyfive}
 \sup_{z\in\{u,a_1,a_2,\ldots\}}
 \left\{\sup_{0<t\le b_0}t^\beta\|\Delta z(t)\|_2+
 \int_0^{b_0}\|\conv(z,z)(t)\|_2\,\dd t\right\}<\infty .
\end{equation}
The sources in \eqref{earlyfive} are uniformly bounded in $L^2$ on each compact subinterval of $(0,b_0]$.
\end{prop}
\begin{proof}
Retain $\delta_6,\gamma_6$ and $\prof$ from Proposition~\ref{five}. Set
\[
 \gprof(z)(t)=t^{\gamma_6}\|\nabla z(t)\|_3,\qquad
 K_{\lambda}^{*}(y)=\ee^{-(1-2\delta_6)y}(1-\ee^{-y})^{-\lambda},
 \quad y>0 .
\]
In this proof, for $0<S\le\infty$, write $\mathfrak Z_S(H)=\|H\|_{2,*;(0,S)}+\|H\|_{L^\infty(0,S)}$.
Both $K_{\gamma_6}^{*}$ and $K_\beta^{*}$ are integrable, since
$1-2\delta_6\ge1/21$ and $\gamma_6,\beta<1$. On the whole half-line the free profiles $\prof(\sg(\cdot)u_0)$ and $\gprof(\sg(\cdot)u_0)$ have $\mathfrak Z_\infty$ norms bounded by $C\|u_0\|_2$. Indeed use the spectral integral in the proof of Lemma~\ref{log} with $a=5/3$ and $11/6$, respectively, using $\HH^{5/6}\subset L^3$ on the gradient. Both profiles tend to zero at the origin by \eqref{ml} and dominated convergence.

For $z=u$ use $\mathcal T=\Id$ and for $z=a_N$ use $\mathcal T=\smooth_N^2$, so
\[
 z=\mathcal T\big(\sg(\cdot)u_0+\B(z,z)\big).
\]
The estimates of Proposition~\ref{five} for $\prof(z)$ hold uniformly on some $(0,b_0]$ in these equations. Indeed $\|\mathcal T\|_{6\to6}$ is uniformly bounded. The free weighted supremum is uniformly small on a short interval, so the same contraction and logarithmic $L^2$ estimate apply. Each band limited path from \eqref{regfive} has finite weighted supremum with zero limit at zero. To identify it with the path just constructed, let $z_1,z_2$ be two such paths for the same $\mathcal T$ and datum. Write $M_{6,b}$ for the weighted supremum up to $b$. The estimate of Proposition~\ref{five} gives
\[
 M_{6,b}(z_1-z_2)\le C b^\theta
       \big(M_{6,b}(z_1)+M_{6,b}(z_2)\big)M_{6,b}(z_1-z_2).
\]
Both weighted suprema tend to zero. After agreement on a first interval, \eqref{heat} with the common past canceled gives the factor $C h^{1-\gamma_6}$ times the sum of the two bounded $L^6$ norms on successive intervals of length $h$. This proves the identification for the full range $0<\beta\le4/7$. To check uniformity at zero write $P_{\mathrm{free}}=\prof(\sg(\cdot)u_0)$. On every $(0,b]$, $b\le b_0$, the logarithmic convolution bound gives
\[
 \mathfrak Z_b(\prof(z))\le C\mathfrak Z_b(P_{\mathrm{free}})
  +Cb_0^\theta\sup_{0<s\le b_0}\prof(z)(s)\,\mathfrak Z_b(\prof(z)).
\]
The last coefficient is at most $1/2$ simultaneously for $u$ and all $a_N$ by decreasing $b_0$ in the ball argument. Since $\mathfrak Z_b(P_{\mathrm{free}})\to0$ as $b\downarrow0$, the restricted profile norms tend to zero uniformly. For $u$, boundedness of $\mathfrak Z_S(\prof(u))$ on $(0,S)$ now follows by continuity into $L^6$ away from zero.

The Mihlin argument for \eqref{fulltwo} applies also on $L^3$. With the order zero Riesz multipliers after taking out $\Lambda^2$, it gives
\[
 \|\nabla\sg(s)\Psol\Div F\|_3\le C s^{-\beta}\|F\|_3 .
\]
Consequently, with $s=t\ee^{-y}$ in the nonlinear term,
\begin{equation}\label{gradlog}
 \gprof(z)(t)\le C\gprof(\sg(\cdot)u_0)(t)
 +Ct^\theta\int_0^\infty K_\beta^*(y)\prof(z)(t\ee^{-y})^2\,\dd y .
\end{equation}
Indeed $1+\gamma_6-\beta-2\delta_6=\theta$ and $\|\mathcal T\|_{3\to3}$ is uniformly bounded. The distributional gradient of the integral is represented by this absolutely convergent $L^3$ integral. Young's inequality in $\log t$ gives the same $\mathfrak Z_S$ bounds for $\gprof(z)$ as for $\prof(z)$, and \eqref{gradlog} gives the vanishing limit. More precisely, the nonlinear part of the restricted norm is bounded by $Cb^\theta\|K_\beta^*\|_{L^1(0,\infty)}\mathfrak Z_b(\prof(z))^2$, also uniformly in $N$. By incompressibility
\begin{equation}\label{forcelog}
 \|\conv(z,z)(s)\|_2\le
 \|z(s)\|_6\|\nabla z(s)\|_3
 =s^{\theta-1}\prof(z)(s)\gprof(z)(s).
\end{equation}
Thus the integral up to $t$ is bounded by $t^\theta$ times the product of the two $L^2(\dd s/s)$ norms on $(0,t)$. At $\theta=0$ this is where the two square integrals are needed. We also have the asserted bounds away from zero.

To bound $t^\beta\|\Delta \mathcal T\B(z,z)(t)\|_2$ use \eqref{ml} and split at $t/2$. The first part is bounded by $C\int_0^{t/2}\|\conv(z,z)(s)\|_2\,\dd s$. The other is bounded by
$Ct^\theta\sup_{t/2<s<t}\prof(z)(s)\gprof(z)(s)$ since $\beta<1$. Both vanish at zero. The free part follows from \eqref{ml}. At positive times remove a terminal interval of length $h$, with an $O(h^{1-\beta})$ error locally in $H^2$, and use strong continuity at the remaining lags. This proves the first assertion and \eqref{earlyfive}. We shall also use
\[
 \sup_N\sup_{0<t\le b_0} t^\beta\|\Delta U_N(t)\|_2<\infty .
\]
Indeed in \eqref{regfive} make the same split at $t/2$ with $\smooth_N$ outside the integral and $z=a_N$ in \eqref{forcelog}. This uses no inverse of the cutoff.

For the exact gain fix $S<T_*$ and, for $\spvec\in\R^5$, put $w=\deltah u$. We claim
\begin{equation}\label{transfive}
 \mathfrak Z_S(\prof(w))+\mathfrak Z_S(\gprof(w))
 +\sup_{0<t\le S}t^\beta\|\Delta w(t)\|_2
 \le C_{u,S}\|\deltah u_0\|_2 .
\end{equation}
For the first norm take the difference in the mild equation. The nonlinear part of $\prof(w)$ is bounded by
\[
 C S^\theta\int_0^\infty K_{\gamma_6}^*(y)
          [\prof(u)\prof(w)](t\ee^{-y})\,\dd y .
\]
These norms are finite beforehand by translation invariance. On the initial interval absorb using the small supremum of $\prof(u)$. Divide the remaining finite interval of logarithmic time into pieces of length at most $\ell_0>0$ with
$CS^\theta\|\prof(u)\|_\infty\int_0^{\ell_0}K_{\gamma_6}^*<1/2$.
On each piece the part from earlier pieces is bounded by the full $L^1$ kernel norm times the preceding profile norm and $CS^\theta\|\prof(u)\|_\infty$. Indeed, for the response from the current piece to that piece the two logarithmic times are at distance at most $\ell_0$. Its norm is at most half the norm of the unknown profile on the piece in both $L^2$ and $L^\infty$. For earlier pieces the full kernel is used. Moving the first term to the left and using the free estimate with datum $\deltah u_0$ proves the first bound by induction, uniformly in $\spvec$. The difference version of \eqref{gradlog} uses $2\prof(u)\prof(w)$ in place of $\prof(z)^2$ and proves the second. In \eqref{forcelog} the corresponding product is bounded by
\[
 \prof(w)\gprof(u)+\prof(u)\gprof(w).
\]
The same split at $t/2$ proves the last bound in \eqref{transfive}.

For $0<\varepsilon<1$ integrating the squared translation estimate against $|\spvec|^{-5-2\varepsilon}\dd \spvec$ proves the forward implication of \eqref{exact}, uniformly on compact positive-time intervals. At $\varepsilon=1$ use the coordinate difference quotients from Section~\ref{smoothing} in \eqref{transfive}. For the converse use the decomposition with $\invS(t)=\sg(t)^{-1}$ and $b_{\eta_0}$ in the proof of Theorem~\ref{regularity}(iii). The $L^2$ norm of the difference of the early integral is at most
\[
 C_{u,S}\eta_0^\theta
 \left(\|\prof(u)\|_{2,*;(0,\eta_0)}+\|\gprof(u)\|_{2,*;(0,\eta_0)}\right)
 \|\deltah u_0\|_2 .
\]
The coefficient tends to zero. For $0<\varepsilon\le1/2$ apply \eqref{product} with $b=c=7/4+\varepsilon/2\le2$ on $[\eta_0,t]$. It gives $\conv(u,u)$ bounded in $H^\varepsilon$ there, with low frequencies controlled by $u\in L^4$. Thus $b_{\eta_0}\in H^\varepsilon$, and absorption gives $u_0\in H^\varepsilon$ as in Section~\ref{smoothing}. For $1/2<\varepsilon\le1$ first apply this result at $1/2$. The forward estimate then bounds $u$ in $H^{5/2}$ on $[\eta_0,t]$. In this dimension the bound in $H^{5/2}$ is at the limiting Sobolev index for the algebra property. We only use factors of strictly smaller order. Apply \eqref{product} again with $b=c=7/4+\varepsilon/2\le9/4<5/2$ and repeat the absorption, using the coordinate difference quotients at equality $\varepsilon=1$. This proves \eqref{exact} and completes Theorem~\ref{fiveglobal}(ii).
\end{proof}

\subsection*{A signed condition for continuation}
We first recall the norm of multiplication from $\HH^1$ to $L^2$ used for the scalar time-fractional Burgers equation in \cite{A26a}. For a vector field $v\in L^2(\R^5)$ and a measurable $L^2$ path $z$, put
\begin{equation}\label{multfive}
 \mult(v)=\sup_{0\ne\phi\in C_c^\infty(\R^5)}
       \frac{\||v|\phi\|_2}{\|\nabla\phi\|_2},\qquad
 \mass_T(z)=\int_0^T\mult(z(s))^{r_5}\,\dd s .
\end{equation}
The test functions are scalar. The supremum is lower semicontinuous in $L^2$ and may be infinite. By H\"older and Sobolev, $\mult(v)\le C\|v\|_5$. The converse fails even for solenoidal $H^1$ fields. Indeed let $\mathsf J_5$ be a nonzero real skew-symmetric $5\times5$ matrix and $\chi_0$ a smooth radial cutoff equal to one near zero and vanishing outside a ball. The field $\chi_0(x)\mathsf J_5x/|x|^2$ is tangential on spheres and divergence-free, belongs to $H^1$ and fails to belong to $L^5$ by radial integration. Its multiplier norm is finite by the Hardy inequality $\|\phi/|x|\|_2\le(2/3)\|\nabla\phi\|_2$.

We can retain the sign of the convection term. Write $[x]_+=\max(x,0)$ and let $\mathfrak T_\sigma$ denote the nonzero smooth compactly supported solenoidal vector fields in $\R^5$. Define
\begin{equation}\label{signeddef}
 \strain(v)=\sup_{w\in\mathfrak T_\sigma}
       \frac{[\tril(w,w,v)]_+}{\|\nabla w\|_2^2},\qquad
 \smass_T(z)=\int_0^T\strain(z(s))^{r_5}\,\dd s .
\end{equation}
Here $\tril$ is the trilinear form following \eqref{fiveprod}. For a continuously differentiable $v$ we have
\[
 \tril(w,w,v)=-\int_{\R^5}w^{\mathsf T}(\symgrad v)w\,\dd x,\qquad
 \symgrad v=\tfrac12\big(\nabla v+(\nabla v)^{\mathsf T}\big).
\]
As a supremum of continuous functions, $\strain$ is lower semicontinuous in $L^2$ and is allowed to take the value $+\infty$. It is subadditive, positively homogeneous and bounded by $\mult$. Indeed
$|\tril(w,w,v)|\le\||v||w|\|_2\|\nabla w\|_2$, and we may apply \eqref{multfive} to each component. For $v\in L^5\cap L^2$ the same supremum results from allowing all nonzero $H^1$ solenoidal fields, by the solenoidal density argument in Section~\ref{global} and $\HH^1\subset L^{10/3}$.

For solenoidal $v\in H^2$, put
\begin{equation}\label{actual}
 \prodpos(v)=
 \frac{\big[\sum_{j=1}^5\tril(\partial_jv,\partial_jv,v)\big]_+}
      {\|\Delta v\|_2^2}
 \quad (v\ne0),\qquad \prodpos(0)=0 .
\end{equation}
Thus we first sum the five signed contributions. By Plancherel and \eqref{signeddef},
\[
 0\le\prodpos(v)\le\strain(v)\le\mult(v)\le C\|v\|_5 .
\]
The numerator is continuous on the solenoidal subspace of $H^2$, since each summand is bounded in absolute value by $C\|\partial_jv\|_{10/3}\|\nabla\partial_jv\|_2\|v\|_5$. The quotient is continuous at zero by the displayed upper bound and elsewhere by Plancherel. This proves measurability along the paths in the following criterion. The following result uses $\prodpos$ on the solution and $\strain$ on the regularizations. In comparing two velocities we must also control the work on their difference.

\begin{prop}\label{multtest}
There is a constant $\varepsilon_0>0$ depending only on $\beta,\nu$ and the fixed cutoff such that for every $0<T<\infty$ the following conditions are equivalent. In (iii) take $N\ge2$.
\begin{enumerate}
\item[(i)] $T<T_*$.
\item[(ii)] $\smass_T(U)<\infty$ for some global limit in Theorem~\ref{fiveglobal}(i).
\item[(iii)] $\displaystyle\liminf_{N\to\infty}\frac{\smass_T(a_N)}{\log N}<\varepsilon_0$.
\item[(iv)] For some $0<b<\min(T,T_*)$,
$\displaystyle\int_b^{\min(T,T_*)}\prodpos(u(s))^{r_5}\,\dd s<\infty$.
\end{enumerate}
One may replace \emph{some} by \emph{every} in (ii) and (iv). In (iii) one may equivalently require the quotient to tend to zero. The equivalences in (ii) and (iii) also hold with $\smass$ replaced by $\mass$.
\end{prop}

\begin{proof}
When $T<T_*$, the proof of \eqref{checkfive} gives $a_N\to u$ in $\W_T$ and every limit $U$ agrees with $u$ there. This gives all the necessary conditions. For sufficiency we first derive an estimate that keeps the sign in \eqref{actual}.

\medskip
\noindent\emph{The time cutoff and the earlier history.}
Fix $0<b<\min(b_0,T)$ with $b_0$ as in Proposition~\ref{smoothingfive}. Take a smooth real function $\eta$ between zero and one, zero through $b/2$ and one from $b$ onward. For $b<S\le T$ and a causal $g\in L^1(0,S;L^2)$ we use
\begin{equation}\label{temporalcomm}
 \tmcomm g(t):=\Dr(\eta g)(t)-\eta(t)\Dr g(t)
 =\frac{\alpha}{\Gamma(1-\alpha)}
    \int_0^t\frac{(\eta(t)-\eta(s))g(s)}{(t-s)^{1+\alpha}}\,\dd s .
\end{equation}
To verify the identity, differentiate $I_t^\beta(\eta g)-\eta I_t^\beta g$ and add $\dot\eta I_t^\beta g$. In the difference of integrals the kernel is $(t-s)^{-\alpha}(\eta(s)-\eta(t))/\Gamma(1-\alpha)$. The diagonal term vanishes and the two terms containing $\dot\eta$ cancel. This holds distributionally for $g\in L^1(0,S;L^2)$ by approximation since the difference in $\eta$ gains one power of the lag. Only $s<b$ contributes. In fact on $(0,S)$ the absolute value of the kernel is bounded by $C_\eta(t-s)^{-\alpha}$ for $s<t$. Since $\alpha q'=(q-2)/(q-1)<1$, the truncated kernel belongs to $L^{q'}$, and the commutator belongs to $L^{q'}L^2$ even for $L^1L^2$ input. For $g\in L^{q'}(0,b;L^2)$ we use the following bound. Young's inequality with the integrable kernel $t^{-\alpha}\one_{(0,T)}(t)$ gives
\[
 \|\tmcomm g\|_{L^{q'}(0,S;L^2)}
 \le C_{\eta,T}\|g\|_{L^{q'}(0,b;L^2)} .
\]
Throughout this proof $C_0$ may depend on the datum, $b,T$ and the fixed parameters. Constants multiplying integrals in exponents depend only on $\beta,\nu$ and the fixed cutoff.

\medskip
\noindent\emph{A consequence of the energy identity.}
Let $Z$ with zero initial value satisfy the linear equation under the hypotheses of Lemma~\ref{linear} with tensor $F^{(1)}+F^{(2)}$ and force $f_Z$. For a finite system we take the Hilbert direct sum of the component spaces. In particular the pairing and the squared gradient norm in the next inequality are sums over the system. Only the sum of the works has to satisfy the inequality. Suppose
\[
 \ip{F^{(1)}(s)}{\nabla Z(s)}\le c(s)\|\nabla Z(s)\|_2^2,\qquad
 c\ge0,\qquad c\in L^{r_5}(0,S).
\]
Then
\begin{equation}\label{expfive}
 \|Z\|_{\X_S}\le
 C\big(\|f_Z\|_{L^1L^2}+\|F^{(2)}\|_{L^{q'}L^2}\big)
 \exp\left(C\int_0^S c(s)^{r_5}\,\dd s\right).
\end{equation}
Indeed let $H(t)=\sup_{s\le t}\|Z(s)\|_2^2+\|\nabla Z\|_{L^q(0,t;L^2)}^2$ and let $D$ be the sum of the two data norms. By \eqref{linid} and \eqref{coercive}, taking the supremum up to $t$ and using the identity again at $t$, we obtain
\[
 H(t)\le C D^2+C\int_0^t c(s)\|\nabla Z(s)\|_2^2\,\dd s .
\]
Since $1/r_5+2/q=1$, split at successive equal increments $(2C)^{-r_5}$ of $\int_0^t c^{r_5}$, allowing a shorter last piece. This gives times $t_i$ making $C\|c\|_{L^{r_5}(t_{i-1},t_i)}\le1/2$. Absorption gives $H(t_i)\le 2CD^2+\sum_{j<i}H(t_j)$. There are at most $1+(2C)^{r_5}\int_0^S c^{r_5}$ pieces. Induction gives $H(t_i)\le 2^i CD^2$. Since $\|Z\|_{\X_S}\le\sqrt{2H(S)}$, this proves \eqref{expfive} with all time integrals in the viscosity starting at zero.

\medskip
\noindent\emph{The first spatial derivatives.}
Take $(z,v,\mathcal M)=(u,u,\Id)$ or $(U_N,a_N,\smooth_N)$ on $[0,S]$, with $S<T_*$ in the first case. For $1\le j\le5$ write $Z^{[j]}=\eta\partial_j z$ and $\widetilde Z^{[j]}=\mathcal M Z^{[j]}=\eta\partial_jv$. Differentiation of the equation in space and \eqref{temporalcomm} give the ordinary time derivative form of Lemma~\ref{linear} with
\begin{align*}
 f_{Z^{[j]}}&=\dot\eta\,\partial_j z,\quad
 F^{(1)}_j=\mathcal M(\widetilde Z^{[j]}\otimes v+v\otimes \widetilde Z^{[j]}),\\
 (F^{(2)}_j)_{ik}&=\nu\,\delta_{jk}\,\tmcomm(\Delta z_i).
\end{align*}
Indeed the additional viscosity term on the right is $-\nu\partial_j\tmcomm(\Delta z)$. Here $\delta_{jk}$ denotes the Kronecker delta. For both choices of $z$, Proposition~\ref{smoothingfive} gives
\[
 \|\Delta z\|_{L^{q'}(0,b;L^2)}
 \le C_0\left(\int_0^b s^{-\beta q'}\,\dd s\right)^{1/q'}<\infty,
 \qquad \beta q'=\frac{2}{q-1}\le\frac45 .
\]
For $z=U_N$ this uses the bound for $U_N$ itself just after \eqref{forcelog}, obtained with the outer cutoff in \eqref{regfive}. Thus \eqref{temporalcomm} controls all the second tensors. Since $\dot\eta$ is supported in $[b/2,b]$, the gradient bound also controls the forces. Together these estimates give $D\le C_0$ independently of $N,S$. For each fixed $S$ the first tensors are admissible before estimating them, by continuity in $H^2$ on $[b/2,S]$, $H^2\subset L^5$ and $\HH^1\subset L^{10/3}$. The cutoff paths vanish near zero. Integrating the distributional equations therefore gives the linear integrated equations with zero initial value. Each cutoff path is in $L^1L^2$ and is identified with the solution of Lemma~\ref{linear} by its uniqueness assertion before we use the energy identity.

Moving $\mathcal M$ to the test and integrating by parts gives
\[
 \sum_{j=1}^5\ip{F^{(1)}_j}{\nabla Z^{[j]}}
 =\sum_{j=1}^5\tril(\widetilde Z^{[j]},\widetilde Z^{[j]},v)
 \le\prodpos(v)\sum_{j=1}^5\|\nabla Z^{[j]}\|_2^2 .
\]
Here $\tril(v,\widetilde Z^{[j]},\widetilde Z^{[j]})=0$ by incompressibility and the indicated Sobolev bounds, and $\|\mathcal M\|_{2\to2}\le1$. More precisely the first tensor product contributes
$\frac12\int_{\R^5}(v\cdot\nabla)|\widetilde Z^{[j]}|^2\,\dd x=0$.
Approximate the second and third arguments of $\tril(v,\cdot,\cdot)$ in $H^1$ and use H\"older with $5,2,10/3$. The other tensor product contributes $\tril(\widetilde Z^{[j]},\widetilde Z^{[j]},v)$. In fact the sum in the middle is $\eta^2$ times the signed numerator in \eqref{actual} before taking its positive part, and $\eta^2\|\Delta v\|_2^2\le\sum_j\|\nabla Z^{[j]}\|_2^2$. Since the $Z^{[j]}$ vanish through $b/2$, take $c(s)=\one_{(b/2,S)}(s)\prodpos(v(s))$ in \eqref{expfive}. We obtain
\begin{equation}\label{lapmass}
 \|\Delta z\|_{L^q(b,S;L^2)}
 \le C_0\exp\left(C\int_{b/2}^S\prodpos(v(s))^{r_5}\,\dd s\right).
\end{equation}
If $T_*\le T$, finiteness in (iv) would give $u\in\V(0,T_*)$ by $H^2\subset L^6$, $q>r_6$ and the local estimates, contradicting Lemma~\ref{continuefive}. Here one can decrease the lower limit in (iv) to any smaller positive time by Proposition~\ref{smoothingfive}. Condition (ii) implies (iv) by agreement before $T_*$. This proves sufficiency in both cases.

\medskip
\noindent\emph{The initial portion of the difference.}
Put $b<S<\min(T,T_*)$ and
\[
 \varrho_N=u-a_N,\qquad w_N=\smooth_Nu-U_N,\qquad
 \widetilde w_N=\smooth_Nw_N,\qquad \cuterr=(\Id-\smooth_N^2)u .
\]
Thus $\varrho_N=\widetilde w_N+\cuterr$. Fix $0<\delta_*<1$ and choose
\[
 \frac q2<\ell<\frac q{1+\delta_*}.
\]
For example, $\delta_*=1/4$ permits $\ell=3q/4$. We allow $C_0$ to depend also on $\delta_*,\ell$. We first prove
\begin{equation}\label{earlyerror}
 \|\nabla \varrho_N\|_{L^\ell(0,b;L^2)}
       +\|w_N\|_{L^\ell(0,b;H^1)}\le C_0 N^{-\delta_*}.
\end{equation}
The free terms cancel in $w_N=\smooth_N(\B(\varrho_N,u)+\B(a_N,\varrho_N))$. By \eqref{ml},
\[
 \|w_N(t)\|_{H^1}\le C_b\int_0^t(t-s)^{-\beta}
 \big(\mult(u(s))+\mult(a_N(s))\big)\|\nabla \varrho_N(s)\|_2\,\dd s ,
 \qquad 0<t<b .
\]
Here the constant for the gradient alone is independent of $b$. The coefficient in parentheses is bounded in $L^{r_5}(0,b)$ uniformly in $N$ by the convergence in $\W_b$ already proved. The contribution of source times in $J\subset(0,b)$ to the gradient in $L^\ell(0,b;L^2)$ is bounded by $C$ times the $L^{r_5}(J)$ norm of this coefficient times $\|\nabla \varrho_N\|_{L^\ell(J;L^2)}$, by fractional integration. Indeed, put $1/p_\ell=\alpha+1/\ell$. Then $1/p_\ell<\alpha+2/q=1$ and $1/p_\ell>\alpha$. The product lies in $L^{p_\ell}$ in time and convolution with $(t-s)^{-\beta}$ maps it into $L^\ell$. These last norms are finite since $\ell<q$.

The multiplier of $\cuterr$ vanishes below $N$. By Plancherel, Theorem~\ref{fiveglobal}(i) and \eqref{earlyfive},
\[
 \|\nabla\cuterr(t)\|_2
 \le N^{-\delta_*}\|\nabla u(t)\|_2^{1-\delta_*}\|\Delta u(t)\|_2^{\delta_*}
 \le C_0 N^{-\delta_*}t^{-(1+\delta_*)/q} .
\]
The $\ell$-th power is integrable since $(1+\delta_*)\ell/q<1$. Partition $(0,b)$ into a uniformly bounded number of intervals on each of which the coefficient of the gradient estimate is at most $1/2$. From $\varrho_N=\cuterr+\smooth_Nw_N$ and $\|\smooth_N\|_{2\to2}\le1$, the norm of $\nabla \varrho_N$ on each piece is at most $2\|\nabla\cuterr\|_{L^\ell(0,b;L^2)}$ plus the sum of its preceding norms. The resulting finite geometric sum is bounded independently of $N$. Substitution in the estimate for $w_N$ proves \eqref{earlyerror}.

\medskip
\noindent\emph{The comparison after the initial interval.}
Apply \eqref{expfive} to $Z=\eta w_N$. Put
\[
 F_N^{\mathrm{err}}=\cuterr\otimes u+u\otimes\cuterr-\cuterr\otimes\cuterr .
\]
Subtract the equation for $U_N$ from that for $\smooth_Nu$. Both initial values are $\smooth_Nu_0$. The part of the tensor difference containing $\cuterr$ is exactly $F_N^{\mathrm{err}}$, since
\[
 u\otimes u-F_N^{\mathrm{err}}=(u-\cuterr)\otimes(u-\cuterr),
 \qquad u-\cuterr=a_N+\widetilde w_N.
\]
Multiplication by $\eta$ gives the two tensors and force
\begin{align*}
 F^{(1)}&=\eta\smooth_N(\widetilde w_N\otimes a_N+a_N\otimes \widetilde w_N+\widetilde w_N\otimes \widetilde w_N),\\
 F^{(2)}&=\eta\smooth_N F_N^{\mathrm{err}}+\nu\tmcomm(\nabla w_N),\qquad
 f_Z=\dot\eta\,w_N .
\end{align*}
The first and third products in $F^{(1)}$ have zero work by incompressibility. The remaining work is
\[
 \ip{F^{(1)}}{\nabla Z}
 =\eta^2\tril(\widetilde w_N,\widetilde w_N,a_N)\le\strain(a_N)\|\nabla Z\|_2^2.
\]
In the viscosity the correction is $-\nu\Div\tmcomm(\nabla w_N)$, which gives the plus sign of this tensor in $F^{(2)}$. By \eqref{earlyerror} and \eqref{temporalcomm}, the force and commutator are bounded by $C_0N^{-\delta_*}$ in the two data norms, since $\ell>q/2>q'$. For the other term, $\|\cuterr\|_5\le C\|u\|_5$ and $\|\nabla\cuterr\|_2\le N^{-1}\|\Delta u\|_2$. Thus
\[
 \|F_N^{\mathrm{err}}\|_2\le C\|u\|_5\|\nabla\cuterr\|_2
       \le C N^{-1}\|u\|_5\|\Delta u\|_2 .
\]
On $(b/2,S)$ use \eqref{lapmass}, also on the earlier half by \eqref{earlyfive}, and $H^2\subset L^5$. As $2q'\le q$, we obtain
$\|\eta F_N^{\mathrm{err}}\|_{L^{q'}L^2}\le C_0N^{-1}\exp(C\smass_S(u))$.
The constant outside the exponential can depend on $T$. All products on this fixed interval are admissible in Lemma~\ref{linear} by Proposition~\ref{smoothingfive}.

Use \eqref{expfive}, $\varrho_N=\smooth_N w_N+\cuterr$ and the last bound on $\nabla\cuterr$ to obtain
\begin{equation}\label{errorgrad}
 \|\nabla \varrho_N\|_{L^q(b,S;L^2)}
 \le C_0 N^{-\delta_*}\exp(C[\smass_S(u)+\smass_T(a_N)]) .
\end{equation}
The corresponding bound for $\Delta \varrho_N$ without $N^{-\delta_*}$ follows from \eqref{lapmass} applied to $u$ and $U_N$. In the second application $\Delta a_N=\smooth_N\Delta U_N$, so its $L^2$ norm is bounded by that of $\Delta U_N$. For $w\in H^2$,
$\mult(w)\le C\|w\|_5\le C\|\nabla w\|_2^{1/2}\|\Delta w\|_2^{1/2}$.
Since $q>r_5$, on writing $x_N(S)=\|\mult(\varrho_N)\|_{L^{r_5}(0,S)}$ H\"older in time yields
\[
 \|\mult(\varrho_N)\|_{L^{r_5}(b,S)}
 \le C T^{1/r_5-1/q}
   \|\nabla\varrho_N\|_{L^q(b,S;L^2)}^{1/2}
   \|\Delta\varrho_N\|_{L^q(b,S;L^2)}^{1/2}.
\]
Combining this with \eqref{errorgrad} gives
\begin{equation}\label{massdiff}
 x_N(S)\le x_N(b)+C_0N^{-\delta_*/2}\exp(C[\smass_S(u)+\smass_T(a_N)]) .
\end{equation}
The convergence in $\W_b$ implies $x_N(b)\to0$. Its rate is immaterial since this term is outside the exponential.

Suppose (iii) holds and $T_*\le T$. As long as $x_N(S)\le1$, $\strain(u)\le\strain(a_N)+\mult(\varrho_N)$ gives
$\smass_S(u)\le 2^{r_5-1}(1+\smass_T(a_N))$. Consequently
\[
 x_N(S)\le x_N(b)+C_0 N^{-\delta_*/2}\exp(C_3\smass_T(a_N))
\]
with $C_3>0$ independent of $u_0,b,T,S,N,\delta_*,\ell$. Indeed the fractional integration constant involving $\ell$ enters only in \eqref{earlyerror}, outside the exponential. We may thus take $\varepsilon_0=1/(2C_3)$. By the strict inequality in (iii) we may first choose $0<\delta_*<1$ sufficiently close to one and then $\varepsilon_1>0$ so that
\[
 \liminf_{N\to\infty}\frac{\smass_T(a_N)}{\log N}<\varepsilon_1<
         \frac{\delta_*}{2C_3}.
\]
Fix $\ell$ in the indicated interval. Along the subsequence with $\smass_T(a_N)<\varepsilon_1\log N$ the last error is at most $C_0N^{-\delta_*/2+C_3\varepsilon_1}$. We may now fix one $N$ for which the whole upper bound is less than $1/2$. For this fixed $N$, $x_N$ is continuous on every compact subinterval of $[b,T_*)$ by the local $\W$ bounds, and $x_N(b)<1/2$. The estimate excludes a first value equal to one. Thus $\sup_{b<S<T_*}\smass_S(u)<\infty$ for this fixed $N$ by $\strain(u)\le\strain(a_N)+\mult(\varrho_N)$. Since $\prodpos\le\strain$, (iv) now contradicts $T_*\le T$. This also proves the assertions with $\mass$, since $\smass\le\mass$ and (i) implies uniform boundedness of $\mass_T(a_N)$.
\end{proof}

\begin{cor}\label{signedrate}
If $T_*<\infty$, for every $0<b<T_*$ there are $c>0$ and $C_b<\infty$ such that for all sufficiently small $h>0$,
\begin{equation}\label{logprod}
 \int_b^{T_*-h}\prodpos(u(s))^{r_5}\,\dd s
       \ge c\log(T_*/h)-C_b .
\end{equation}
\end{cor}
\begin{proof}
By Proposition~\ref{smoothingfive} it suffices to take $b<\min(b_0,T_*/3)$. Write $S=T_*-h>2b$ and denote the integral in \eqref{logprod} by $\mathfrak A_b(S)$. The bound on $\|\nabla u(t)\|_2$ in Theorem~\ref{fiveglobal}(i), \eqref{lapmass} and
\[
 \|u(t)\|_6\le C\|\nabla u(t)\|_2^{1/3}\|\Delta u(t)\|_2^{2/3}
\]
give $\|u\|_{L^{3q/2}(b,S;L^6)}\le C_0\exp(C\mathfrak A_b(S))$. The integral over $(b/2,b)$ is absorbed into $C_0$.

For $S\le t<T_*$ the free solution and the response of the tensor up to $b$ are bounded in $L^6$ independently of $S$ by \eqref{heat}, since the lags are at least $b$ and $r_6>2$. For source times in $(b,S)$ use \eqref{heat} from $L^3$ to $L^6$ and H\"older's inequality. Indeed
\[
 \gamma_6+\frac4{3q}=\frac{19}{6q}\le\frac{19}{21}<1 .
\]
Thus the $L^6$ norm of the full history through $S$, including the free solution, is bounded by $D_S=C_0\exp(C\mathfrak A_b(S))$ with possibly larger constants. Put $Y(t)=\max_{S\le s\le t}\|u(s)\|_6$. By \eqref{mild},
\[
 Y(S)\le D_S,\qquad Y(t)\le D_S+C h^{1-\gamma_6}Y(t)^2 .
\]
If $4Ch^{1-\gamma_6}D_S<1$, continuity excludes a first value $2D_S$. This contradicts Lemma~\ref{continuefive}. Hence $4Ch^{1-\gamma_6}C_0\exp(C_1\mathfrak A_b(S))\ge1$ for some $C_1>0$. Taking logarithms and absorbing the fixed term involving $T_*$ into $C_b$ proves \eqref{logprod}.
\end{proof}

\subsection*{What the scalar energy identity permits}
The following test separates the outstanding estimate from the scalar energy balance. It also shows why bounds on the gradient and its temporal oscillation alone do not complete the continuation argument.

\begin{prop}\label{scalarpath}
For each $0<\beta\le4/7$ and $\nu>0$ there exists a solenoidal path $v\in\ct([0,1];H^1)$, smooth in space at each time, satisfying \eqref{identity} with $f=0$ and $u_0=v(0)$, and satisfying \eqref{oscfive} with a finite constant, such that
\[
 \int_0^1\prodpos(v(t))^{r_5}\,\dd t=\infty,\qquad
 \int_0^1\prodpos(\smooth_Nv(t))^{r_5}\,\dd t\ge cN^{(r_5-1)/4}
\]
for all sufficiently large $N$. In particular $\|v\|_{\W_1}=\mass_1(v)=\smass_1(v)=\infty$. The path does not solve \eqref{integrated} with these data.
\end{prop}
\begin{proof}
For a real solenoidal Schwartz field $\phi$ write
\[
 \mathfrak G(\phi)=\sum_{j=1}^5\tril(\partial_j\phi,\partial_j\phi,\phi)
 =-\sum_{j=1}^5\tril(\partial_j\phi,\phi,\partial_j\phi)
 =\tril(\phi,\phi,\Delta\phi).
\]
Both identities follow by integration by parts and incompressibility. We choose $\phi$ supported in Fourier space on $2<|\xi|<3$ with $\mathfrak G(\phi)>0$. Here are the details. In terms of the coordinate vectors set
\[
 \mathbf k_1=\tfrac52 \mathbf e_1,\qquad \mathbf k_2=-\tfrac65 \mathbf e_1+2\mathbf e_2,\qquad
 \mathbf k_3=-\mathbf k_1-\mathbf k_2,\qquad
 \mathbf c_1=\ii \mathbf e_2,\quad \mathbf c_2=\mathbf c_3=\mathbf e_3 .
\]
Take a nonnegative even smooth bump $\chi_{\rm f}$ positive near zero and supported in a sufficiently small ball about zero. With $\LeraySymbol(\xi)=\Id-\xi\otimes\xi/|\xi|^2$ for $\xi\ne0$ and $\LeraySymbol(0)=0$, set
\[
 \widehat\phi(\xi)=\LeraySymbol(\xi)\sum_{l=1}^3
 \big[\mathbf c_l\chi_{\rm f}(\xi-\mathbf k_l)+\overline{\mathbf c_l}\chi_{\rm f}(\xi+\mathbf k_l)\big].
\]
The three squared lengths are $25/4,136/25,569/100$, respectively. The support condition follows. Conjugate symmetry and the projection give a real solenoidal field.

For clarity we verify the sign. The three frequencies in the Fourier integral of $\tril(\phi,\phi,\Delta\phi)$ sum to zero. The only triples of centers summing to zero are permutations of $(\mathbf k_1,\mathbf k_2,\mathbf k_3)$ and their negatives since $\mathbf k_1,\mathbf k_2$ are independent. All other triples are excluded for small enough supports. Change variables to put the three bumps in the same order in the six integrals. Apart from the common positive Fourier normalization and the product of the three bumps, the sum of their multipliers at the centers is
\[
 \sum_{(l,m,n)}-\ii(\mathbf c_l\cdot\mathbf k_m)(\mathbf c_m\cdot \mathbf c_n)|\mathbf k_n|^2
 =2(|\mathbf k_3|^2-|\mathbf k_2|^2)=\tfrac12 ,
\]
where the sum is over the six permutations and the dot products are bilinear. Indeed $\LeraySymbol(\mathbf k_l)\mathbf c_l=\mathbf c_l$. The integrals at the negative centers are conjugates. By continuity the real part of the sum remains positive throughout the supports. This proves the claim.

With $h=1-t$, $\lambda=h^{-4}$ put
\[
 v_{\rm h}(t,x)=h\lambda^{3/2}\phi(\lambda x),\qquad v_{\rm h}(1)=0 .
\]
Then $\|v_{\rm h}\|_2=h^5\|\phi\|_2$, $\|\nabla v_{\rm h}\|_2=h\|\nabla\phi\|_2$ and $\|v_{\rm h}\|_5=h^{-1}\|\phi\|_5$. For $D_\lambda F(x)=\lambda^{5/2}F(\lambda x)$, an $L^2$ isometry, we have $\nabla v_{\rm h}=hD_\lambda\nabla\phi$. Since $h\dot\lambda/\lambda=4$,
\[
 \partial_t\nabla v_{\rm h}=D_\lambda
       \left[-\nabla\phi+4\big(\tfrac52+x\cdot\nabla\big)\nabla\phi\right].
\]
Its $L^2$ norm is bounded. Differentiating $h^5D_\lambda\phi$ in the same way gives $\|\partial_t v_{\rm h}\|_2\le Ch^4$. Thus $v_{\rm h}$ is Lipschitz into $H^1$ up to $t=1$. Put
\[
 g(t)=-\tfrac12\frac{\dd}{\dd t}\|v_{\rm h}(t)\|_2^2
          -\nu\ip{\Dr\nabla v_{\rm h}}{\nabla v_{\rm h}} .
\]
We have $|g(t)|\le C(1+t^{-\alpha})$. Choose a real solenoidal Schwartz field $\psi_{\rm lo}$ with $\|\psi_{\rm lo}\|_2=1$, supported in Fourier space inside the unit ball. Replacing $\psi_{\rm lo}$ by $D_{\lambda_{\rm lo}}\psi_{\rm lo}$ with $0<\lambda_{\rm lo}<1$ preserves its norm and the support restriction and multiplies the squared gradient norm by $\lambda_{\rm lo}^2$. Thus we can make $\mu_{\rm lo}=\nu\|\nabla\psi_{\rm lo}\|_2^2$ as small as desired. For sufficiently small $\mu_{\rm lo}$ and then $\epsilon>0$ solve
\[
 \zeta(t)=1-\mu_{\rm lo} (I^\beta\zeta)(t)+\epsilon^2\int_0^t g(s)/\zeta(s)\,\dd s .
\]
The right side is a contraction on $\|\zeta-1\|_{\ct[0,1]}\le1/2$ since its distance from one is bounded by $3\mu_{\rm lo}/(2\Gamma(1+\beta))+2\epsilon^2\|g\|_1$ and the Lipschitz constant by $\mu_{\rm lo}/\Gamma(1+\beta)+4\epsilon^2\|g\|_1$. The scalar resolvent gives
\[
 \zeta(t)=E_\beta(-\mu_{\rm lo} t^\beta)+
 \epsilon^2\int_0^t E_\beta(-\mu_{\rm lo}(t-s)^\beta)g(s)/\zeta(s)\,\dd s .
\]
The scalar kernel is one at zero and its derivative has absolute value at most $Ct^{\beta-1}$ by the series. Since $\zeta\ge1/2$, differentiation of the convolution in $L^1$ gives absolute continuity and, almost everywhere,
\[
 |\dot\zeta(t)|\le C t^{\beta-1}
      + C\int_0^t(t-s)^{\beta-1}s^{\beta-1}\,\dd s
 \le C_\beta(t^{\beta-1}+t^{2\beta-1})\le C'_\beta t^{\beta-1}.
\] In particular $\dot\zeta+\mu_{\rm lo}\Dr\zeta=\epsilon^2 g/\zeta$.

Set $v=\zeta\psi_{\rm lo}+\epsilon v_{\rm h}$. Here $v(0)=\psi_{\rm lo}+\epsilon\phi$. At all preceding times the Fourier support of the high frequency part lies in $|\xi|>2$, whereas the low frequency part is supported in $|\xi|<1$. The spatial projections onto these disjoint regions commute with the time convolution and its distributional derivative. Multiplying the scalar equation by $\zeta$ gives
$\tfrac12(\dd/\dd t)\|v\|_2^2+\nu\ip{\Dr\nabla v}{\nabla v}=0$.
Lemma~\ref{coer} gives \eqref{identity}. Also $\|\partial_t\nabla v(t)\|_2\le C t^{\beta-1}$ for almost every $0<t<1$, so $\mathfrak R_\alpha[\nabla v](s)\le C s^{-\alpha}$ since the squared difference is at most $C(s^\beta-y^\beta)^2$, as in the proof of \eqref{capen}. The integral of $s^{-\alpha}$ of order $\alpha$ equals $\Gamma(1-\alpha)$. This proves the stated bound in \eqref{oscfive}. The reverse triangle inequality in $L^5$ gives divergence of the $\W_1$ norm.

Finally, $\mathfrak G$ is cubic in the first derivatives. The terms involving both fields are bounded by a constant times
\[
 \|\nabla\psi_{\rm lo}\|_\infty\|\nabla v_{\rm h}\|_2^2+
 \|\nabla\psi_{\rm lo}\|_4^2\|\nabla v_{\rm h}\|_2 .
\]
Consequently, as $h\downarrow0$,
\[
 \mathfrak G(v)=\epsilon^3h^3\lambda^{5/2}\mathfrak G(\phi)+O(1),
 \qquad
 \|\Delta v\|_2^2=\epsilon^2h^2\lambda^2\|\Delta\phi\|_2^2+O(1).
\]
Thus $\prodpos(v(t))\ge c h\lambda^{1/2}=c/h$ for $0<h<h_0$ with $h_0$ small. For $(3/N)^{1/4}\le h<h_0$ the full Fourier support lies in $|\xi|\le N$, so $\smooth_Nv=v$ there. Since $r_5>1$ the lower bound on the cutoff integral is
\[
 \frac{c^{r_5}}{r_5-1}\left[(N/3)^{(r_5-1)/4}-h_0^{1-r_5}\right].
\]
The uncut integral diverges by the same computation with lower endpoint zero.

If $v$ solved \eqref{integrated}, it would follow that
$t^{-\beta}(v(t)-v(0))\to\nu\Delta v(0)/\Gamma(1+\beta)$ when paired with solenoidal Schwartz fields, by continuity at zero and the substitution $s=tr$ in $I_t^\beta$. Indeed, against any solenoidal Schwartz field $\zeta_0$ the convection term after division is bounded by $t^{1-\beta}\|\nabla\zeta_0\|_\infty\sup_{s\le t}\|v(s)\|_2^2$. Pairing with $\phi$ gives zero on the left by the Lipschitz property of $v_{\rm h}$ and $-\epsilon\nu\|\nabla\phi\|_2^2/\Gamma(1+\beta)$ on the right. This proves the last assertion.
\end{proof}

Thus the scalar identity leaves room for the growth in \eqref{logprod} even when the five variations are the first derivatives of the path itself. The cutoffs in Proposition~\ref{scalarpath} act on that one path. In Proposition~\ref{multtest} each $a_N$ comes from its own equation \eqref{regfive}. Whether those equations force the upper bound in Proposition~\ref{multtest}(iii) for arbitrary data remains open here.

\endgroup
\begingroup
\linespread{0.97}\selectfont
\setlength{\abovedisplayskip}{6pt plus 2pt minus 3pt}
\setlength{\belowdisplayskip}{6pt plus 2pt minus 3pt}
\section{Approach to the ordinary Navier--Stokes equation}\label{limit}
We compare the two equations for the same initial velocity and force on a regular interval of the ordinary solution.

\begin{prop}\label{classlimit}
Let $m>d/2$ be an integer. Suppose the classical solution $\ucl$ at $\beta=1$ belongs to $\ct^1([0,S];H^{m+2})$ and $f\in\ct([0,S];H^m)$. For the same $(u_0,f,\nu)$ and all $\beta<1$ sufficiently close to one, the mild equation \eqref{mild} with $F=u_\beta\otimes u_\beta$ has a unique solution in $\ct([0,S];H^m)$, and
\begin{equation}\label{rate}
 \sup_{0\le t\le S}\|u_\beta(t)-\ucl(t)\|_{H^m}
          \le C_{S,\ucl,m,\nu,d}(1-\beta).
\end{equation}
Suppose these hypotheses hold on every $[0,S]$ with $S<T_{\rm cl}<\infty$ and
$\sup_{t<T_{\rm cl}}\|\ucl(t)\|_{H^m}=\infty$. For any sequence $\beta_j\uparrow1$ along which solutions in $\ct([0,T_{\rm cl}];H^m)$ exist, their supremum norms in this space tend to infinity.
\end{prop}
\begin{proof}
Let $K_{\beta,\mathrm{RL}}(t)=t^{\beta-1}/\Gamma(\beta)$. For $1/2\le\beta\le1$, differentiation with respect to $\beta$ bounds $|\partial_\beta K_{\beta,\mathrm{RL}}(t)|$ by
$C_S(1+t^{-1/2})(1+|\log t|)$ on $(0,S]$. Thus
$\|K_{\beta,\mathrm{RL}}-1\|_{L^1(0,S)}\le C_S(1-\beta)$. For $G=\Delta \ucl$ we have
\[
 \Dr G-G=(K_{\beta,\mathrm{RL}}-1)G(0)+(K_{\beta,\mathrm{RL}}-1)*\dot G ,
\]
where $1$ in each kernel difference means $\one_{t>0}$, $*$ denotes causal time convolution and $\dot G$ is the ordinary derivative extended by zero. Indeed $\partial_t(\one_{t>0}G)=G(0)\delta_0+\dot G$, with $\delta_0$ the delta function at zero, before the terminal time. This gives the displayed initial term exactly once. Thus $R_\beta=\nu(\Dr G-G)$ is solenoidal and
\[
 \|R_\beta\|_{L^1(0,S;H^m)}
 \le\nu\|K_{\beta,\mathrm{RL}}-1\|_{L^1(0,S)}
       \big(\|G(0)\|_{H^m}+\|\dot G\|_{L^1(0,S;H^m)}\big)
 \le C(1-\beta).
\] The classical solution solves the fractional equation in its ordinary time derivative form with the additional force $-R_\beta$, since $\nu\Dr\Delta\ucl-R_\beta=\nu\Delta\ucl$. Subtracting the mild equations, $w=u_\beta-\ucl$ must satisfy
\begin{equation}\label{pert}
 w=\sg*R_\beta+\B(\ucl,w)+\B(w,\ucl)+\B(w,w).
\end{equation}

The multiplier bound $\|\nabla\sg(t)\|_{H^m\to H^m}\le C_{\nu,S}t^{-1/2}$ is uniform here. Indeed in \eqref{sub} one uses $\mathbb E \clock_1^{-1/2}\le C$ uniformly by the upper distribution bound in the proof of \eqref{ml}, and $t^{-\beta/2}\le C_S t^{-1/2}$. Together with the algebra inequality in $H^m$ this gives
\[
 \|\B(a,b)(t)\|_{H^m}\le C\int_0^t
        (t-s)^{-1/2}\|a(s)\|_{H^m}\|b(s)\|_{H^m}\,\dd s .
\]
In the equivalent norm $\|w\|_{m,\omega;S}=\sup_{t\le S}\ee^{-\omega t}\|w(t)\|_{H^m}$ the two linear terms in $w$ have combined operator norm at most $C\omega^{-1/2}\sup_s\|\ucl(s)\|_{H^m}$. Fix $\omega$ large enough to make this at most $1/4$. The bilinear norm is at most $C\omega^{-1/2}\ee^{\omega S}$. The free term is bounded by $\|R_\beta\|_{L^1H^m}$. Write $C_R(1-\beta)$ for the residual bound and $D_\omega$ for the bilinear bound. Choose $\beta$ so close to one that $r_\beta=2C_R(1-\beta)$ satisfies $D_\omega r_\beta\le1/4$. On this ball the right side of \eqref{pert} has norm at most $r_\beta/2+r_\beta/4+D_\omega r_\beta^2\le r_\beta$ and Lipschitz constant at most $1/4+2D_\omega r_\beta\le3/4$. Returning to the original norm introduces the fixed factor $\ee^{\omega S}$, which gives \eqref{rate}. Two bounded solutions agree by applying the same linear estimate to their difference, increasing $\omega$ according to their bounds.

Finally, for every $M>0$ choose $S<T_{\rm cl}$ with $\|\ucl(S)\|_{H^m}>2M$. For all sufficiently large $j$ the estimate at this fixed $S$ gives $\|u_{\beta_j}(S)\|_{H^m}>M$. This proves the last assertion.
\end{proof}

The constant in \eqref{rate} depends on the regular interval. A singularity of the ordinary solution forces no conclusion here about singularity at any fixed smaller order.

\section{Comparison of the ranges}\label{ranges}
The following table summarizes the unforced problem. Uniform stability in the first two rows means uniform continuity of the solution of Theorem~\ref{main} on bounded $L^2$ sets into $L^\infty(0,T;L^2)$ for each fixed $T$.
\begin{center}
\renewcommand{\arraystretch}{1.24}
\begin{tabular}{@{}ccl@{}}
\hline
$d$ & $\beta$ & Conclusion for $L^2_\sigma$ data\\
\hline
$3$ & $(0,4/5]$ & Global well-posedness in $\X_T$, uniform stability\\
$4$ & $(0,2/3]$ & Global well-posedness in $\X_T$, uniform stability\\
$5$ & $(0,4/7]$ & Global existence in $\X_T$, local uniqueness in energy class\\
$5$ & $4/7$ & Small data, global uniqueness among energy solutions\\
$\ge3$ & $(0,1]$ & Global weak existence with \eqref{weakenergy}\\
$\ge3$ & $(4/(d+2),1]$ & No uniformly continuous selection as in Theorem~\ref{sharp}\\
\hline
\end{tabular}
\end{center}
\noindent
For $\beta=1/2$ the arbitrary-data well-posedness theorem includes dimensions three and four. In dimension five Theorem~\ref{fiveglobal} gives global existence in $\X_T$ with bounded $t^{1/4}\|\nabla U(t)\|_2$ on finite intervals. The power of $T_*-t$ in \eqref{ratefive} is $2/3$. By Proposition~\ref{multtest}, if $T_*\le T$ then for all sufficiently large $N$
\[
 \int_0^T\strain(a_N(s))^{1/(1-\beta)}\,\dd s\ge
          \tfrac12\varepsilon_0\log N .
\]
The exponent in this integral is $2$ at $\beta=1/2$ and $7/3$ at $\beta=4/7$.

In dimension three the fractional argument using \eqref{critical} and \eqref{bilinear} closes for $q\ge5/2$ with $q'=q/(q-1)$. At the classical value $\beta=1$ we have $q=q'=2$. Then \eqref{bilinear} uses $L^4(0,T;L^4)$, whereas the energy estimate and interpolation give $L^{8/3}(0,T;L^4)$. Indeed
$\|w\|_4^4\le C\|w\|_2\|\nabla w\|_2^3$, so reaching this fixed $L^4$ time exponent by this inequality would use $\nabla w\in L^3(0,T;L^2)$.

In dimensions $d\ge5$ an independent spatial difficulty remains even when the time exponent is large. In fact take a nonzero solenoidal $\phi\in C_c^\infty(\Rd;\Rd)$ supported in the unit ball. Fix $|x_*|>3$ and put, for $\lambda\ge1$,
\[
 w_\lambda(x)=\phi(x)+\lambda^{d/2-1}\phi\big(\lambda(x-x_*)\big).
\]
The two supports are disjoint. Thus $\|w_\lambda\|_2^2=(1+\lambda^{-2})\|\phi\|_2^2$ and $\|\nabla w_\lambda\|_2^2=2\|\nabla\phi\|_2^2$, whereas $\|w_\lambda\|_4\ge\lambda^{d/4-1}\|\phi\|_4$. Taking the fields constant in time on $(0,1)$ disproves the extension of \eqref{critical} to $d\ge5$, including its literal form with a negative power of the $L^2$ norm. The five-dimensional argument instead retains the difference term in \eqref{capen}. Proposition~\ref{scalarpath} explains the remaining distinction between this information and Proposition~\ref{multtest}(iii).

The distinction between dependence at a fixed datum and uniform dependence on balls is already visible at zero. Write $u(t;u_0)$ for the selected velocity at time $t$ from the datum $u_0$. For every unforced selection defined on $\slg$ and satisfying \eqref{kinetic}, the path from zero vanishes and
\[
 \sup_{0\le t\le T}\|u(t;u_0)-u(t;0)\|_2\le\|u_0\|_2 .
\]
For $\beta>\bb$ this bound at the origin coexists with failure of uniform continuity on every ball centered there, however small its radius, by Theorem~\ref{sharp}.

\endgroup
\section{Glossary of frequently used acronyms, notations and function spaces}\label{key}
\begingroup\linespread{0.96}\small\setlength{\leftmargini}{1.8em}\setlength{\leftmarginii}{1.1em}
\begin{enumerate}
\item[\textup{I.}] \textsc{Acronyms}
\begin{itemize}\setlength{\itemsep}{2.6pt}
\item BM and BTBM denote Brownian motion and Brownian-time Brownian motion. NS and KSB stand for Navier--Stokes and Kuramoto--Sivashinsky--Burgers.
\item PDE and PIDE stand for partial differential equation and partial integro-differential equation. SPDE and SPIDE denote their stochastic counterparts. RL stands for Riemann--Liouville.
\end{itemize}
\item[\textup{II.}] \textsc{Notations}
\begin{itemize}\setlength{\itemsep}{2.6pt}
\item $\Rp=[0,\infty)$, $x=(x_1,\ldots,x_d)\in\Rd$, $d\ge3$, $\partial_j=\partial/\partial x_j$ and $\Delta=\sum_{j=1}^d\partial_j^2$. In \eqref{pide}, $\nu>0$, $0<\beta\le1$ and $u,\press,u_0,f$ denote the velocity, pressure, initial velocity and force, respectively.
\item $\alpha=1-\beta$, $\bb=4/(d+2)$, $q=2/\beta$, $q'=q/(q-1)$ and $\theta=1-(1+d/2)/q$. Thus $\theta=0$ when $\beta=\bb$.
\item $\Id$ is the identity, $\one_A$ the indicator of $A$ and $\delta_0$ the delta function at zero. We write $I_t^\gamma$ for the RL integral of order $\gamma$, $I_t^0=\Id$, $\Db u=\partial_t I_t^{1-\beta}(u-u_0)$ and $\Dr g=\partial_t I_t^\beta g$. We use the causal extensions in Section~\ref{kernels}. A dot denotes ordinary differentiation at positive times.
\item $\ft g$ and $\Ltime g$ denote the unitary spatial and time Fourier transforms with dual variables $\xi$ and $\tau$, respectively. We put $\Lambda=(-\Delta)^{1/2}$, $\transl g(x)=g(x+\spvec)$ and $\deltah=\transl-\Id$ for $\spvec\in\Rd$.
\item $(u\otimes v)_{ij}=u_i v_j$, $(\nabla u)_{ij}=\partial_j u_i$, $(\Div F)_i=\sum_j\partial_jF_{ij}$ and $\symgrad u=(\nabla u+(\nabla u)^{\mathsf T})/2$. The spatial pairing $\ip{\cdot}{\cdot}$ includes summation over components.
\item $\Psol$ denotes the Helmholtz--Leray projection. We write $\ft{\Psol v}(\xi)=\LeraySymbol(\xi)\ft v(\xi)$, where $\LeraySymbol(\xi)=\Id-\xi\otimes\xi/|\xi|^2$ for $\xi\ne0$ and $\LeraySymbol(0)=0$. We write $\mathsf R_j$ for the Riesz transform with symbol $-\ii\xi_j/|\xi|$. For smooth fields with $\Div v=0$, $\conv(u,v)=\Psol\Div(u\otimes v)=\Psol[(v\cdot\nabla)u]$.
\item We reserve $\prob$ for the probability measure and write $\mathbb E$ for the corresponding expectation. In \eqref{sub}, $\clock_t$ is the inverse of the stable subordinator $\subord_s$ of index $\beta$ for $0<\beta<1$, and $\clock_t=t$ for $\beta=1$. At $\beta=1/2$, $\clock_t$ has the law of $\sqrt2\,|B_t|$ at each fixed $t$ for a standard real BM $B$.
\item $E_{\beta,\gamma}$ is the Mittag--Leffler function, $E_\beta=E_{\beta,1}$ and $m_\beta(x)=E_\beta(-x)$. Our time-fractional heat kernel $K_\beta^\nu$ gives $\sg(t)g=K_\beta^\nu(t,\cdot)*_x g$ in \eqref{resolvent}. We write $\invS(t)=\sg(t)^{-1}$ on $H^2$ for $0<\beta<1$ and $t>0$.
\item In \eqref{mild}, $\LL(v_0,f)$ is the sum of the first two terms. The last term, with its minus sign and $F=v\otimes w$, is $\B(v,w)$. For $\B_J$ we restrict the source times to $J$. The response includes times after $J$. For $v,w\in\Y_T$ we take the continuous $L^2$ version of the $H^{-1}$ integral as in Lemma~\ref{linear}.
\item $\Q_t(g)$ is the quadratic form in \eqref{quad} for the zero extension from $(0,t)$. We put $\mixQ(g,h)=\Q_t(g+h)-\Q_t(g)-\Q_t(h)$ when both forms are finite. Thus $\mixQ(g,h)$ is twice the symmetric bilinear form. The ordered pairing $\Tpair(g,z)$ in Lemma~\ref{coer} is the time integral of $\ip{\Dr g}{z}_H$. The term $\mathfrak R_\alpha$ in \eqref{capen} includes the boundary contribution and the integral of squared differences.
\item In Section~\ref{negative}, $\urs$ is the rescaled velocity and $V$ the comparison field. The Euler residual is $R_V=\partial_sV+(V\cdot\nabla)V+\nabla P$. We write $M_{\rm comp}=\|\urs(0)\|_2$. The term $\mem_S(V)$ in \eqref{rel} measures the contribution of the viscosity. In \eqref{effective}, $\omega_N=N^{1+d/2}$ and $\mu_N=\nu N^2\omega_N^{-\beta}$.
\item In Section~\ref{fifthsec}, $\fint_J H=|J|^{-1}\int_J H(s)\,\dd s$. In the proof of Theorem~\ref{fiveglobal}(iii), $h_i=T_*2^{-i-2}$, $I_i=(T_*-2h_i,T_*-h_i)$ and $\osc_i^2$ is the mean squared oscillation of $\nabla u$ on $I_{i-1}\cup I_i$, $i\ge1$. The normalizations of $b_6(t)=\|u(t)\|_6$ and $b_5(t)=\|u(t)\|_5$ in $\Psi_i$ and $\Phi_i$ use $h_i^{4\alpha/3}$ and $h_i^\alpha$, respectively. The running maximum is $\mathfrak B_j=1+\max_{0\le i\le j}\Psi_i^6$.
\item In Section~\ref{limit}, $\ucl$ is the solution at $\beta=1$, $u_\beta$ the fractional solution with the same data and $K_{\beta,\mathrm{RL}}(t)=t^{\beta-1}/\Gamma(\beta)$. In \eqref{pert} the convolution $*$ is in time.
\end{itemize}

\item[\textup{III.}] \textsc{Function spaces}
\begin{itemize}\setlength{\itemsep}{2.6pt}
\item $L^r=L^r(\Rd)$ has norm $\|\cdot\|_r$, with Euclidean norms for vectors and tensors. $L^r_\sigma$ consists of the vector fields in $L^r$ whose distributional divergence vanishes. $C_c^\infty$ and $\mathcal S$ denote the smooth compactly supported functions and the Schwartz functions, respectively. $\mathcal S^\prime$ denotes the tempered distributions.
\item $H^s$ is the $L^2$ Sobolev space with norm $\|(1+|\xi|^2)^{s/2}\ft g\|_2$. We use $\|g\|_{\HH^s}=\||\xi|^s\ft g\|_2$. For $0<s<d/2$ we use the representative of $\HH^s$ in $L^{2d/(d-2s)}$. For $s=1,3/2$ in dimension five, $\HH^{-s}$ is the dual of $\HH^s$. The space $W^{1,r}$ consists of the $L^r$ functions with first distributional derivatives in $L^r$.
\item For a Banach space $\mathsf B$, $\ct(J;\mathsf B)$ and $\Cw(J;\mathsf B)$ denote norm and weak continuity on $J$. In $L^p(J;\mathsf B)$ we use the Bochner norm. We list time first in $L^p L^r=L^p(0,T;L^r)$. On intersections we take the sum norm and on $L^2+L^4$ the infimum of the sums of the two norms over all decompositions.
\item For $0<T<\infty$ the spaces in \eqref{spaces} are
\[
\begin{aligned}
 \X_T&=\ct([0,T];\slg)\cap L^q(0,T;\HH^1),\\
 \E_T&=L^\infty(0,T;\slg)\cap L^q(0,T;\HH^1),\\
 \Y_T&=L^{2q'}(0,T;L^4).
\end{aligned}
\]
An energy solution belongs to $\E_T\cap\Cw([0,T];\slg)$ and satisfies \eqref{integrated} and \eqref{weakenergy}. In Theorem~\ref{sharp} we require weak continuity and \eqref{kinetic} of the unforced weak solutions.
\item $\|H\|_{r,*;J}$ is the norm in $L^r(J,\dd t/t)$. In Section~\ref{smoothing}, $a=(d+2)/4$, $\rho=a/q$, $G_u(t)=t^{1/q}\|\nabla u(t)\|_2$ and $Z_u(t)=t^\rho\|\Lambda^a u(t)\|_2$.
\item In Proposition~\ref{small}, $p=d/(q-1)$, $\delta_j=d(1/p-1/j)/q$, $\gamma_r=(1+d/r)/q$ and $M_j(w)=\sup_{0<t\le T}t^{\delta_j}\|w(t)\|_j$ for $j=p,r$. In Proposition~\ref{five} we use $p=2$, $r=6$, $\delta_6=5/(3q)$ and $\gamma_6=11/(6q)$.
\item In dimension five, $0<\beta\le4/7$, $r_6=3q/5$, $r_5=1/\alpha$ and
\[
 \V(J)=L^{r_6}(J;L^6),\quad \W(J)=L^{r_5}(J;L^5),\quad
 \mathcal U_T=\X_T\cap\V_T .
\]
The subscript $T$ means $J=(0,T)$. For the profiles $\prof(v)(t)=t^{\delta_6}\|v(t)\|_6$ and $\gprof(v)(t)=t^{\gamma_6}\|\nabla v(t)\|_3$ we use $\mathfrak Z_S(H)=\|H\|_{2,*;(0,S)}+\|H\|_{L^\infty(0,S)}$.
\item $\fftcut_N$ is the orthogonal frequency cutoff at $N$ in Lemma~\ref{linear}, $\Ann_N$ the smooth annular multiplier in Proposition~\ref{five} and $\smooth_N$ the smooth cutoff in \eqref{regfive}. There $M=\|u_0\|_2$, $a_N=\smooth_NU_N$, $g_N=\nabla U_N$, $A_N=\|g_N\|_2$ and $\kin_N=\|U_N\|_2^2$. We write $U$ for a global limit, $\kin=\|U\|_2^2$ and $T_*$ for the maximal time of the solution $u$ in \eqref{fivenorm}.
\item $\tril(v,w,z)=\int_{\R^5}(v\cdot\nabla)w\cdot z\,\dd x$ and $[x]_+=\max(x,0)$. In \eqref{multfive}--\eqref{actual}, $\mult$ is the multiplication norm from $\HH^1$ to $L^2$, $\strain$ uses all solenoidal test fields in $\mathfrak T_\sigma$ and $\prodpos$ uses the five spatial derivatives of the velocity. $\mass_T(z)=\int_0^T\mult(z(s))^{r_5}\,\dd s$ and $\smass_T(z)=\int_0^T\strain(z(s))^{r_5}\,\dd s$.
\item In Section~\ref{fifthsec}, $\varrho_N=u-a_N$, $w_N=\smooth_Nu-U_N$ and $\cuterr=(\Id-\smooth_N^2)u$. Thus $\varrho_N=\smooth_N w_N+\cuterr$. We use $\tmcomm g=\Dr(\eta g)-\eta\Dr g$ for the commutator in \eqref{temporalcomm}. In \eqref{earlyerror}--\eqref{massdiff} we use $0<\delta_*<1$ and $q/2<\ell<q/(1+\delta_*)$.
\item In Proposition~\ref{scalarpath}, $\mathbf k_l$, $1\le l\le3$, are the frequency centers. We write $\mathfrak G(v)=\sum_{j=1}^5\tril(\partial_j v,\partial_j v,v)$ and $\prodpos(v)=[\mathfrak G(v)]_+/\|\Delta v\|_2^2$ for nonzero solenoidal $v\in H^2$. We set $\prodpos(0)=0$.
\end{itemize}
\end{enumerate}
\endgroup
\newpage

\begingroup
\renewcommand{\addcontentsline}[3]{}
\section*{AI Use Declaration}

The Brownian-time approach, the overall mathematical
strategy, the main ideas, and the style of presentation
are the author's. The author used OpenAI's ChatGPT to
assist in developing and checking the mathematical
arguments and in preparing this manuscript. The author
assumes full responsibility for the mathematical results,
proofs, references, and contents of this paper.
\par
\endgroup

\end{document}